\documentclass[12pt]{amsart}
\usepackage[alphabetic]{amsrefs}
\usepackage{mathdots, blkarray}
\usepackage{multicol}
\usepackage{graphicx}
\usepackage{amscd}
\usepackage{upgreek}
\usepackage{stmaryrd}
\usepackage{longtable}
\usepackage[T1]{fontenc}
\usepackage{latexsym, amsmath, amssymb, amsthm}
\usepackage[svgnames]{xcolor}
\usepackage{rsfso}
\usepackage[mathscr]{eucal}
\usepackage{mathtools}
\usepackage{mathptmx}
\usepackage{titletoc}
\usepackage{wrapfig}
\usepackage{float}
\usepackage{xypic}

\usepackage{microtype}
\usepackage{dsfont}

\usepackage{color}
\usepackage[colorlinks = true,
            linkcolor  = DarkBlue,
            urlcolor   = DarkRed,
            citecolor  = DarkGreen]{hyperref}
\usepackage{hyperref}
\allowdisplaybreaks	
\usepackage[centering, includeheadfoot, hmargin=1.0in, tmargin=0.5in,  bmargin=0.6in, headheight=6pt]{geometry}
\newtheorem{theorem}{Theorem}[section]
\newtheorem{prop}[theorem]{Proposition}

\newtheorem{lem}[theorem]{Lemma}
\newtheorem{coro}[theorem]{Corollary}

\newtheorem{thm}[theorem]{Theorem}

\newtheorem{rem}[theorem]{\rm\textsc{Remark}}
\newtheorem{exam}[theorem]{\rm\textsc{Example}}
\newcommand{\bin}[2]{\ensuremath{\genfrac[]{0pt}{}{#1}{#2}}} 

\newcommand{\ideal}[1]{\ensuremath{\left\langle #1 \right\rangle}}

\newcommand{\bslash}{\kern-0.1em\texttt{\scalebox{0.6}[1]{/}}\kern-0.15em \texttt{\scalebox{0.6}[1]{/}}}
\newcommand{\aslash}{\texttt{\scalebox{0.6}[1]{/}}}

\DeclareMathAlphabet{\mathcal}{OMS}{cmsy}{m}{n}

\DeclareMathOperator{\rank}{rank}
\DeclareMathOperator{\GL}{GL}
\DeclareMathOperator{\Gr}{Gr}

\DeclareMathOperator{\Map}{Map}
\DeclareMathOperator{\ev}{ev}
\DeclareMathOperator{\adj}{adj}
\DeclareMathOperator{\btop}{top}
\DeclareMathOperator{\Frob}{Frob}

\DeclareMathOperator{\Hom}{Hom}

\newcommand{\B}{\mathcal{B}} 
\newcommand{\C}{\mathcal{C}} 
\newcommand{\D}{\mathcal{D}} 
\newcommand{\E}{\mathcal{E}} 
\newcommand{\LL}{\mathcal{L}} 
\newcommand{\HS}{\mathcal{H}} 
\newcommand{\PP}{\mathcal{P}} 
\newcommand{\Q}{\mathcal{Q}} 
\newcommand{\R}{\mathcal{R}}

\newcommand{\F}{\mathbb{F}} 
\newcommand{\N}{\mathbb{N}} 
\newcommand{\Z}{\mathbb{Z}}

\newcommand{\m}{\mathfrak{m}}

\newcommand{\LA}{\Longleftarrow} 
\newcommand{\RA}{\Longrightarrow} 
 
\newcommand{\ra}{\longrightarrow}

\newcommand{\wt}{\widetilde}
\newcommand{\wh}{\widehat}
 
\newcommand{\ol}{\overline} 
\newcommand{\hbo}{$\hfill\Diamond$} 

\begin{document}
\title{Modular invariants of polynomials modulo Frobenius powers} 
\def\shorttitle{Modular invariants of polynomials modulo Frobenius powers}

\author{Yin Chen}
\address{School of Mathematics and Physics, Key Laboratory of ECOFM of Jiangxi Education Institute, Jinggangshan University, Ji'an 343009, Jiangxi, China \& Department of Finance and Management Science, University of Saskatchewan, Saskatoon, SK, Canada, S7N 5A7}
\email{yin.chen@usask.ca}

\author{Shengyong Pan}
\address{School of Mathematics and Statistics, Beijing Jiaotong University, Beijing 100044, China}
\email{sypan@bjtu.edu.cn}

\author{Shan Ren}
\address{School of Mathematics and Statistics, Changchun University, Changchun 130022, China}
\email{rens734@nenu.edu.cn}

\begin{abstract}
We prove the conjecture of Lewis, Reiner and Stanton (Proc. Roy. Soc. Edinburgh Sect. A, 2017) on the Hilbert series of
the invariants of the general linear group over a finite field in the truncated polynomial ring, by constructing an explicit
basis. As an application, we confirm a conjecture of Ha, Hai and Nghia (Trans. Amer. Math. Soc., 2024), which asserts that an explicit set of invariants they proposed is a basis. Our method deforms the truncated polynomial ring over a polynomial ring in one variable, identifies the invariants on the generic fibre with functions on the subspaces of a finite vector space, and transfers this description back to the truncated polynomial ring by residue maps on a family of graded complete intersections defined by Dickson--Schur polynomials.
\end{abstract}

\date{\today}
\thanks{2020 \emph{Mathematics Subject Classification}. 13A50.}
\keywords{Modular invariants; truncated polynomial rings; Dickson invariants; complete intersections.}
\maketitle \baselineskip=16.5pt

%%%%%%%%%%%%%%%%%%%%%%%%%%%Contents%%%%%%%%%%%%%%%%%%%%%%%%
%\textcolor{blue}{\tableofcontents{}}
\dottedcontents{section}[1.16cm]{}{1.8em}{5pt}
\dottedcontents{subsection}[2.00cm]{}{2.7em}{5pt}
%\dottedcontents{subsubsection}[2.86cm]{}{3.4em}{5pt}

%%%%%%%%%%%%%%%%%%%%%%%%%%%Sections%%%%%%%%%%%%%%%%%%%%%%%%
\section{Introduction}\label{sec1}
\setcounter{equation}{0}
\renewcommand{\theequation}
{1.\arabic{equation}}
\setcounter{theorem}{0}
\renewcommand{\thetheorem}
{1.\arabic{theorem}}

\noindent Let $\F_q$ be a finite field of order $q$ and characteristic $p$. The general linear group $\GL_n(\F_q)$ acts on
the polynomial ring $\F_q[x_1,\dots,x_n]$ by linear substitutions. For $m\in\N^+$, the ideal $(x_1^{q^m},\dots,x_n^{q^m})$ is
$\GL_n(\F_q)$-stable, because $(\sum_ia_i\cdot x_i)^{q^m}=\sum_ia_i\cdot x_i^{q^m}$ for all $a_i\in\F_q$. Hence, $\GL_n(\F_q)$ also acts
on the truncated polynomial ring
\begin{equation}
\label{eq1.1}
Q_{m}(n):=\F_q[x_1,\dots,x_n]/(x_1^{q^m},\dots,x_n^{q^m}).
\end{equation}
For a subgroup $H\leqslant\GL_n(\F_q)$, we write $\F_q[x_1,\dots,x_n]^H$ and $Q_{m}(n)^{H}$ for the invariant subalgebras of $H$
in $\F_q[x_1,\dots,x_n]$ and $Q_{m}(n)$, respectively. Dickson's classical theorem in \cite{Dic11} states that
\begin{equation}
\label{eq1.2}
\D_n:=\F_q[x_1,\dots,x_n]^{\GL_n(\F_q)}=\F_q[d_{0,n},d_{1,n},\dots,d_{n-1,n}]
\end{equation}
is a polynomial ring generated by $n$ invariants $d_{i,n}$ of degree $q^n-q^{i}$ $(0\leq i\leq n-1)$; see 
\cite{Wil83} for a modern treatment of Dickson invariants, and \cite{CW11, DK15} for background on modular invariant theory of finite groups. In contrast with (\ref{eq1.2}),
the natural map from $\D_n$ to $Q_{m}(n)^{\GL_n(\F_q)}$ is not surjective in general (see Example \ref{exam4.13}), and no explicit
linear basis of $Q_{m}(n)^{\GL_n(\F_q)}$ has been known for all $n$ and $m$. 

In 2017, Lewis, Reiner and Stanton \cite{LRS17} initiated the study of the invariant subalgebras of $Q_{m}(n)$ under the parabolic
subgroups of $\GL_n(\F_q)$, together with the cofixed spaces of $\F_q[x_1,\dots,x_n]$ under these subgroups. They conjectured a
formula for the Hilbert series of $Q_{m}(n)^{\GL_n(\F_q)}$ in terms of $(q,t)$-binomial coefficients \cite[Conjecture 1.2]{LRS17},
and a more general formula for all parabolic subgroups. Goyal \cite{Goy18} proved some cases of the conjecture for $\GL_n(\F_q)$, and
Drescher and Shepler \cite{DS20} proved a variant of the conjecture for groups that fix a reflecting hyperplane. Ha, Hai and Nghia
proved the parabolic formula for the standard Borel subgroup $B_n(\F_q)$ by constructing a linear basis of $Q_{m}(n)^{B_n(\F_q)}$ in
\cite[Corollary 1.8]{HHN24}, and they proposed a linear basis $\B_m(n)$ of $Q_{m}(n)^{\GL_n(\F_q)}$ \cite[Conjecture 8.2]{HHN24}. Recently, \cite{HHN25} verified the conjectures of Lewis, Reiner and Stanton for all parabolic subgroups of rank at most $3$, and \cite{Phu25} proved the rank-four case of \cite[Conjecture 8.2]{HHN24} under an explicit technical hypothesis.

The main goal of this article is to prove the conjecture of Lewis, Reiner and Stanton for $\GL_n(\F_q)$ and the conjecture of Ha,
Hai and Nghia, both for all $n,m\in\N^+$. Instead of computing in $Q_{m}(n)$ directly, we deform $Q_{m}(n)$ over the polynomial ring
$A:=\F_q[\uptau]$ by replacing each $x_i^{q^m}$ with $x_i^{q^m}+\uptau\cdot x_i$. The deformed algebra $\Q_m(n)$ is a free $A$-module
whose fibre at $\uptau=0$ is $Q_{m}(n)$, and whose generic fibre is the algebra of all functions on $W^n$, where $W$ denotes the
$m$-dimensional $\F_q$-space of roots of $X^{q^m}+\uptau\cdot X$. On the generic fibre, a $\GL_n(\F_q)$-invariant is a function on
the subspaces of $W$. From this description, we construct an explicit linear basis $\E_m(n)$ of $Q_{m}(n)^{\GL_n(\F_q)}$, and then we compare $\E_m(n)$ with $\B_m(n)$.

To state the first main result, for $0\leq r\leq m$, we define
\begin{equation}
\label{eq1.3}
[m]_q:=\frac{q^m-1}{q-1}, \quad \bin{m}{r}_q:=\prod_{i=0}^{r-1}\frac{q^m-q^i}{q^r-q^i}, \quad
\bin{m}{r}_{q,t}:=\prod_{i=0}^{r-1}\frac{1-t^{q^m-q^i}}{1-t^{q^r-q^i}}.
\end{equation}
Recall that $\bin{m}{r}_q$ is the number of $r$-dimensional subspaces of an $m$-dimensional vector space over $\F_q$, and this number is the value of the polynomial $\bin{m}{r}_{q,t}$ at $t=1$. Our first main result confirms \cite[Conjecture
1.2]{LRS17}.

\begin{thm}\label{LRS}
The Hilbert series of $Q_{m}(n)^{\GL_n(\F_q)}$ is
\begin{equation}
\label{eq1.4}
\HS(Q_{m}(n)^{\GL_n(\F_q)},t)=\sum_{r=0}^{\min(n,m)} t^{(n-r)(q^m-q^r)}\bin{m}{r}_{q,t}.
\end{equation}
\end{thm}

\noindent Theorem \ref{LRS} means that the invariants of rank $r$, that is, those attached to the $r$-dimensional
subspaces of $W$, contribute the $(q,t)$-binomial coefficient $\bin{m}{r}_{q,t}$, shifted by the degree $(n-r)(q^m-q^r)$. For $m=n$, the polynomial in (\ref{eq1.4}) plays the role of a $t$-Catalan number for $\GL_n(\F_q)$ in \cite{LRS17}. In \cite{HS26}, it was showed that a specialization of the Hilbert series of the invariant differential forms of $\GL_n(\F_q)$ agrees
with $\HS(Q_n(n)^{\GL_n(\F_q)},t)$ modulo $t^{q^n}$. Theorem \ref{LRS} determines the whole series.

We prove Theorem \ref{LRS} in two steps. First, we show in Theorem \ref{thm2.14} that $\dim_{\F_q}(Q_{m}(n)^{\GL_n(\F_q)})$ equals
$\sum_{r=0}^{\min(n,m)}\bin{m}{r}_q$, the value of (\ref{eq1.4}) at $t=1$. On the generic fibre, the dimension of the invariants equals the number of $\GL_n(\F_q)$-orbits on
$W^n$, and these orbits correspond to the subspaces of $W$ of dimension at most $\min(n,m)$ by Lemma \ref{lem2.4}. To transfer this equality to $\uptau=0$, we use the cofixed modules of $\Q_m(n)$ under $\GL_n(\F_q)$ and under the Borel subgroup, together with the dimension formula  for the Borel subgroup in \cite[Theorem 1.6]{HHN24}.

Second, we construct the linear basis $\E_m(n)$ from the Dickson--Schur polynomials. For a vector $x=(x_1,\dots,x_r)$ of $r$ variables, let
\begin{equation}
\label{eq1.5}
\Delta_r(x):=\det(x_j^{q^{i-1}})_{1\leq i,j\leq r}
\end{equation}
denote the Moore determinant in $\F_q[x_1,\dots,x_r]$, with the convention that $\Delta_0(x):=1$. The Dickson invariants
$d_{0,r},\dots,d_{r-1,r}\in\D_r$ are homogeneous polynomials in $x_1,\dots,x_r$ with $\deg(d_{i,r})=q^r-q^i$ $(0\leq i\leq r-1)$, and
they are the coefficients of the polynomial
\begin{equation}
\label{eq1.6}
L_r(X):=\prod_{(a_1,\dots,a_r)\in\F_q^r}\left(X+\sum_{i=1}^r a_ix_i\right)=X^{q^r}+\sum_{i=0}^{r-1} (-1)^{r-i} d_{i,r}\cdot X^{q^i}.
\end{equation}
In particular, $d_{0,r}=\Delta_r(x)^{q-1}$. For a partition $\uplambda=(\uplambda_1\geq\dots\geq\uplambda_r\geq0)$, the
\textit{Dickson--Schur polynomial} is defined by
\begin{equation}
\label{eq1.7}
 S_\uplambda(x):=\frac{\det\bigl(x_i^{\,q^{\uplambda_j+r-j}}\bigr)_{1\le i,j\le r}}{\det\bigl(x_i^{\,q^{r-j}}\bigr)_{1\le i,j\le r}},
\quad\text{with }  S_{\emptyset}:=1.
\end{equation}
We set $\nabla_0^m:=\{1\}$, and for $1\le r\le m$, we define the \textit{Dickson--Schur family}
\begin{equation}
\label{eq1.8}
 \nabla_r^m:=\Bigl\{S_\uplambda\cdot d_{r-1,r}^{a_1}\cdot d_{r-2,r}^{a_2}\cdots d_{0,r}^{a_r} \mid  m-r\ge\uplambda_1\ge\dots\ge\uplambda_r\ge0,
 \ \ 0\le a_i<q^{\uplambda_i}\Bigr\}\subseteq \D_r,
\end{equation}
which appears in \cite[Section 8]{HHN24}. For each $0\leq r\leq\min(n,m)$, we introduce a graded complete intersection $P_{r,m}$,
called the \textit{Dickson--Schur quotient}, with Hilbert series $\bin{m}{r}_{q,t}$, together with a
deformation $\PP_{r,m}$ of $P_{r,m}$ over $A$ whose generic fibre is the algebra of functions on the Grassmannian $\Gr_r(W)$; see Propositions \ref{prop3.3} and \ref{prop3.5}. 

Theorem \ref{thm3.13} shows that the image of $\nabla_r^m$ under the quotient map $j_{r,m}:\D_r\ra P_{r,m}$ is a basis of
$P_{r,m}$. Next, we construct an $A$-linear map $\wt{s}_{r,m}:\PP_{r,m}\ra\Q_m(n)^{\GL_n(\F_q)}$ by means of
the residue function of $\PP_{r,m}$, and we write $s_{r,m}:\PP_{r,m}\ra Q_{m}(n)^{\GL_n(\F_q)}$ for its reduction modulo $\uptau$. The
map $e_{r,m}:\D_r\ra Q_{m}(n)^{\GL_n(\F_q)}$ is the composite of $j_{r,m}$, the lifting, and $s_{r,m}$, as the following diagram
shows:
$$
\xymatrix@C=3em@R=3em{
  & \PP_{r,m} \ar[r]^(0.35){s_{r,m}} & Q_{m}(n)^{\GL_n(\F_q)} \\
  \D_r \ar[r]^{j_{r,m}} \ar@/^3.8pc/[urr]^{\updelta_{r+1;m}^{n-r}} \ar@/_3.4pc/[urr]_{e_{r,m}}  & P_{r,m} \ar@{-->}[u]_{\text{Lifting}} &
}
$$
The key point is that $\wt{s}_{r,m}(u)$, regarded as a function on $W^n$, recovers $u\in\PP_{r,m}$ at the vectors of rank $r$ and
vanishes at the vectors of higher rank (Lemma \ref{lem4.4}). With the non-degenerate bilinear maps $b_{\btop}$ on $\PP_{r,m}$ and on
$\Q_m(n)$, this property gives a triangular pairing with respect to the rank, which survives reduction modulo $\uptau$. We deduce in
Theorem \ref{thm4.8} that the union $\E_m(n)$ of the sets $$\E_m^r(n):=\{e_{r,m}(f)\mid f\in\nabla_r^m\}$$ is a linear basis of
$Q_{m}(n)^{\GL_n(\F_q)}$, and Theorem \ref{LRS} follows from the degrees of the elements $e_{r,m}(f)$.

Our proof also gives information beyond Theorem \ref{LRS}. Theorem \ref{thm2.14} confirms the consequence of the conjecture pointed out
by Drescher and Shepler \cite{DS20}: the dimension of $Q_{m}(n)^{\GL_n(\F_q)}$ equals the number of $\GL_n(\F_q)$-orbits on
$(\F_{q^m})^n$. Moreover, Proposition \ref{prop3.3} and Theorem \ref{thm3.13} realize $\bin{m}{r}_{q,t}$ as the Hilbert series of the
graded complete intersection $P_{r,m}$, with a basis indexed by the Dickson--Schur family. Finally, the equality
$\dim_{\F_q}(Q_m(n)^H)=\dim_{\F_q}(Q_m(n)_H)$ in Corollary \ref{coro2.11} relates invariants to cofixed spaces, which are the subject of the second conjecture in \cite{LRS17} and are studied for symmetric groups by Pevzner \cite{Pev24}.

The set $\B_m(n)$ of Ha, Hai and Nghia is obtained from $\nabla_r^m$ by the $\updelta$-operators $\updelta_{r+1;m}^{n-r}$, as the
diagram above shows. By \cite[Definition 2.1]{HHN24}, for $a\in\N^+$ and a rational function $h\in \F_q(x_1,\dots,x_c)$ with $c\geq
a-1$, the $\updelta$-operator $\updelta_{a;m}$ is defined by
\begin{equation}
\label{eq1.9}
 \updelta_{a;m}(h)=\frac{1}{\Delta_a(x_1,\dots,x_a)}\det
 \begin{pmatrix}
 x_1&\cdots&x_a\\
 \vdots&&\vdots\\
 x_1^{q^{a-2}}&\cdots&x_a^{q^{a-2}}\\
 x_1^{q^m}h(\wh{x}_1)&\cdots&x_a^{q^m}h(\wh{x}_a)
 \end{pmatrix}\in\F_q(x_1,\dots,x_{c+1}),
\end{equation}
where $h(\wh{x}_j)$ is obtained from $h$ by substituting $x_1,\dots,x_{j-1},x_{j+1},\dots,x_{c+1}$ for the $c$
variables of $h$. In particular, $\updelta_{r+1;m}$ maps $\F_q(x_1,\dots,x_c)$ to
$\F_q(x_1,\dots,x_{c+1})$ for every $c\geq r$, and the $(n-r)$-fold iterate $\updelta_{r+1;m}^{n-r}$ maps $\F_q(x_1,\dots,x_r)$ to
$\F_q(x_1,\dots,x_{n})$. 

Our second main result confirms \cite[Conjecture 8.2]{HHN24}.

\begin{thm}\label{HHN}
The natural image of the set
\begin{equation}
\label{eq1.10}
\B_m(n):=\left\{\updelta_{r+1;m}^{n-r}(f)\mid 0\leq r\leq \min(n,m),\ f\in  \nabla_r^m\right\}
\end{equation}
in $Q_m(n)$ is an $\F_q$-basis of $Q_{m}(n)^{\GL_n(\F_q)}$.
\end{thm}

To prove Theorem \ref{HHN}, we deform the $\updelta$-operator over $A$ by replacing $x_j^{q^m}$ with $x_j^{q^m}+\uptau\cdot x_j$ in
(\ref{eq1.9}). In Corollary \ref{coro5.5}, we prove that the deformed element is a polynomial over $A$ whose reduction modulo $\uptau$ is
$\updelta_{r+1;m}^{n-r}(f)$. In particular, $\updelta_{r+1;m}^{n-r}(f)$ is a polynomial in
$\F_q[x_1,\dots,x_n]$ for every $f\in\D_r$. Propositions \ref{prop5.6} and \ref{prop5.7} show that the image of the deformed element in $\Q_m(n)$ is $\GL_n(\F_q)$-invariant,
and that its values at the vectors of rank at least $r$ agree with those of $\wt{s}_{r,m}(J_{r,m}(f))$, where $J_{r,m}(f)$ is a lift of
$j_{r,m}(f)$. Since an invariant of $\Q_m(n)$ that vanishes at all vectors of rank at least $r$ lies in the
$A$-span of the invariants of lower rank (Proposition \ref{prop4.10}), we obtain
$$\updelta_{r+1;m}^{n-r}(f)\equiv e_{r,m}(f)\quad\text{modulo the span of }\bigcup_{i<r}\E_{m}^i(n)$$
for each $f\in\nabla_r^m$; see Theorem \ref{thm5.8}. Hence, the transition matrix from $\E_m(n)$ to the image of $\B_m(n)$ is block
unitriangular, and Theorem \ref{HHN} follows from Theorem \ref{thm4.8}.

The comparison is explicit in low ranks. The components of rank $1$ of $\B_m(n)$ and $\E_m(n)$ coincide, and both are given by a closed formula; see Example \ref{exam4.11} and Proposition \ref{prop5.9}. For $m\leq n$, the components of rank $m$ of both sets consist of the element $1$. Moreover, Propositions \ref{prop5.3} and \ref{prop5.4} extend \cite[Propositions 2.1 and 3.2]{HHN24} on the $\updelta$-operators, respectively, from $\F_q$ to $A$.

This article is organized as follows. In Section \ref{sec2}, we introduce the deformed algebra $\Q_m(n)$ and prove the dimension
formula for $Q_{m}(n)^{\GL_n(\F_q)}$. In Section \ref{sec3}, we introduce the Dickson--Schur quotients and their deformations, and we
prove that $j_{r,m}(\nabla_r^m)$ is a basis of $P_{r,m}$. Section \ref{sec4} constructs the maps $\wt{s}_{r,m}$ and proves Theorem
\ref{LRS}. Section \ref{sec5} introduces the deformed $\updelta$-operator and proves Theorem \ref{HHN}. Each of Sections \ref{sec3},
\ref{sec4} and \ref{sec5} ends with examples.

\subsection*{Conventions}
For notational simplicity, throughout this article we write $G$ for the general linear group $\GL_n(\F_q)$ and $B$ for the
standard Borel subgroup $B_n(\F_q)$ of upper triangular matrices. We assume that $R$ is a commutative ring with $1$, and $H\leqslant
G$ denotes a subgroup. We denote by $\N$ the set of all nonnegative integers and write $\N^+=\{1,2,3,\dots\}$ for the set of all
positive integers. We write $[n]$ for the set $\{1,2,\dots,n\}$ when $n\in\N^+$. For an ordered subset $I=\{i_1<\cdots<i_r\}\subseteq
[n]$ and a function $h$ in $r$ variables, we write $h(x_I):=h(x_{i_1},\dots,x_{i_r})$ and $\ol{I}:=[n]\setminus I$. For $j\leq c+1$
and a function $h$ in $c$ variables, $h(\wh{x}_j)$ denotes $h(x_1,\dots, x_{j-1},x_{j+1},\dots,x_{c+1})$.

\subsection*{Note} After the first version of this article (37 pages)  was posted on arXiv on 20 December 2026 (\cite{CPR26}), Ha and Hai also posted a preprint to arXiv on 30 December 2026 (\cite{HH26}) that claim to prove the conjectures of Lewis, Reiner and Stanton for all parabolic subgroups of $\GL_n(\F_q)$, including Theorem \ref{LRS}. The two proofs are independent and use different methods. Ha and Hai construct a spanning set by iterated $\updelta$-operators, and reduce it by a Gr\"obner basis argument based on Macdonald's variation of Schur functions. Our proof deforms $Q_m(n)$ over $\F_q[\uptau]$, computes the dimension from the $G$-orbits on the generic fibre, and constructs the basis $\E_m(n)$ by residue maps on the graded complete intersections $P_{r,m}$. \hbo

\section{Deformed Algebras and Dimensions}\label{sec2}
\setcounter{equation}{0}
\renewcommand{\theequation}
{2.\arabic{equation}}
\setcounter{theorem}{0}
\renewcommand{\thetheorem}
{2.\arabic{theorem}}

\noindent The main goal of this section is to determine the dimension of $Q_{m}(n)^{G}$ as an $\F_q$-vector space. To do this, we regard $Q_m(n)$ as the fibre at $\uptau=0$ of a deformed algebra $\Q_m(n)$ over $A$. On the generic fibre, the dimension of the $G$-invariants equals the number of $G$-orbits on a finite set, and we use cofixed modules to transfer this equality to $\uptau=0$.

\subsection{Deformed algebra $\Q_m(n)$}

Recall that $A=\F_q[\uptau]$ is the polynomial ring in an indeterminate $\uptau$ over $\F_q$, graded by $\deg(\uptau)=q^m-1$. We define 
\begin{equation}
F_m(X):=X^{q^m}+\uptau\cdot X\in A[X].
\end{equation}
Clearly, $F_m(X)$ is $\F_q$-linear.  The following quotient $A$-algebra 
\begin{equation}
\Q_m(n):=A[x_1,\dots,x_n]/(F_m(x_1),\dots,F_m(x_n))
\end{equation}
is called the \textit{deformed algebra} of $Q_m(n)$. This algebra plays a central role in this article, because $\Q_m(n)$ can be viewed as a family of $A$-algebras over the line with coordinate $\uptau$, whose fibre at $\uptau=0$ is $Q_m(n)$. We grade $A[x_1,\dots,x_n]$ by
$\deg(x_i)=1$ and $\deg(\uptau)=q^m-1$. Then $F_m(X)$ is homogeneous of degree $q^m$, and $\Q_m(n)$ is a graded $A$-algebra. Since $F_m(\sum_ig_{ij}x_i)=\sum_ig_{ij}F_m(x_i)$ for $g=(g_{ij})\in G$, it follows that the ideal
$(F_m(x_1),\dots,F_m(x_n))$ is $G$-stable, and $G$ acts on $\Q_m(n)$ by degree-preserving automorphisms of $A$-algebras.

We begin with two basic properties of the quotient algebras $A[X]/(F_m)$ and $\Q_m(n)$.

\begin{lem}\label{lem2.1}
$A[X]/(F_m)$ is a free $A$-module with basis $\{1,\ol{X},\dots,\ol{X}^{q^m-1}\}$, where $\ol{X}$ denotes the image of $X$
in $A[X]/(F_m)$.
\end{lem}

\begin{proof}
Since $F_m(X)$ is monic, the division algorithm can be applied to any polynomial $g(X)\in A[X]$. Thus there exist unique
polynomials $s(X),r(X)\in A[X]$ such that $g(X)=F_m(X)\cdot s(X)+r(X)$, where either $r(X)=0$ or $\deg_X(r)<\deg_X(F_m)=q^m$. 
The image of $g(X)$ in $A[X]/(F_m)$ can be expressed as an $A$-linear combination of  $\{1,\ol{X},\dots,\ol{X}^{q^m-1}\}$. Hence, $A[X]/(F_m)$ is spanned by $\{1,\ol{X},\dots,\ol{X}^{q^m-1}\}$ over $A$. For the linear independence, suppose there exist 
$a_0,a_1,\dots,a_{q^{m}-1}\in A$ such that
$$\sum_{i=0}^{q^m-1} a_i\cdot \ol{X}^{i}=0$$
in $A[X]/(F_m)$. Consider $r(X):=\sum_{i=0}^{q^m-1} a_i\cdot X^{i} \in A[X]$. Then $r(X)=h(X)\cdot F_m(X)$ for some $h(X)\in A[X]$.
If $r(X)\neq 0$, then $\deg_X(r)=\deg_X(h)+\deg_X(F_m)\geq q^m$, because $A$ is an integral domain and $F_m(X)$ is monic. This contradiction shows that $r(X)=0$, that is, all coefficients $a_i$ are zero. Therefore,
$\{1,\ol{X},\dots,\ol{X}^{q^m-1}\}$ is linearly independent over $A$.
\end{proof}

\begin{lem}\label{lem2.2}
$\Q_m(n)$ is a free $A$-module with basis $\{\ol{x}_1^{e_1}\cdots \ol{x}_n^{e_n}\mid 0\leq e_i\leq q^m-1\}.$
\end{lem}

\begin{proof}
Since each relation $F_m(x_i)$ involves only the variable $x_i$, there exists a canonical isomorphism of $A$-algebras: 
$$\Q_m(n)\cong \frac{A[x_1]}{(F_m(x_1))}\otimes_A   \frac{A[x_2]}{(F_m(x_2))} \otimes_A \cdots \otimes_A \frac{A[x_n]}{(F_m(x_n))}.$$
By Lemma \ref{lem2.1}, each factor $A[x_i]/(F_m(x_i))$ is a free $A$-module with basis $\{1,\ol{x}_i,\dots,\ol{x}_i^{q^m-1}\}$.
Since a tensor product of free $A$-modules is free, with a basis given by the pure tensors of basis elements of the factors, we deduce that the image of
$$\{\ol{x}_1^{e_1}\otimes \ol{x}_2^{e_2}\otimes\cdots \otimes \ol{x}_n^{e_n}\mid 0\leq e_i\leq q^m-1\}$$
under the canonical isomorphism above forms an $A$-basis of $\Q_m(n)$. 
\end{proof}

For a commutative $A$-algebra $C$, the base change of $\Q_m(n)$ to $C$ is the $C$-algebra $\Q_m(n)\otimes_A C$. Consider the exact sequence given by the defining relations of $\Q_m(n)$: 
$$(F_m(x_1),\dots,F_m(x_n))\ra A[x_1,\dots,x_n]\ra \Q_m(n)\ra0.$$
Since the tensor product functor $-\otimes_A C$ is right exact, we obtain 
\begin{equation}
\label{eq2.3}
\Q_m(n)\otimes_A C\cong C[x_1,\dots,x_n]/(F_m(x_1),\dots,F_m(x_n))
\end{equation}
where the coefficient $\uptau$ of $F_m(X)$ is replaced by its image in $C$. Lemma \ref{lem2.2} implies that both sides of (\ref{eq2.3}) are free $C$-modules with basis the images of $\{x_1^{e_1}\cdots x_n^{e_n}\mid 0\leq e_i\leq q^m-1\}$.

Let $K$ be an algebraic closure of $\F_q(\uptau)$. Through the inclusions
$\F_q\subseteq A\subseteq \F_q(\uptau)\subseteq K$, we regard $K$ as a commutative $A$-algebra. We call
\begin{equation}
\label{eq2.4}
\Q_m(n)\otimes_A K\cong K[x_1,\dots,x_n]/(F_m(x_1),\dots,F_m(x_n))
\end{equation}
the \textit{generic fibre} of $\Q_m(n)$ and $\Q_m(n)\otimes_A (A/\uptau A)=\Q_m(n)/\uptau \Q_m(n)=Q_m(n)$ the \textit{fibre at} $\uptau=0$.
Since $\Q_m(n)$ is a free $A$-module, the map $z\mapsto z\otimes 1$ is an injective homomorphism from $\Q_m(n)$ to
$\Q_m(n)\otimes_A K$, and thus we may regard $\Q_m(n)$ as an $A$-subalgebra of $\Q_m(n)\otimes_A K$.

Now let us consider $F_m(X)$ as a polynomial over $\F_q(\uptau)$ and define $W$ to be the set of all roots of $F_m(X)$ in $K$, that is, $W:=\{w\in K\mid F_m(w)=0\}$. Since $F'_m(X)=\uptau$ is a nonzero constant, $F_m(X)$ and $F'_m(X)$ have no common root. Hence, $F_m(X)$ has $q^m$ distinct roots in $K$, that is, $|W|=q^m$ and 
\begin{equation}
\label{eq2.5}
F_m(X)=\prod_{w\in W}(X-w).
\end{equation}
Since $F_m(X)$ is $\F_q$-linear, $W$ is an $\F_q$-subspace of $K$, and $|W|=q^m$ implies that $\dim_{\F_q}(W)=m$.

\subsection{Generic fibre $\Q_m(n)\otimes_A K$}

The Cartesian product $W^n$ of $n$ copies of $W$ is a finite set with $q^{mn}$ elements, and as
an $\F_q$-vector space, $W^n$ is the direct sum of $n$ copies of $W$. We write $\Map(W^n,K)$ for the set of all functions (not necessarily linear) from $W^n$ to $K$, which is a commutative $K$-algebra under pointwise addition, multiplication,
and scalar product, with identity the constant function $1$. 

For $w\in W$, let $\upchi_w\in\Map(W,K)$ be the characteristic function of $w$, that is, $\upchi_w(w)=1$ and $\upchi_w(z)=0$ for all $z\neq w$ in $W$. We observe that $\upchi_w$ is given by the polynomial
\begin{equation}
\label{eq2.6}
\upchi_w(X)=\frac{F_m(X)}{\uptau\cdot (X-w)}.
\end{equation}
Indeed, write $s_w(X)$ for the right side of (\ref{eq2.6}). Then $F_m(X)=\uptau\cdot s_w(X)\cdot (X-w)$, and differentiating gives
$\uptau=F_m'(X)=\uptau\cdot s'_w(X)\cdot (X-w)+\uptau\cdot s_w(X)$. Thus
$s'_w(X)\cdot (X-w)+s_w(X)=1$, which gives $s_w(w)=1$. By (\ref{eq2.5}), we also have $s_w(u)=0$ for $u\in W\setminus\{w\}$. Hence,
$s_w$ and $\upchi_w$ agree as functions on $W$. More generally, for a vector  $v=(v_1,\dots,v_n)\in W^n$, we let $\upchi_v\in \Map(W^n,K)$
be  the characteristic function of $v$. Then
\begin{equation}
\label{eq2.7}
\upchi_v(u)=\prod_{i=1}^n \upchi_{v_i}(u_i).
\end{equation}
 for $u=(u_1,\dots,u_n)\in W^n$.
These characteristic functions $\upchi_v$ $(v\in W^n)$ are pairwise orthogonal idempotents and form a $K$-basis of $\Map(W^n,K)$.
Hence, $\dim_K(\Map(W^n,K))=|W^n|=q^{mn}$, and  $\Map(W^n,K)$ is isomorphic to the product $K^{q^{mn}}$ of $q^{mn}$ copies of $K$.

To realize the generic fibre $\Q_m(n)\otimes_A K$ via $\Map(W^n,K)$, we note that every polynomial $f\in K[x_1,\dots,x_n]$ can be evaluated at a point $v=(v_1,\dots,v_n)\in W^n$ by setting $x_i=v_i$. Since $F_m(v_i)=0$ for all $i$, we deduce that
$f(v)=0$ for all $f\in (F_m(x_1),\dots,F_m(x_n))$. This means that the value $f(v)$ depends only on
the image of $f$ in $\Q_m(n)\otimes_A K$ via (\ref{eq2.4}). Therefore, we obtain a well-defined homomorphism of $K$-algebras:
\begin{equation}
\ev: \Q_m(n)\otimes_A K\ra \Map(W^n,K)
\end{equation}
that sends the image of $f$ to the function in $\Map(W^n,K)$ defined by $v\mapsto f(v)$ for $v\in W^n$. 
Lemma \ref{lem2.3} below shows that $\ev$ is an isomorphism of $K$-algebras.

The group $G$ acts on $W^n$ from the right by
\begin{equation}
W^n\times G\ra W^n, \quad (v,g)\mapsto v\cdot g
\end{equation}
where $(v\cdot g)_j:=\sum_i v_i g_{ij}$ and $g=(g_{ij})\in G$. In other words, an element $v\in W^n$ is regarded as a row vector and
multiplied by $g$. We also consider the induced left action of $G$ on $\Map(W^n,K)$ as a group of $K$-algebra automorphisms:
\begin{equation}
G\times \Map(W^n,K)\ra \Map(W^n,K)
\end{equation}
by $(g\cdot f)(v):=f(v\cdot g)$ for $g\in G, f\in \Map(W^n,K)$, and $v\in W^n$. Thus, a function $f\in \Map(W^n,K)$ is $G$-invariant if and only if $f(v\cdot g)=f(v)$ for all $g\in G$ and $v\in W^n$, that is, if and only if $f$ is constant on the $G$-orbits in $W^n$.

\begin{lem}\label{lem2.3}
The map $\ev$  is a $G$-equivariant isomorphism. 
\end{lem}

\begin{proof}
Since $\Q_m(n)\otimes_A K$ and $\Map(W^n,K)$ both have dimension  $q^{mn}$ over $K$, it suffices to show that
$\ev$ is surjective. Given any $v=(v_1,\dots,v_n)\in W^n$, it follows from (\ref{eq2.7}) that the image of the element
$\upchi_v(x):=\prod_{i=1}^n \upchi_{v_i}(x_i)$ of $\Q_m(n)\otimes_AK$ under $\ev$ is the characteristic function $\upchi_v\in \Map(W^n,K)$. Hence, $\ev$ is surjective and thus an isomorphism. To prove that $\ev$ is $G$-equivariant, let $g\in G$ and $f\in \Q_m(n)\otimes_A K$. Then $(g \cdot f)(x_1,\dots, x_n)=f(g(x_1),\dots,g(x_n))$ with $g(x_j)=\sum_i g_{ij}x_i$. Evaluating at $v=(v_1,\dots,v_n)\in W^n$ gives  
$(\ev(g\cdot f))(v)=f(\sum g_{i1}v_i,\dots,\sum g_{in}v_i)=\ev(f)(v\cdot g)=(g\cdot \ev(f))(v).$
This proves that $\ev$ is $G$-equivariant.
\end{proof}

For $v=(v_1,\dots,v_n)\in W^n$, we write $\ideal{v}$ for the subspace of $W$ spanned by $\{v_1,\dots,v_n\}$.
The dimension of $\ideal{v}$ over $\F_q$ is called the \textit{rank} of $v$ and denoted by $\rank(v)$. 
Clearly, $\rank(v)=\dim_{\F_q}\ideal{v}\leq \min(n,m)$. We write $[v]_G$ for the $G$-orbit of $v$ in $W^n$.

\begin{lem}\label{lem2.4}
Let $v$ and $w$ be two vectors in $W^n$. Then $[v]_G=[w]_G$ if and only if $\ideal{v}=\ideal{w}$.
\end{lem}

\begin{proof}
Assume that $v=(v_1,\dots,v_n)$ with $v_i\in W$. Let $\upvarphi_v:\F_q^n\ra W$ be the $\F_q$-linear map defined by
$a:=(a_1,\dots,a_n)\mapsto \sum_{j}a_jv_j$. Then the image of $\upvarphi_v$ is $\ideal{v}$, and $v$ is determined by $\upvarphi_v$. For $g=(g_{ij})\in G$, we have
$$\upvarphi_{v\cdot g}(a)=\sum_{j}a_j(v\cdot g)_j=\sum_{j}a_j\sum_i v_ig_{ij}=\sum_i v_i(g\cdot a)_i=\upvarphi_{v}(g\cdot a).$$
This means that $\upvarphi_{v\cdot g}=\upvarphi_{v}\circ g$. If $w=v\cdot g$, then $\ideal{w}=\upvarphi_{w}(\F_q^n)=
\upvarphi_{v}(g(\F_q^n))=\ideal{v}$.

Conversely, suppose that $\ideal{v}=\ideal{w}=U$. Let $s$ be the dimension of $U$ and $u_1,\dots,u_s$ be a basis of $U$.
Choose $\upalpha_i, \upbeta_i\in \F_q^n$ such that $\upvarphi_v(\upalpha_i)=u_i=\upvarphi_w(\upbeta_i)$ for $i=1,\dots,s$.
Choose bases $\{\upalpha_{s+1},\dots, \upalpha_n\}$ of $\ker(\upvarphi_v)$ and $\{\upbeta_{s+1},\dots, \upbeta_n\}$ of $\ker(\upvarphi_w)$. Then $\{\upalpha_{1},\dots, \upalpha_n\}$ and $\{\upbeta_{1},\dots, \upbeta_n\}$ are both bases of $\F_q^n$. Let $g\in G$ be the matrix with $g(\upbeta_i)=\upalpha_i$ for $i=1,\dots,n$. Then
$\upvarphi_{v\cdot g}(\upbeta_i)=(\upvarphi_{v}\circ g)(\upbeta_i)=\upvarphi_{v} (g(\upbeta_i))=\upvarphi_{v} (\upalpha_i)=\upvarphi_w(\upbeta_i)$,
which implies that $w=v\cdot g$. Hence, $[w]_G=[v]_G$.
\end{proof}

For a subgroup $H\leqslant G$, we write $W^n\aslash H$ for the set of $H$-orbits in $W^n$, and $|W^n\aslash H|$ for the number of these orbits.

\begin{prop}\label{prop2.5}
$\dim_K(\Q_m(n)\otimes_A K)^{G}=|W^n\aslash{G}|=\sum_{r=0}^{\min(n,m)} \bin{m}{r}_{q}.$
\end{prop}

\begin{proof}
By Lemma \ref{lem2.3}, $(\Q_m(n)\otimes_A K)^{G}\cong \Map(W^n,K)^G$. The latter is isomorphic to $\Map(W^n\aslash{G},K)$, because a function $f\in \Map(W^n,K)$ is $G$-invariant if and only if it is constant on $G$-orbits in $W^n$. Note that $\Map(W^n\aslash{G},K)\cong K^{|W^n\aslash{G}|}$. Thus
$$\dim_K (\Q_m(n)\otimes_A K)^{G}=\dim_K\Map(W^n\aslash{G},K)=|W^n\aslash{G}|.$$
Moreover, every subspace of $W$ of dimension at most $\min(n,m)$ is of the form $\ideal{v}$ for some $v\in W^n$. Hence, Lemma \ref{lem2.4} implies that the number of $G$-orbits in $W^n$ equals the number of $\F_q$-subspaces of $W$ of dimension at most $\min(n,m)$. Since $\dim_{\F_q}(W)=m$, the space $W$ has $\bin{m}{r}_{q}$ subspaces of dimension $r$. Therefore, summing these numbers over $0\leq r\leq\min(n,m)$ gives the formula for $|W^n\aslash{G}|$.
\end{proof}

\subsection{Cofixed modules}\label{subsec2.3}

We say that an $A$-module $N$ is \textit{graded} if $N=\bigoplus_{d\in\Z} N_d$ for $\F_q$-subspaces $N_d$ with $\uptau \cdot N_d\subseteq N_{d+q^m-1}$. Throughout, all graded $A$-modules are assumed to be bounded below, that is, $N_d=0$ for all sufficiently small $d$. For a
graded $A$-module $N$, the quotient module $N/\uptau N$ is a graded vector space over $\F_q$.

Let $N$ be a graded $A$-module, and let $b_1,\dots,b_s\in N$ be homogeneous elements whose images $\ol{b}_1,\dots,\ol{b}_s$ in $N/\uptau N$ form an $\F_q$-basis. By the graded Nakayama lemma, $b_1,\dots,b_s$ generate $N$ as an $A$-module. For completeness, we include the argument. Let $Z$ be the $A$-submodule of $N$ generated by $b_1,\dots,b_s$. We use induction on $d$ to show that $N_d\subseteq Z$, and the case $N_d=0$ for sufficiently small $d$ is trivial. Let $z\in N_d$, and write the image of $z$ in $N/\uptau N$ as $\sum_i c_i\ol{b}_i$ with $c_i\in\F_q$. Since $z$ and $\ol{b}_i$ are homogeneous, we may assume that $c_i=0$ unless $\deg(b_i)=d$. Thus
$z-\sum_{i} c_ib_i\in \uptau N\cap N_d=\uptau N_{d-(q^m-1)}$, that is,
$z=\sum_{i} c_ib_i+ \uptau w$ for some $w\in N_{d-(q^m-1)}$. Since $q^m-1\geq 1$, the induction hypothesis gives $w\in Z$, and hence, $z\in Z$.

\begin{lem}\label{lem2.6}
Let $N$ be a graded $A$-module, and let $b_1,\dots,b_s\in N$ be homogeneous elements whose images form an $\F_q$-basis of $N/\uptau N$.
\begin{enumerate}
  \item If $\uptau$ is a non-zerodivisor on $N$, then $N$ is a free $A$-module with basis $\{b_1,\dots, b_s\}$.
  \item $\dim_{K}(N\otimes_A K)\leq s$, with equality if and only if $N$ is free.
\end{enumerate}
\end{lem}

\begin{proof}
(1) Since $b_1,\dots,b_s$ generate $N$, it suffices to show that $b_1,\dots,b_s$ are linearly independent over $A$. Assume by way of
contradiction that there exists a relation $\sum_i f_i\cdot b_i=0$ with $f_i\in A$ not all zero. Let $\uptau^k$ be the largest power of
$\uptau$ that divides all $f_i$, and write $f_i=\uptau^k\cdot\wt{f}_i$. Then $\uptau^k\cdot\sum_i\wt{f}_i\cdot b_i=0$, and since $\uptau$ is a
non-zerodivisor on $N$, it follows that $\sum_i\wt{f}_i\cdot b_i=0$. Reducing modulo $\uptau$ gives $\sum_i\wt{f}_i(0)\cdot\ol{b}_i=0$ in
$N/\uptau N$. Since $\ol{b}_1,\dots,\ol{b}_s$ are linearly independent, we deduce that $\wt{f}_i(0)=0$, that is, $\uptau$ divides every
$\wt{f}_i$. This contradicts the choice of $k$. Hence, $b_1,\dots,b_s$ are linearly independent over $A$.

(2) Consider the standard surjective homomorphism $\uppi: A^s\ra N$ that sends the $i$-th basis vector to $b_i$. Then
$\uppi\otimes K: K^s\ra N\otimes_A K$ is also surjective as a $K$-linear map. Thus
$$\dim_{K}(N\otimes_A K)\leq \dim_K(K^s)=s.$$
If $N$ is free, then the rank of $N$ equals $\dim_{\F_q}(N/\uptau N)=s$, and hence,
$N\otimes_A K$ has dimension $s$ over $K$. Conversely, if the equality holds, then 
$\uppi\otimes K$ is injective, because it is a surjective map between $K$-vector spaces of the same dimension $s$.
Let $\upalpha\in A^s\subseteq K^s$ with $\uppi(\upalpha)=0$. Then $(\uppi\otimes K)(\upalpha)=0$, which gives $\upalpha=0$. Therefore, $\uppi$ is
an isomorphism and $N$ is free.
\end{proof}

For a subgroup $H\leqslant G$ and an $R$-module $N$ on which $G$ acts $R$-linearly, we write $\Delta_H(N):=\ideal{h\cdot b-b\mid h\in H, b\in N}$.
The \textit{cofixed module} of $H$ on $N$ is defined as
\begin{equation}
N_H:=N/\Delta_H(N)=N/\ideal{h\cdot b-b\mid h\in H, b\in N}
\end{equation}
which is the largest quotient of $N$ on which $H$ acts trivially. If $N$ is graded and $H$ preserves degrees, then $N_H$ is also graded. 

The following result shows that cofixed modules are compatible with passage to the generic fibre and to the fibre at $\uptau=0$.

\begin{lem}\label{lem2.7}
$\Q_m(n)_H/\uptau \Q_m(n)_H\cong Q_m(n)_H$ and $\Q_m(n)_H\otimes_A K\cong (\Q_m(n)\otimes_A K)_H$.
\end{lem}

\begin{proof}
Let $\uppi: \Q_m(n)\ra \Q_m(n)/\uptau\Q_m(n)=Q_m(n)\ra Q_m(n)_H$ be the composite map of the reduction modulo $\uptau$ and the
standard surjective homomorphism. The map $\uppi$ is a surjective homomorphism of $A$-modules.
The composite $\uppsi: \Q_m(n)\ra \Q_m(n)_H\ra \Q_m(n)_H/\uptau \Q_m(n)_H$ is also a surjective
 $A$-module homomorphism. These two maps $\uppi$ and $\uppsi$ have the same kernel $\Delta_H(\Q_m(n))+\uptau \Q_m(n)$. Hence, $\Q_m(n)_H/\uptau \Q_m(n)_H\cong Q_m(n)_H$.

For the second isomorphism, we start with the exact sequence $\Delta_H(\Q_m(n))\ra \Q_m(n)\ra \Q_m(n)_H\ra 0$.
As the tensor product functor $-\otimes_A K$ is right exact, it follows that
$$\Delta_H(\Q_m(n))\otimes_A K\ra \Q_m(n)\otimes_A K\ra \Q_m(n)_H\otimes_A K\ra 0$$
is also exact. Since $K$ is a torsion-free module over the principal ideal domain $A$, the module $K$ is flat over $A$. Hence, the map
$\Delta_H(\Q_m(n))\otimes_A K\ra\Q_m(n)\otimes_AK$ is injective, and its image is $\Delta_H(\Q_m(n)\otimes_A K)$. Thus
\begin{equation*}
\Q_m(n)_H\otimes_A K\cong \frac{\Q_m(n)\otimes_A K}{\Delta_H(\Q_m(n))\otimes_A K}\cong  \frac{\Q_m(n)\otimes_A K}{\Delta_H(\Q_m(n)\otimes_A K)}=(\Q_m(n)\otimes_A K)_H.\qedhere
\end{equation*}
\end{proof}

\begin{lem}\label{lem2.8}
$\dim_K(\Q_m(n)\otimes_A K)_H=|W^n\aslash{H}|$.
\end{lem}

\begin{proof}
By Lemma \ref{lem2.3}, we may replace $\Q_m(n)\otimes_A K$ with $\Map(W^n,K)$ and compute the dimension of
$\Map(W^n,K)_H$. Consider the $K$-linear map  $\uplambda: \Map(W^n,K)\ra \Map(W^n\aslash{H},K)$ defined by
$$\uplambda(f)([v]_H):=\sum_{u\in[v]_H} f(u).$$
For $w\in W^n$, the value $\uplambda(\upchi_w)([v]_H)=\sum_{u\in[v]_H} \upchi_w(u)$ is $1$ if $[v]_H=[w]_H$, and $0$ otherwise. Thus $\uplambda(\upchi_w)$ is the characteristic function of $[w]_H$, and hence, $\uplambda$ is surjective. Since $H$ permutes the elements of each $H$-orbit, we have $\uplambda(h\cdot f-f)=0$ for $h\in H$ and $f\in\Map(W^n,K)$, that is, $\Delta_H(\Map(W^n,K))\subseteq \ker(\uplambda)$.
Conversely, $\ker(\uplambda)$ is spanned by the differences $\upchi_w-\upchi_v$ with $w$ and $v$ in the same $H$-orbit. If $w=v\cdot h^{-1}$ with $h\in H$, then $\upchi_w=h\cdot\upchi_v$, and thus $\upchi_w-\upchi_v=h\cdot \upchi_v-\upchi_v\in\Delta_H(\Map(W^n,K))$.  Hence, $\ker(\uplambda)=\Delta_H(\Map(W^n,K))$ and
$$\Map(W^n,K)_H=\frac{\Map(W^n,K)}{\Delta_H(\Map(W^n,K))}\cong \Map(W^n\aslash{H},K).$$
Therefore, $\dim_K(\Q_m(n)\otimes_A K)_H=\dim_K\Map(W^n,K)_H=\dim_K \Map(W^n\aslash{H},K)=|W^n\aslash{H}|$.
\end{proof}

For a graded free $R$-module $Z$  with a homogeneous basis $\{z_1,\dots, z_{s-1},z_{\btop}\}$ such that 
$\deg(z_{\btop})>\deg(z_i)$ for all $i=1,\dots,s-1$, the following $R$-map
\begin{equation}
c_{\btop}: Z\ra R,\quad z\mapsto c_{\btop}(z)
\end{equation}
is called the \textit{residue function} of $Z$ with respect to $\{z_1,\dots, z_{s-1},z_{\btop}\}$, where $c_{\btop}(z)$ denotes the coefficient of $z_{\btop}$ in the expansion of $z$ in this basis.  
Moreover, if $Z$ is an $R$-algebra, the residue function
$c_{\btop}$ induces an $R$-bilinear map
\begin{equation}
b_{\btop}: Z\times Z\ra R,\quad (y,z)\mapsto c_{\btop}(yz).
\end{equation}
Recall that an $R$-bilinear map $\upbeta:Z\times Z\ra R$ is \textit{non-degenerate} if $\det[\upbeta(z_i,z_j)]_{ij}$ is invertible in $R$. This condition does not depend on the choice of the basis. We will apply these definitions to $\Q_m(n)$ and $Q_m(n)$ below, and to the Dickson--Schur quotients in Section \ref{sec4}.

By Lemma \ref{lem2.2}, the monomial basis of $\Q_m(n)$ has a unique element $(\ol{x}_1\cdots \ol{x}_n)^{q^m-1}$ of top degree. Thus for $z\in\Q_m(n)$, $c_{\btop}(z)$ is the coefficient of this top monomial in $z$. Similarly, for $u\in Q_m(n)$, $c_{\btop}(u)\in\F_q$ is the coefficient of $(x_1\cdots x_n)^{q^m-1}$ in $u$. The maps $c_{\btop}$ and $b_{\btop}$ extend $K$-linearly
from $\Q_m(n)$ to $\Q_m(n)\otimes_A K$, and the following result describes $c_{\btop}$ on $\Q_m(n)\otimes_A K$.

\begin{lem}\label{lem2.9}
For $f\in \Q_m(n)\otimes_A K$, we have
$$c_{\btop}(f)=\uptau^{-n}\sum_{v\in W^n} f(v).$$
In particular, $c_{\btop}(g\cdot z)=c_{\btop}(z)$ for all $g\in G$ and $z\in \Q_m(n)$. 
\end{lem}

\begin{proof}
By Lemma \ref{lem2.3}, we may write $f=\sum_{v\in W^n} f(v)\cdot \upchi_v(x)$, where $\upchi_v(x)=\prod_{i=1}^n\upchi_{v_i}(x_i)$ is the element in the proof of Lemma \ref{lem2.3}. Since each factor $\upchi_{v_j}(x_j)$ is a polynomial in $x_j$ of degree 
$q^m-1$, $\upchi_v(x)$ is a $K$-combination of monomials $x_1^{e_1}\cdots x_n^{e_n}$ with every $0\leq e_i\leq q^m-1$.
By (\ref{eq2.6}), the leading term of $\upchi_{v_j}(x_j)$ is $\uptau^{-1}x_j^{q^m-1}$. Thus the leading term
of $\upchi_v(x)$ is $\prod_{j=1}^n\left(\uptau^{-1}x_j^{q^m-1}\right)$, and hence, $c_{\btop}(\upchi_v(x))=\uptau^{-n}$. Therefore,
$c_{\btop}(f)=\uptau^{-n}\sum_{v\in W^n} f(v).$ Since $G$ permutes $W^n$, we have $\sum_{v}(g\cdot f)(v)=\sum_{v}f(v\cdot g)=\sum_vf(v)$ for $g\in G$. Thus $c_{\btop}(g\cdot z)=c_{\btop}(z)$ for all $g\in G$ and $z\in \Q_m(n)$.
\end{proof}

\begin{lem}\label{lem2.10}
The maps $b_{\btop}$ on $\Q_m(n)$ and $Q_m(n)$ both are non-degenerate and $G$-invariant. 
\end{lem}

\begin{proof}
Since $G$ acts on $\Q_m(n)$ by algebra automorphisms, Lemma \ref{lem2.9} implies that
$b_{\btop}(gy, gz)=c_{\btop}(g(yz))=c_{\btop}(yz)=b_{\btop}(y,z)$ for $g\in G$ and $y,z\in \Q_m(n)$. Thus $b_{\btop}$ on $\Q_m(n)$ is $G$-invariant. Reducing Lemma \ref{lem2.9} modulo $\uptau$, we obtain $c_{\btop}(g\cdot u)=c_{\btop}(u)$ for all $g\in G$ and $u\in Q_m(n)$, and the same argument shows that $b_{\btop}$ on $Q_m(n)$ is $G$-invariant.

To prove that $b_{\btop}$ on $\Q_m(n)$ is non-degenerate, we first consider the case of one variable. Suppose that $0\leq i,j\leq q^m-1$.
If $i+j<q^m-1$, then $c_{\btop}(x^{i+j})=0$; if $i+j=q^m-1$, then $c_{\btop}(x^{i+j})=c_{\btop}(x^{q^m-1})=1$; if $i+j\geq q^m$, then
$x^{i+j}=-\uptau x^{i+j-q^m+1}$, which is of degree $\leq q^m-1$, and with equality only for $i=j=q^m-1$. Thus, with respect
to the basis $\{1,x,\dots,x^{q^m-1}\}$ in the first argument and the basis $\{x^{q^m-1},\dots,x,1\}$ in the second argument, the matrix of $b_{\btop}$ is lower triangular with ones on the diagonal. Hence, the matrix $[c_{\btop}(x^{i+j})]_{i,j}$ of $b_{\btop}$ with respect to the monomial basis has determinant $\pm1$. For $n$ variables, the matrix of $b_{\btop}$ with respect to the monomial basis is the Kronecker product of $n$ copies of
the matrix for one variable. Therefore, its determinant is again $\pm 1$, and $b_{\btop}$ on $\Q_m(n)$ is non-degenerate over $A$. Reducing modulo $\uptau$, we deduce that $b_{\btop}$ on $Q_m(n)$ is non-degenerate over $\F_q$.
\end{proof}

\begin{coro}\label{coro2.11}
For every subgroup $H\leqslant G$, $\dim_{\F_q}(Q_m(n)^H)=\dim_{\F_q}(Q_m(n)_H)$.
\end{coro}

\begin{proof}
Let $Q_m^*(n)$ be the dual space of $Q_m(n)$. Consider the action of $G$ on $Q_m^*(n)$ defined by
$(g\uplambda)(v)=\uplambda(g^{-1}v)$ for $g\in G, \uplambda\in Q_m^*(n)$, and $v\in Q_m(n)$. Since $b_{\btop}$ is non-degenerate by Lemma \ref{lem2.10}, the linear map
$$\Phi:Q_m(n)\ra Q_m^*(n), \quad u\mapsto b_{\btop}(u,-)$$
is bijective. Since $b_{\btop}$ is also $G$-invariant, we have
$b_{\btop}(gu,v)=b_{\btop}(u,g^{-1}v)$ for all $g\in G$ and $u,v\in Q_m(n)$, that is, $\Phi(gu)=g\cdot\Phi(u)$. Hence, $\Phi$ is a $G$-equivariant bijection, and it maps $Q_m(n)^H$ onto $Q_m^*(n)^H$. 
Moreover, a linear function $\uplambda\in Q_m^*(n)$ is $H$-invariant if and only if $\uplambda(h^{-1}v)=\uplambda(v)$ for $h\in H$ and $v\in Q_m(n)$. Equivalently, $\uplambda$ vanishes on the subspace spanned by all
$h\cdot v-v$. Thus $Q_m^*(n)^H$ is the dual space of $Q_m(n)_H$. Therefore, 
$\dim_{\F_q}(Q_m(n)^H)=\dim_{\F_q}(Q_m^*(n)^H)=\dim_{\F_q} (Q_m(n)_H)$.
\end{proof}

\begin{prop}\label{prop2.12}
$\dim_{\F_q}(Q_m(n)^{B})=|W^n\aslash{B}|.$
\end{prop}

\begin{proof}
We write $\upbeta(n,m)$ for $\dim_{\F_q}(Q_m(n)^{B})$ and $b(n,m)$ for $|W^n\aslash{B}|$. By \cite[Theorem 1.6]{HHN24}, $\upbeta(n,m)$ satisfies $\upbeta(n,0)=1, \upbeta(1,m)=[m]_q+1$, and $\upbeta(n,m)=\upbeta(n-1,m)+[m]_q\cdot \upbeta(n-1,m-1)$ for all
$n\geq 2$ and $m\in\N^+$. Clearly, $\upbeta(n,m)$ is uniquely determined by these three conditions. Thus, it suffices to show that  $b(n,m)$ also satisfies these conditions. The first condition $b(n,0)=1$ is immediate, because $W=\{0\}$ if $m=0$. If $n=1$, then $B=\F_q^\times$, and the $B$-orbits on $W$ are $\{0\}$ and the sets $U\setminus\{0\}$
for the $[m]_q$ lines $U\subseteq W$. Thus $b(1,m)=[m]_q+1$.

Now we may assume that $n\geq 2$. Let $g=(g_{ij})\in B$ and $v=(v_1,\dots,v_n)\in W^n$. Then $(v\cdot g)_1=g_{11}v_1$ and $(v\cdot g)_j=\sum_{i=1}^j g_{ij}v_i$. Since $g_{11}\neq0$, the subspace
$\ideal{v_1}$ of $W$, which is either $0$ or a line, is constant on the $B$-orbit of $v$. Thus we may determine the number of $B$-orbits
separately for each value of $\ideal{v_1}$. Let $B_{n-1}$ be the upper triangular subgroup of $\GL_{n-1}(\F_q)$, and let $\uppi: B\ra B_{n-1}$ be the surjective homomorphism that deletes the first row and the first column of a matrix in $B$.

\textsc{Case 1: }$\ideal{v_1}=0$. In this case, $(v\cdot g)_j=\sum_{i=2}^j g_{ij}v_i$. Thus $B$ acts on $(v_2,\dots,v_n)\in W^{n-1}$ through $\uppi$. Since $\uppi$ is surjective, these $B$-orbits correspond to the $b(n-1,m)$  orbits
of $B_{n-1}$ on $W^{n-1}$.

\textsc{Case 2: }$\ideal{v_1}=U$ is a line. Let us fix a line $U$ in $W$ and write $\mathcal{X}_U=\{v\in W^n\mid \ideal{v_1}=U\}$, which is a union of $B$-orbits. The quotient space $W/U$ is an $\F_q$-vector space of dimension $m-1$, and $B_{n-1}$ acts on
$(W/U)^{n-1}$ in the standard way. Thus $B_{n-1}$ has $b(n-1,m-1)$ orbits on $(W/U)^{n-1}$. For $v\in \mathcal{X}_U$ and $g\in B$, we have $\ol{(v\cdot g)_j}=\sum_{i=2}^jg_{ij}\ol{v}_i$ for $j\geq2$, because $v_1\in U$. Hence, the map
sending the $B$-orbit of $v=(v_1,\dots,v_n)$ in $\mathcal{X}_U$ to the $B_{n-1}$-orbit of $(\ol{v}_2,\dots,\ol{v}_n)$ in $(W/U)^{n-1}$ is well defined and surjective. This map is also injective. Indeed, let $v,w\in \mathcal{X}_U$, and suppose that $(\ol{w}_2,\dots,\ol{w}_n)$ is obtained from
$(\ol{v}_2,\dots,\ol{v}_n)$ by $\wt{g}=(\wt{g}_{ij})\in B_{n-1}$. Then $w_j-\sum_{i=2}^j\wt{g}_{ij}v_i=c_jv_1$ for some $c_j\in\F_q$ $(j\geq2)$, and
$w_1=c_1v_1$ for some $c_1\in\F_q^\times$, because $v_1$ and $w_1$ both span $U$. The matrix $g\in B$ with $g_{11}=c_1$, $g_{1j}=c_j$ and
$\uppi(g)=\wt{g}$ satisfies $v\cdot g=w$. Thus $\mathcal{X}_U$ consists of $b(n-1,m-1)$ orbits of $B$. Since distinct lines give disjoint sets $\mathcal{X}_U$ and $W$ has $[m]_q$ lines, Case 2 contributes $[m]_q\cdot b(n-1,m-1)$ orbits of $B$.

Combining the two cases, we obtain $b(n,m)=b(n-1,m)+[m]_q\cdot b(n-1,m-1)$. 
\end{proof}

\begin{coro}\label{coro2.13}
$\Q_m(n)_{B}$ is a free $A$-module. 
\end{coro}

\begin{proof}
By Lemma \ref{lem2.7}, Corollary \ref{coro2.11} and Proposition \ref{prop2.12}, we have 
$$\dim_{\F_q}\left(\Q_m(n)_{B}/\uptau \Q_m(n)_{B}\right)=\dim_{\F_q}\left(Q_m(n)_{B}\right)=|W^n\aslash{B}|.$$ It follows from Lemma \ref{lem2.8}  that $|W^n\aslash{B}|=\dim_K(\Q_m(n)\otimes_A K)_{B}.$ Applying Lemma \ref{lem2.7} again, we obtain $(\Q_m(n)\otimes_A K)_{B}\cong \Q_m(n)_{B}\otimes_A K$. Thus $\dim_{\F_q}\left(\Q_m(n)_{B}/\uptau \Q_m(n)_{B}\right)=\dim_K(\Q_m(n)_{B}\otimes_A K)$, and the second statement of
Lemma \ref{lem2.6} shows that $\Q_m(n)_{B}$ is free.
\end{proof}

Now we can determine the dimension of $Q_m(n)^G$.

\begin{thm}\label{thm2.14}
$\dim_{\F_q}(Q_m(n)^{G})=\sum_{r=0}^{\min(n,m)} \bin{m}{r}_{q}.$
\end{thm}

\begin{proof}
We first note that the cofixed module $\Q_m(n)_{G}$ can be embedded into  $\Q_m(n)_{B}$ via the following relative transfer map:
$$s_B^G: \Q_m(n)_{G}\ra \Q_m(n)_{B},\quad [z]_{G}\mapsto \frac{1}{[G: B]}\cdot \sum_{g\in B\backslash G}[gz]_B,$$
where $[z]_H$ denotes the image of $z\in \Q_m(n)$ in $\Q_m(n)_H$ for a subgroup $H\leqslant G$. Since $B$ contains a Sylow $p$-subgroup of $G$, the index $[G:B]$ is prime to $p$, and hence, $[G:B]\in\F_q^\times$. The sum does not depend on the choice of the representatives $g$, because $[g'gz]_B=[gz]_B$ for
$g'\in B$, and it does not depend on the choice of $z$, because $g\mapsto gh$ permutes $B\backslash G$ for $h\in G$. Thus $s_B^G$ is a
well-defined $A$-linear map. Let $r_B^G: \Q_m(n)_{B}\ra \Q_m(n)_{G}$ be the $A$-linear map induced by the natural map from $\Q_m(n)$ to
$\Q_m(n)_G$. Then $r_B^G([z]_B)=[z]_G$. Since $[gz]_G=[z]_G$ for every $g\in G$, we deduce that
$(r_B^G\circ s_B^G)([z]_G)=\frac{1}{[G: B]}\cdot  [G:B]\cdot [z]_G=[z]_G$. Hence, $s_B^G$ is injective, because it has a left inverse
$r_B^G$.

Since $A$ is an integral domain and $\Q_m(n)_{B}$ is a free $A$-module by Corollary \ref{coro2.13}, the element $\uptau$ is a non-zerodivisor on $\Q_m(n)_{B}$. Since $s_B^G$ is injective and $A$-linear, $\uptau$ is also a non-zerodivisor on $\Q_m(n)_{G}$. By the first statement of Lemma \ref{lem2.6},
$\Q_m(n)_{G}$ is a free $A$-module, and the second statement of Lemma \ref{lem2.6} gives
$\dim_K(\Q_m(n)_{G}\otimes_A K)=\dim_{\F_q}(\Q_m(n)_{G}/\uptau \Q_m(n)_{G}).$
By Lemma \ref{lem2.7} and Corollary \ref{coro2.11}, we have 
$$\dim_{\F_q}(\Q_m(n)_{G}/\uptau \Q_m(n)_{G})=\dim_{\F_q} (Q_m(n)_G)=\dim_{\F_q}(Q_m(n)^G).$$
It follows from Lemmas \ref{lem2.7} and \ref{lem2.8} that $\dim_K(\Q_m(n)_{G}\otimes_A K)=\dim_K((\Q_m(n)\otimes_A K)_G)=|W^n\aslash{G}|$. Hence, 
$\dim_{\F_q}(Q_m(n)^G)=|W^n\aslash{G}|=\sum_{r=0}^{\min(n,m)} \bin{m}{r}_{q}$ by Proposition \ref{prop2.5}.
\end{proof}

%%%%%%%%%%%%%%%%%%%%%%%%%%%Sections%%%%%%%%%%%%%%%%%%%%%%%%
\section{Dickson--Schur Quotients and Their Deformations}\label{sec3}
\setcounter{equation}{0}
\renewcommand{\theequation}
{3.\arabic{equation}}
\setcounter{theorem}{0}
\renewcommand{\thetheorem}
{3.\arabic{theorem}}

\noindent In this section, we introduce the Dickson--Schur quotient $P_{r,m}$ and its deformation $\PP_{r,m}$, and we
prove in Theorem \ref{thm3.13} that the image of the Dickson--Schur family $\nabla_r^m$ is a basis of $P_{r,m}$. The algebra $\PP_{r,m}$ is defined by the condition that $L_r(X)$ divides $F_m(X)$, and its generic fibre describes the $r$-dimensional subspaces of $W$.

\subsection{Root polynomials}

Recall from Section \ref{sec2} that $W$ is an $m$-dimensional $\F_q$-subspace of $K$ and $F_m(X)=\prod_{w\in W}(X-w)=X^{q^m}+\uptau\cdot X$. We write $\Gr_r(W)$ for the Grassmannian of all $r$-dimensional $\F_q$-subspaces of $W$, and it is well known that $|\Gr_r(W)|=\bin{m}{r}_q$. Given
$U\in\Gr_r(W)$, the polynomial
\begin{equation}
\label{eq3.1}
\ell_U(X):=\prod_{u\in U}(X-u) = X^{q^r}+\sum_{i=0}^{r-1}(-1)^{r-i} d_{i,r}(U)\cdot X^{q^i} \in K[X]
\end{equation}
is called the \textit{root polynomial} of $U$, where $d_{i,r}(U):=d_{i,r}(u_1,\dots,u_r)$ denotes the value of $d_{i,r}$ at a basis
$u_1,\dots,u_r$ of $U$. Note that $d_{i,r}(U)$ does not depend on the choice of the basis, and more generally, for $f\in\D_r$ we may define $f(U):=f(u_1,\dots,u_r)$ in $K$, because $f$ is $\GL_r(\F_q)$-invariant. 

\begin{lem}\label{lem3.1}
Let $\ell_r(X)=X^{q^r}+\sum_{i=0}^{r-1}(-1)^{r-i} k_i\cdot X^{q^i}$ with each $k_i\in K$. Then $\ell_r(X)$ divides $F_m(X)$ in $K[X]$ if and
only if $\ell_r(X)=\ell_U(X)$ for some $U\in\Gr_r(W)$. Thus, $U\mapsto\ell_U(X)$ defines a bijection between $\Gr_r(W)$ and the
set of polynomials of this form that divide $F_m(X)$ in $K[X]$.
\end{lem}

\begin{proof}
$(\LA)$ If $\ell_r(X)=\ell_U(X)$, then $\ell_r(X)$ is the product of the linear factors $X-u$ $(u\in U)$. By (\ref{eq2.5}), $F_m(X)$ is the product of the linear factors $X-w$ $(w\in W)$. Since $U\subseteq W$, we deduce that $\ell_r(X)$ divides $F_m(X)$.

$(\RA)$ Suppose that $\ell_r(X)$ divides $F_m(X)$. Since $F_m(X)$ is a product of distinct linear factors, $\ell_r(X)$ is a product of
$q^r$ distinct factors $X-w$ with $w\in W$. Write $U$ for the set of roots of $\ell_r(X)$. Then $U$ is a subset of $W$ with $q^r$
elements. Since $\ell_r(X)$ is $\F_q$-linear, $U$ is closed under addition and multiplication by elements of $\F_q$. Hence,
$U\in\Gr_r(W)$ and $\ell_r(X)=\ell_U(X)$. Finally, distinct subspaces have distinct root sets, and hence distinct root polynomials.
\end{proof}

By Lemma \ref{lem3.1}, $\Gr_r(W)$ can be regarded as the solution set of a system of polynomial equations. We regard $k_0,\dots,k_{r-1}$ as unknowns, and the condition $\ell_r(X)\mid F_m(X)$ says that the remainder of $F_m(X)$ upon division by $\ell_r(X)$ vanishes. To write down these equations, recall that
$$L_r(X)=X^{q^r}+\sum_{i=0}^{r-1}(-1)^{r-i} d_{i,r}\cdot X^{q^i}\in \D_r[X]\subseteq\D_r[\uptau][X],$$
where $\D_r[\uptau]=\D_r\otimes_{\F_q}A$ is graded by $\deg(\uptau)=q^m-1$. The polynomial $F_m(X)=X^{q^m}+\uptau\cdot X$ can also be viewed as a polynomial over $\D_r[\uptau]$.

\begin{lem}\label{lem3.2}
There exist a monic homogeneous polynomial $S(X)\in \D_r[\uptau][X]$ of degree $q^m-q^r$ and homogeneous elements $T_i\in\D_r[\uptau]$
of degree $q^m-q^i$ $(0\leq i\leq r-1)$ such that
\begin{equation}
\label{eq3.2}
F_m(X)=L_r(X)\cdot S(X)+\sum_{i=0}^{r-1}T_i\cdot X^{q^i}.
\end{equation}
Moreover, $T_{r-1},\dots,T_{1}\in \D_r$ and $T_0-\uptau\in \D_r$.
\end{lem}

\begin{proof}
Since $L_r(X)$ is monic in $X$, the division algorithm in $\D_r[\uptau][X]$ gives a unique quotient $S(X)$ and a remainder of degree
less than $q^r$. Since $F_m(X)$ and $L_r(X)$ are homogeneous, the quotient $S(X)$ and the remainder are also homogeneous. It remains to show that
the remainder has the stated form. Let $\LL$ be the $\D_r$-span of $X,X^q,\dots,X^{q^{r-1}}$. We use induction on $j$ to prove that
$X^{q^j}$ is congruent modulo $L_r(X)$ to an element of $\LL$. For $j<r$, there is nothing to prove. Suppose that
$X^{q^j}=L_r(X)\cdot h(X)+ g(X)$ with $g(X)\in\LL$. Then $X^{q^{j+1}}=L_r(X)^q\cdot h(X)^q+ g(X)^q\equiv g(X)^q$ modulo $L_r(X)$. Since
$g(X)^q$ is a $\D_r$-combination of $X^q,\dots,X^{q^{r}}$ and $X^{q^{r}}\equiv -\sum_{i=0}^{r-1}(-1)^{r-i}d_{i,r}\cdot X^{q^i}$ modulo
$L_r(X)$, it follows that $g(X)^q$ is congruent to an element of $\LL$. In particular, the remainder of $X^{q^m}$ lies in $\LL$.
Together with $F_m(X)=X^{q^m}+\uptau\cdot X$, this completes the proof.
\end{proof}

We write $t_i\in\D_r$ for the reduction of $T_i$ modulo $\uptau$. Then $T_0=t_0+\uptau$ and $T_i=t_i$ for $1\leq i\leq r-1$. By Lemma \ref{lem3.2}, the condition $L_r(X)\mid F_m(X)$ consists of the $r$ polynomial equations $T_0=\cdots=T_{r-1}=0$ in the coefficients of $L_r(X)$, and $\uptau$ appears only in the equation $T_0=0$.

\subsection{Dickson--Schur quotients}\label{subsec3.2}

With the notation of Lemma \ref{lem3.2}, we define
\begin{eqnarray*}
\PP_{r,m}&:=&\D_r[\uptau]/(T_0,\dots,T_{r-1}),\\
P_{r,m}&:=&\PP_{r,m}/\uptau\PP_{r,m}=\D_r/(t_0,\dots,t_{r-1}),
\end{eqnarray*}
where $P_{r,m}$ is a graded $\F_q$-algebra, called the \textit{Dickson--Schur quotient}, and $\PP_{r,m}$ is a graded $A$-algebra,
called the \textit{deformed Dickson--Schur quotient}.  Since $T_0,\dots, T_{r-1}$ vanish in $\PP_{r,m}$, it follows from Lemma \ref{lem3.2} that
\begin{equation}
\label{eq3.3}
F_m(X)=L_r(X)\cdot S(X) \quad \text{ in }\quad \PP_{r,m}[X],
\end{equation}
where we use the same symbols for the images of $L_r(X)$ and $S(X)$ in $\PP_{r,m}[X]$. In other words, $\PP_{r,m}$ is obtained from
$A$ by adjoining the coefficients of a divisor $L_r(X)$ of $F_m(X)$ that has the shape of a root polynomial. By Lemmas \ref{lem3.1} and \ref{lem3.2},
the specializations of $L_r(X)$ over $K$ are exactly the root polynomials $\ell_U(X)$; see Proposition \ref{prop3.5} below.

Consider the two standard quotient maps
\begin{equation}
\label{eq3.4}
J_{r,m}: \D_r[\uptau]\ra \PP_{r,m}\quad\text{and}\quad j_{r,m}: \D_r\ra P_{r,m},
\end{equation}
which are surjective homomorphisms of graded $A$-algebras and graded $\F_q$-algebras, respectively. By definition,
$\ker(j_{r,m})=(t_0,\dots,t_{r-1})$. We will see in Remark \ref{rem3.15} that $t_i=\pm S_{(m-r+1,1^{r-1-i})}$ for $0\leq i\leq r-1$.
Thus
\begin{equation}
\label{eq3.5}
P_{r,m}=\D_r/(S_{(m-r+1,1^j)}\mid 0\leq j\leq r-1).
\end{equation}
Hence, $P_{r,m}$ is the quotient of $\D_r$ by an ideal generated by Dickson--Schur polynomials, which explains the name. 

We define
\begin{equation}
\label{eq3.6}
b_r:=r(q^m-q^r),
\end{equation}
which is the top degree of $P_{r,m}$ by the following result.

\begin{prop}\label{prop3.3}
$P_{r,m}$ is a graded complete intersection of dimension $\bin{m}{r}_{q}$ with $\HS(P_{r,m},t)=\bin{m}{r}_{q,t}$. Moreover, 
the top degree of $P_{r,m}$ is $b_r$ and $\dim_{\F_q}(P_{r,m})_{b_r}=1$.
\end{prop}

\begin{proof}
Write $\ol{\F}_q$ for an algebraic closure of $\F_q$. Let $k=(k_0,\dots,k_{r-1})\in \ol{\F}_q^r$ be a common zero of $t_0,\dots,t_{r-1}$. By Lemma \ref{lem3.2}, $X^{q^r}+\sum_{i=0}^{r-1}(-1)^{r-i} k_i\cdot X^{q^i}$ divides $X^{q^m}$ in $\ol{\F}_q[X]$. Since the only monic divisors of $X^{q^m}$ are powers of $X$, we deduce that $k=(k_0,\dots,k_{r-1})=0$. Thus Hilbert's Nullstellensatz implies that $P_{r,m}=\D_r/(t_0,\dots,t_{r-1})$ has Krull dimension zero. Since $\D_r$ is Cohen--Macaulay of Krull dimension $r$ and the ideal $(t_0,\dots,t_{r-1})$ of height $r$ is generated by $r$ homogeneous elements, $t_0,\dots,t_{r-1}$ is a regular sequence. Therefore, $P_{r,m}$ is a graded complete intersection.

To compute the Hilbert series of $P_{r,m}$, we recall a standard fact. If $f$ is a homogeneous 
non-zerodivisor of degree $b$ on a graded module $Z$ with finite-dimensional components, then the exact sequence 
$0\ra Z\xlongrightarrow{\cdot f}  Z\ra Z/fZ\ra0$, in which multiplication by $f$ raises degrees by $b$, gives 
$\HS(Z/fZ,t)=(1-t^b)\cdot \HS(Z,t).$  Starting with 
$$\HS(\D_r,t)=\prod_{i=0}^{r-1} \left(1-t^{q^r-q^i}\right)^{-1}$$
and applying this identity $r$ times, we obtain
$$\HS(P_{r,m},t)=\prod_{i=0}^{r-1} \frac{1-t^{q^m-q^i}}{1-t^{q^r-q^i}}=\bin{m}{r}_{q,t}.$$
As $t$ approaches $1$, each factor tends to $(q^m-q^i)/(q^r-q^i)$. Thus $\dim_{\F_q}(P_{r,m})=\bin{m}{r}_{q}$.

Moreover, replacing $t$ by $t^{-1}$, we observe that $\HS(P_{r,m},t^{-1})=t^{-r(q^m-q^r)}\cdot \HS(P_{r,m},t)$. Since $\HS(P_{r,m},t)$ is a polynomial with constant term $1$, this symmetry shows that the leading term of $\HS(P_{r,m},t)$ is $
t^{r(q^m-q^r)}=t^{b_r}$. Hence, the top degree of $P_{r,m}$ is $b_r$, and $\dim_{\F_q}(P_{r,m})_{b_r}=1$.
\end{proof}

\begin{prop}\label{prop3.4}
$\PP_{r,m}$ is a free graded $A$-module of rank $\bin{m}{r}_{q}$, and homogeneous lifts of any homogeneous $\F_q$-basis
of $P_{r,m}$ form an $A$-basis of $\PP_{r,m}$.
\end{prop}

\begin{proof}
Since $T_0=t_0+\uptau$, we have $\uptau=-t_0$ in $\PP_{r,m}$. Hence, as an $A$-algebra, $\PP_{r,m}$
is isomorphic to $\D_r/(t_1,\dots,t_{r-1})$, on which $\uptau$ acts as multiplication by $-t_0$. The proof of Proposition \ref{prop3.3} shows that $t_0,\dots,t_{r-1}$ is a regular sequence of homogeneous elements in the graded Cohen--Macaulay ring $\D_r$, and thus $t_1,\dots,t_{r-1},t_0$ is also a regular sequence. Therefore, $t_0$ is a non-zerodivisor on $\D_r/(t_1,\dots,t_{r-1})$, that is, $\uptau$ is a non-zerodivisor on $\PP_{r,m}$.
Since $\PP_{r,m}$ is graded and bounded below, the first statement of Lemma \ref{lem2.6} and Proposition \ref{prop3.3} prove the assertion.
\end{proof}

Given $U\in\Gr_r(W)$, let $\ev_U: \PP_{r,m}\otimes_A K=K[d_{0,r},\dots,d_{r-1,r}]/(T_0,\dots,T_{r-1})\ra K$ be the homomorphism of
$K$-algebras defined by $\ev_U(d_{i,r})=d_{i,r}(U)$, the coefficients of the root polynomial $\ell_U(X)$ in (\ref{eq3.1}). The map $\ev_U$ is well defined because $T_i(d_{0,r}(U),\dots,d_{r-1,r}(U))=0$ by Lemmas \ref{lem3.1} and \ref{lem3.2}. For $u\in\PP_{r,m}\otimes_AK$, we write $u(U):=\ev_U(u)$. For $f\in\D_r$, we have $J_{r,m}(f)(U)=f(U)$.

\begin{prop}\label{prop3.5}
The map $U\mapsto \ev_U$ is a bijection between $\Gr_r(W)$ and the set of homomorphisms of $K$-algebras from $\PP_{r,m}\otimes_A K$
to $K$, and
$$\PP_{r,m}\otimes_A K\ra \Map(\Gr_r(W),K),\quad u\mapsto (U\mapsto u(U))$$
is an isomorphism of $K$-algebras.
\end{prop}

\begin{proof}
A homomorphism of $K$-algebras from $\PP_{r,m}\otimes_A K$ to $K$ is determined by the images $k_i$ of $d_{i,r}$, subject to
$T_i(k_0,\dots,k_{r-1})=0$ for $0\leq i\leq r-1$, where $\uptau$ is regarded as an element of $K$. By Lemma \ref{lem3.2}, these
equations say that $X^{q^r}+\sum_{i=0}^{r-1}(-1)^{r-i} k_i\cdot X^{q^i}$ divides $F_m(X)$ in $K[X]$, and Lemma \ref{lem3.1} shows that
this polynomial equals $\ell_U(X)$ for a unique $U\in\Gr_r(W)$. Hence, $U\mapsto \ev_U$ defines a bijection between $\Gr_r(W)$ and the set
of homomorphisms of $K$-algebras from $\PP_{r,m}\otimes_A K$ to $K$. Moreover, the kernels $\m_U$ of the maps $\ev_U$ are distinct
maximal ideals of $\PP_{r,m}\otimes_A K$, and any two of them generate the unit ideal. By the Chinese remainder theorem, the homomorphism
$$\PP_{r,m}\otimes_A K\ra \prod_U (\PP_{r,m}\otimes_A K)/\m_U=\prod_U K=\Map(\Gr_r(W),K)$$
is surjective. By Proposition \ref{prop3.4}, $\dim_K(\PP_{r,m}\otimes_A K)=\bin{m}{r}_{q}=|\Gr_r(W)|$. Therefore, this map is an isomorphism of $K$-algebras.
\end{proof}

\subsection{A basis of $P_{r,m}$}

By the proof of Lemma \ref{lem3.2}, for $k\in\N$, the remainder of $X^{q^k}$ upon division by $L_r(X)$ in $\D_r[X]$ has the form $\sum_{i=0}^{r-1}t_{i,k}\cdot X^{q^i}$ with $t_{i,k}\in\D_r$, and we call $\mathbf{t}_k:=(t_{0,k},\dots,t_{r-1,k})^{\top}\in\D_r^{\,r}$ the \textit{remainder vector}. 
Clearly, $\mathbf{t}_{0}=(1,0,\dots,0)^{\top},\dots,\mathbf{t}_{r-1}=(0,\dots,0,1)^{\top}$. Moreover,
\begin{equation}
\label{eq3.7}
\mathbf{t}_{r}=((-1)^{r+1}d_{0,r},\dots,-d_{r-2,r},d_{r-1,r})^{\top} \quad \text{and}\quad  \mathbf{t}_{m}=(t_0,\dots,t_{r-1})^{\top}.
\end{equation}

\begin{lem}\label{lem3.6}
Let $\mathbf{t}_k^{[q]}$ be the entrywise $q$-th power of $\mathbf{t}_k$, and let $\Lambda_r$ be the $r\times r$ matrix over $\D_r$ with ones on the subdiagonal and last column $\mathbf{t}_{r}$. Then
\[\mathbf{t}_{k+1}=\Lambda_r\cdot\mathbf{t}_k^{[q]}\quad\text{for all } k\in\N.\]
Moreover, $\det(\Lambda_r)=d_{0,r}$.
\end{lem}

\begin{proof} 
We work modulo $L_r(X)$. Since $X^{q^k}\equiv t_{r-1,k}X^{q^{r-1}}+\cdots+t_{0,k}X$, it follows that 
\begin{eqnarray*}
X^{q^{k+1}}&\equiv& t_{r-1,k}^qX^{q^{r}}+t_{r-2,k}^qX^{q^{r-1}}+\cdots+t_{0,k}^qX^q\\
&\equiv & t_{r-1,k}^q\left(d_{r-1,r}X^{q^{r-1}}-d_{r-2,r}X^{q^{r-2}}+\dots+(-1)^{r+1}d_{0,r}X\right)+t_{r-2,k}^qX^{q^{r-1}}+\cdots+t_{0,k}^qX^q\\
&=&\left(t_{r-2,k}^q+d_{r-1,r}t_{r-1,k}^q\right) X^{q^{r-1}}+\cdots+\left(t_{0,k}^q+(-1)^{r}d_{1,r}t_{r-1,k}^q\right) X^q+
(-1)^{r+1}d_{0,r}t_{r-1,k}^qX
\end{eqnarray*}
which implies that  $t_{0,k+1}=(-1)^{r+1}d_{0,r}t_{r-1,k}^q$ and $t_{i,k+1}=t_{i-1,k}^q+(-1)^{r-i+1}d_{i,r}t_{r-1,k}^q$ for $1\leq i\leq r-1$.
This proves the identity $\mathbf{t}_{k+1}=\Lambda_r\cdot\mathbf{t}_k^{[q]}$.
Moreover, the only nonzero entry of the first row of $\Lambda_r$ is $(-1)^{r+1}d_{0,r}$, in the last column. Expanding along the first row, we obtain $\det(\Lambda_r)=(-1)^{1+r}(-1)^{r+1}d_{0,r}=d_{0,r}$.
\end{proof}

Let $\uppsi:\D_r\ra\D_{r-1}$ be the $\F_q$-algebra homomorphism defined by $d_{0,r}\mapsto 0$ and $d_{i,r}\mapsto d_{i-1,r-1}$ for $1\leq i\leq r-1$, where $\D_0=\F_q$.  Since $\D_r$ and $\D_{r-1}$ are both polynomial algebras in the Dickson invariants, $\uppsi$ is a well-defined surjective homomorphism with $\ker(\uppsi)=(d_{0,r})$. In particular,
\begin{equation}
\label{eq3.8}
\uppsi(d_{r-1,r}^{a_1}d_{r-2,r}^{a_2}\cdots d_{0,r}^{a_r})=
\begin{cases}
d_{r-2,r-1}^{a_1}d_{r-3,r-1}^{a_2}\cdots d_{0,r-1}^{a_{r-1}},  & \text{if } a_r=0; \\
  0,    & \text{otherwise}.
\end{cases}
\end{equation}

We write $\mathbf{t}_{k}'=(t_{0,k}',\dots,t_{r-2,k}')^{\top}$ for the remainder vectors defined by $L_{r-1}(X)$.

\begin{lem}\label{lem3.7}
$\uppsi(\mathbf{t}_0)=\mathbf{t}_0$ and $\uppsi(\mathbf{t}_k)=(0,\mathbf{t}'_{k-1})^{\top}$ for all $k\geq1$.
\end{lem}

\begin{proof}
Since $\mathbf{t}_0=(1,0,\dots,0)^{\top}$ and $\uppsi(1)=1$, we have $\uppsi(\mathbf{t}_0)=\mathbf{t}_0$. We prove the second assertion by induction on $k$. Since $\uppsi$ is a ring homomorphism, it commutes with $q$-th powers.
Applying $\uppsi$ to the recurrence in the proof of Lemma \ref{lem3.6} and using $\uppsi(d_{0,r})=0$ and
$\uppsi(d_{i,r})=d_{i-1,r-1}$, we obtain $\uppsi(t_{0,k+1})=0$ and 
\begin{equation}\label{eq3.9}
\uppsi(t_{i,k+1})=\uppsi(t_{i-1,k})^q+(-1)^{r-i+1}d_{i-1,r-1}\cdot\uppsi(t_{r-1,k})^q\quad(1\leq i\leq r-1)
\end{equation}
for every $k\in\N$. In particular, $\uppsi(t_{0,k})=0$ for all $k\geq1$. If $r=1$, this is the assertion, since $\mathbf{t}'_{k-1}$ has no entries.

Now suppose $r\geq2$. We need to show that $\uppsi(t_{i,k})=t'_{i-1,k-1}$ for $k\geq1$ and $1\leq i\leq r-1$. If $k=1$, then
$\mathbf{t}_1=(0,1,\dots,0)^{\top}$, and hence, $\uppsi(\mathbf{t}_1)=(0,\mathbf{t}'_0)^{\top}$. Assume that the
assertion holds for some $k\geq1$. By Lemma \ref{lem3.6} in rank $r-1$, we have
\begin{eqnarray*}
t'_{0,k}&=&(-1)^{r}d_{0,r-1}\cdot(t'_{r-2,k-1})^q \\
t'_{j,k}&=&(t'_{j-1,k-1})^q+(-1)^{r-j}d_{j,r-1}\cdot(t'_{r-2,k-1})^q\quad(1\leq j\leq r-2).
\end{eqnarray*}
For $i=1$, since $\uppsi(t_{0,k})=0$ and $\uppsi(t_{r-1,k})=t'_{r-2,k-1}$, it follows from (\ref{eq3.9}) that
\[\uppsi(t_{1,k+1})=(-1)^rd_{0,r-1}\cdot(t'_{r-2,k-1})^q=t'_{0,k}.\]
For $2\leq i\leq r-1$, the induction
hypothesis and (\ref{eq3.9}) give
\[\uppsi(t_{i,k+1})=(t'_{i-2,k-1})^q+(-1)^{r-i+1}d_{i-1,r-1}\cdot(t'_{r-2,k-1})^q=t'_{i-1,k}.\]
Together with
$\uppsi(t_{0,k+1})=0$, this proves that $\uppsi(\mathbf{t}_{k+1})=(0,\mathbf{t}'_k)^{\top}$.
\end{proof}

For $1\leq r\leq m-1$, we denote by $I_r$ the ideal of $\D_r$ generated by $\{f^q\mid f\in \ker(j_{r,m-1})\}$.

\begin{lem}\label{lem3.8}
$\ker(j_{r,m})\subseteq I_r$ and $d_{0,r}\cdot I_r\subseteq \ker(j_{r,m})$.
\end{lem}

\begin{proof}
Since $\ker(j_{r,m-1})$ is generated by the entries of $\mathbf{t}_{m-1}$, it follows that
the ideal $I_r$ is generated by $t_{0,m-1}^q,\dots,t_{r-1,m-1}^q$. By Lemma \ref{lem3.6}, $\mathbf{t}_m=\Lambda_r\cdot\mathbf{t}_{m-1}^{[q]}$,
which gives the first inclusion. Multiplying by the adjugate matrix of $\Lambda_r$ and using $\det(\Lambda_r)=d_{0,r}$, we obtain $\adj(\Lambda_r)\cdot\mathbf{t}_m=d_{0,r}\cdot\mathbf{t}_{m-1}^{[q]}$, which gives the second inclusion.
\end{proof}

\begin{lem}\label{lem3.9}
$\ker(j_{r,m})+d_{0,r}\D_r=\uppsi^{-1}(\ker(j_{r-1,m-1}))$. Consequently, $\uppsi$ induces an isomorphism $\wt{\uppsi}$ from $P_{r,m}/d_{0,r}P_{r,m}$ onto $P_{r-1,m-1}$.
\end{lem}

\begin{proof}
By Lemma \ref{lem3.7}, $\uppsi(\ker(j_{r,m}))$ is generated by the entries of $\mathbf{t}'_{m-1}$. Thus $\uppsi(\ker(j_{r,m}))=\ker(j_{r-1,m-1})$. Since $\uppsi$ is surjective with kernel $d_{0,r}\D_r$, we have
$\uppsi^{-1}(\uppsi(\ker(j_{r,m})))=\ker(j_{r,m})+d_{0,r}\D_r$, which proves the equality. Hence, $\uppsi$ induces a surjection $\ol{\uppsi}:P_{r,m}\ra P_{r-1,m-1}$ with kernel $d_{0,r}P_{r,m}$, as in the following commutative diagram.
\[
\xymatrix@C=3em@R=3em{
\D_r  \ar[r]^(0.45){j_{r,m}}  \ar[d]_{\uppsi} & P_{r,m} \ar[r] \ar@{-->}[d]^{\ol{\uppsi}}  & P_{r,m}/d_{0,r}P_{r,m}  \ar@{-->}[dl]^{\wt{\uppsi}}  \\
  \D_{r-1} \ar[r]^(0.45){j_{r-1,m-1}} & P_{r-1,m-1} &
}
\]
Therefore, $\uppsi$ induces the isomorphism
\begin{equation*}
P_{r,m}/d_{0,r}P_{r,m}=\D_r/(\ker(j_{r,m})+d_{0,r}\D_r)\ra\D_{r-1}/\ker(j_{r-1,m-1})=P_{r-1,m-1}.\qedhere
\end{equation*}
\end{proof}

\begin{lem}\label{lem3.10}
If $j_{r,m-1}$ maps a subset $\C\subseteq\D_r$ to a basis of $P_{r,m-1}$, then
\[\left\{d_{0,r}^{c_0}\cdots d_{r-1,r}^{c_{r-1}}\cdot f^q\mid f\in \C,\ 0\leq c_i\leq q-1\right\} \subseteq\D_r\]
maps to a basis of $\D_r/I_r$. In particular, $\dim_{\F_q}(\D_r/I_r)=q^r\cdot\bin{m-1}{r}_q$.
\end{lem}

\begin{proof}
Recall that the Frobenius map $\Frob:\D_r\ra\D_r$ defined by $f\mapsto f^q$ is an injective homomorphism of $\F_q$-algebras with image $\D_r^{(q)}:=\F_q[d_{0,r}^q,\dots,d_{r-1,r}^q]$. Every monomial in $d_{0,r},\dots,d_{r-1,r}$ can be written uniquely as the product  of $d_{0,r}^{c_0}\cdots d_{r-1,r}^{c_{r-1}}$ and a monomial in $\D_r^{(q)}$ with $0\leq c_i\leq q-1$. Thus $\D_r$ is a free
$\D_r^{(q)}$-module with basis $\{d_{0,r}^{c_0}\cdots d_{r-1,r}^{c_{r-1}}\mid0\leq c_i\leq q-1\}$. Since
$I_r=\Frob(\ker(j_{r,m-1}))\cdot\D_r$, it follows that
$$\D_r/I_r\cong\bigoplus_{0\leq c_i\leq q-1}d_{0,r}^{c_0}\cdots d_{r-1,r}^{c_{r-1}}\cdot\D_r^{(q)}/\Frob(\ker(j_{r,m-1})).$$
On the other hand, $\Frob$  induces an isomorphism of $\F_q$-algebras between $P_{r,m-1}=\D_r/\ker(j_{r,m-1})$ and $\D_r^{(q)}/\Frob(\ker(j_{r,m-1})).$
This proves the first statement, and the dimension formula follows from Proposition \ref{prop3.3}.
\end{proof}

\begin{lem}\label{lem3.11}
Multiplication by $d_{0,r}$ induces an isomorphism of $\F_q$-vector spaces from $\D_r/I_r$ onto $d_{0,r}P_{r,m}$. Thus, there exists an exact sequence
$$0 \ra \D_r/I_r \xlongrightarrow{\cdot d_{0,r}} P_{r,m} \xlongrightarrow{\ol{\uppsi}} P_{r-1,m-1} \ra 0.$$
\end{lem}

\begin{proof}
By Lemma \ref{lem3.8}, multiplication by $d_{0,r}$ induces a well-defined surjection $\D_r/I_r\ra d_{0,r}P_{r,m}$. By Lemma
\ref{lem3.9} and Proposition \ref{prop3.3}, we have $\dim_{\F_q}(d_{0,r}P_{r,m})=\bin{m}{r}_q-\bin{m-1}{r-1}_q$. By the
product formula for $\bin{m}{r}_q$, we have $\bin{m}{r}_q=\bin{m-1}{r-1}_q\cdot\frac{q^m-1}{q^r-1}$ and
$\bin{m-1}{r}_q=\bin{m-1}{r-1}_q\cdot\frac{q^{m-r}-1}{q^r-1}$. Hence,
\[\dim_{\F_q}(d_{0,r}P_{r,m})=\bin{m}{r}_q-\bin{m-1}{r-1}_q=\bin{m-1}{r-1}_q\cdot\frac{q^m-q^r}{q^r-1}=q^r\cdot\bin{m-1}{r}_q=\dim_{\F_q}(\D_r/I_r)\]
by Lemma \ref{lem3.10}. Therefore, the surjection is an isomorphism. Together with Lemma \ref{lem3.9}, this proves that the sequence is exact.
\end{proof}

We first record an identity that follows directly from (\ref{eq1.7}) and will be used in the proof of Theorem \ref{thm3.13}. For a partition $\upmu$ with at most $r$ parts, we write $\upmu+(1^r):=(\upmu_1+1,\dots,\upmu_r+1)$. The numerator matrix in (\ref{eq1.7}) for $\upmu+(1^r)$ is the entrywise $q$-th power of that for $\upmu$, and the denominator in (\ref{eq1.7}) equals $(-1)^{r(r-1)/2}\Delta_r(x)$. Since $\big((-1)^{r(r-1)/2}\big)^{q-1}=1$ in $\F_q$ and $d_{0,r}=\Delta_r(x)^{q-1}$, we obtain
\begin{equation}
\label{eq3.10}
S_{\upmu+(1^r)}=S_\upmu^q\cdot\big((-1)^{r(r-1)/2}\Delta_r(x)\big)^{q-1}=d_{0,r}\cdot S_\upmu^q.
\end{equation}

\begin{prop}\label{prop3.12}
Let $\uplambda=(\uplambda_1\geq\dots\geq\uplambda_r\geq0)$ be a partition, and let $k_j:=\uplambda_j+r-j$ for $1\leq j\leq r$.
\begin{enumerate}
  \item $S_\uplambda=(-1)^{r(r-1)/2}\cdot\det[\mathbf{t}_{k_1},\dots,\mathbf{t}_{k_r}]$. In particular, $S_\uplambda\in\D_r$.
  \item If $\uplambda_r=0$, then $\uppsi(S_\uplambda)=S_{(\uplambda_1,\dots,\uplambda_{r-1})}$ in $\D_{r-1}$.
\end{enumerate}
\end{prop}

\begin{proof}
(1) Since each $x_i$ is a root of $L_r(X)$, we have $x_i^{q^k}=\sum_s t_{s,k}\cdot x_i^{q^s}$.  Thus, 
$(x_i^{q^{k_j}})_{i,j}=M\cdot[\mathbf{t}_{k_1},\dots,\mathbf{t}_{k_r}]$, where $M=(x_i^{q^s})_{1\leq i\leq r,\,0\leq s\leq r-1}$ denotes the Moore matrix. The denominator matrix $(x_i^{q^{r-j}})_{i,j}$ in (\ref{eq1.7}) is $M$ with its columns reversed, and hence, its determinant is $(-1)^{r(r-1)/2}\det(M)$. Since $\det(M)=\Delta_r(x)\neq0$, taking determinants gives the formula. The entries of each $\mathbf{t}_k$ lie in $\D_r$, and thus $S_\uplambda\in\D_r$.

(2) In this case, $k_r=0$ and $k_j\geq1$ for $j<r$. By the first statement and Lemma \ref{lem3.7}, $\uppsi$ maps the matrix $[\mathbf{t}_{k_1},\dots,\mathbf{t}_{k_r}]$ to a matrix for which the first row is $(0,\dots,0,1)$, the last column is $(1,0,\dots,0)^\top$, and the lower left $(r-1)\times(r-1)$ block is $[\mathbf{t}'_{k_1-1},\dots,\mathbf{t}'_{k_{r-1}-1}]$. Expanding along the first row gives
$\uppsi(S_\uplambda)=(-1)^{r(r-1)/2}(-1)^{r+1}\det[\mathbf{t}'_{k_j-1}]_{j<r}$. Since $k_j-1=\uplambda_j+(r-1)-j$, the first statement in rank $r-1$
gives $\det[\mathbf{t}'_{k_j-1}]_{j<r}=(-1)^{(r-1)(r-2)/2}S_{(\uplambda_1,\dots,\uplambda_{r-1})}$. Moreover,
\[(-1)^{r(r-1)/2}(-1)^{(r-1)(r-2)/2}(-1)^{r+1}=(-1)^{(r-1)^2+r+1}=1.\]
Therefore, $\uppsi(S_\uplambda)=S_{(\uplambda_1,\dots,\uplambda_{r-1})}$, as desired.
\end{proof}

Now we are in a position to prove the main result of this section.

\begin{thm}\label{thm3.13}
The elements $j_{r,m}(f)$ $(f\in\nabla_r^m)$ form a homogeneous $\F_q$-basis of
$P_{r,m}$. 
\end{thm}

\begin{proof}
We use induction on $m$, for all $0\leq r\leq m$ simultaneously. If $r=0$, then $P_{0,m}=\F_q$ and $\nabla_0^m=\{1\}$. If $r=m$, then $\mathbf{t}_m$ is given by (\ref{eq3.7}), that is, $t_i=\pm d_{i,m}$, and thus $P_{m,m}=\F_q$. Moreover, the condition $m-m\geq\uplambda_1$ forces $\uplambda_i=0$, and hence, $a_i<q^0=1$ forces $a_i=0$ for $1\leq i\leq m$.
Thus $\nabla_m^m=\{1\}$, and the theorem holds for $r\in\{0,m\}$. Now let $0<r<m$. We use the exact sequence of Lemma \ref{lem3.11} and split $\nabla_r^m$ into two parts according to whether $\uplambda_r=0$.

\textsc{Case 1: } $\uplambda_r=0$. Since $a_r<q^0=1$, we have $a_r=0$, and thus $f=S_\uplambda\cdot d_{r-1,r}^{a_1}\cdot d_{r-2,r}^{a_2}\cdots d_{1,r}^{a_{r-1}}$. By the second statement in Proposition \ref{prop3.12} and the
formula (\ref{eq3.8}) for $\uppsi$ on monomials, we obtain
$$\uppsi(f)=S_{(\uplambda_1,\dots,\uplambda_{r-1})}\cdot d_{r-2,r-1}^{a_1}\cdot d_{r-3,r-1}^{a_2}\cdots d_{0,r-1}^{a_{r-1}},$$where $(m-1)-(r-1)\geq\uplambda_1$ and $a_i<q^{\uplambda_i}$. Hence, $f\mapsto\uppsi(f)$ is a bijection from these elements onto $\nabla_{r-1}^{m-1}$, which maps to a basis of $P_{r-1,m-1}$ by the induction hypothesis.

\textsc{Case 2: } $\uplambda_r\geq1$. Write $\uplambda=\upmu+(1^r)$ with $(m-1)-r\geq\upmu_1$, and $a_i=qe_i+c_i$ with
$0\leq c_i\leq q-1$. Then $a_i<q^{\upmu_i+1}$ if and only if $e_i<q^{\upmu_i}$. The identity (\ref{eq3.10})
implies that
$$S_\uplambda\cdot d_{r-1,r}^{a_1}\cdots d_{0,r}^{a_{r}}=d_{0,r}\cdot d_{r-1,r}^{c_1}\cdots d_{0,r}^{c_{r}}\cdot\left(S_\upmu\cdot d_{r-1,r}^{e_1}\cdots d_{0,r}^{e_{r}}\right)^q,$$
where $\upmu$ together with $(e_1,\dots,e_r)$ runs over the index set of $\nabla_r^{m-1}$, which maps to a basis of $P_{r,m-1}$ by the induction hypothesis. By
Lemma \ref{lem3.10}, the elements $d_{r-1,r}^{c_1}\cdots d_{0,r}^{c_{r}}\cdot\left(S_\upmu\cdot d_{r-1,r}^{e_1}\cdots d_{0,r}^{e_{r}}\right)^q$ map to a basis of $\D_r/I_r$. Thus Lemma \ref{lem3.11} implies that the
elements $S_\uplambda\cdot d_{r-1,r}^{a_1}\cdots d_{0,r}^{a_{r}}$ map to a basis of $d_{0,r}P_{r,m}$.

By Lemma \ref{lem3.11}, $d_{0,r}P_{r,m}$ is the kernel of the surjection $\ol{\uppsi}:P_{r,m}\ra P_{r-1,m-1}$. The images of the elements in Case 2 form a basis of this kernel, and $\ol{\uppsi}$ maps the images of the elements in Case 1 to a basis of $P_{r-1,m-1}$. Therefore, the image of $\nabla_r^m$ is a basis of $P_{r,m}$.  
\end{proof}

\begin{rem}\label{rem3.14}{\rm
By Proposition \ref{prop3.3} and Theorem \ref{thm3.13}, we obtain   
\begin{equation}
\label{eq3.11}
\sum_{f\in\nabla_r^m}t^{\deg(f)}=\bin{m}{r}_{q,t}
\end{equation}
because $j_{r,m}$ preserves degrees.
\hbo}\end{rem}

\begin{rem}\label{rem3.15}{\rm
The first statement in Proposition \ref{prop3.12} also shows that the generators $t_0,\dots,t_{r-1}$ of $\ker(j_{r,m})$ are Dickson--Schur polynomials up to sign. More precisely,
$t_{i}=t_{i,m}=\pm S_{(m-r+1, 1^{r-1-i})}$ for $i=0,\dots,r-1$. To see this, let $\uplambda=(m-r+1,1^{r-1-i})$, regarded as a partition with $r$ parts: $\uplambda_1=m-r+1$, $\uplambda_j=1$ for $2\leq j\leq r-i$, and $\uplambda_j=0$ for $r-i+1\leq j\leq r$. Then $k_1=m$, $k_j=r-j+1$ for $2\leq j\leq r-i$, and $k_j=r-j$ for $r-i+1\leq j\leq r$, that is,
$$(k_1,k_2,\dots,k_r)=(m,r-1,\dots,i+1,i-1,\dots,0).$$
Note that $[\mathbf{t}_{r-1},\dots, \mathbf{t}_{0}]$ is the backward identity matrix of size $r$. Removing the column $\mathbf{t}_{i}$ and adding $\mathbf{t}_{m}$ as the first column produces
the matrix $[\mathbf{t}_{k_1},\dots,\mathbf{t}_{k_r}]$, which has determinant $\pm t_{i,m}$.
Hence, $S_\uplambda=\pm t_{i,m}$. Therefore, $\ker(j_{r,m})$ is generated by $\{S_{(m-r+1,1^{r-1-i})}\mid 0\leq i\leq r-1\}$.
\hbo}\end{rem}

The following example  illustrates Theorem \ref{thm3.13}. 

\begin{exam}\label{exam3.16}{\rm
Let $r=1$. Then $L_1(X)=X^q-d_{0,1}X$ with $d_{0,1}=x_1^{q-1}$, and $X^q\equiv d_{0,1}X$ modulo $L_1(X)$. By induction on $k$, we have
$X^{q^k}\equiv d_{0,1}^{[k]_q}X$ modulo $L_1(X)$ for all $k\in\N$, that is, $\mathbf{t}_k=(d_{0,1}^{[k]_q})$. Hence,
$t_0=d_{0,1}^{[m]_q}$ and $T_0=d_{0,1}^{[m]_q}+\uptau$. We write $d$ for the images of $d_{0,1}$ in $P_{1,m}$ and in $\PP_{1,m}$. Then
$$P_{1,m}=\F_q[d]/(d^{[m]_q})\quad\text{and}\quad\PP_{1,m}=A[d]/(d^{[m]_q}+\uptau).$$
Since $S_{(\uplambda_1)}=x_1^{q^{\uplambda_1}-1}=d_{0,1}^{[\uplambda_1]_q}$ and $[\uplambda_1]_q+q^{\uplambda_1}=[\uplambda_1+1]_q$, the
definition (\ref{eq1.8}) gives $\nabla_1^m=\{d_{0,1}^{\,a}\mid 0\leq a<[m]_q\}$. Hence, $j_{1,m}(\nabla_1^m)=\{1,d,\dots,d^{[m]_q-1}\}$
is a basis of $P_{1,m}$, as Theorem \ref{thm3.13} asserts, and the top degree of $P_{1,m}$ is $([m]_q-1)(q-1)=q^m-q=b_1$.

To compute the polynomial $S(X)$ in (\ref{eq3.3}), note that
$$(X^q-dX)\cdot d^jX^{([m]_q-1-j)(q-1)}=d^jX^{([m]_q-j)(q-1)+1}-d^{j+1}X^{([m]_q-1-j)(q-1)+1}$$
for $0\leq j\leq[m]_q-1$. When we sum these identities over $j$, the right sides telescope to $X^{q^m}-d^{[m]_q}X$, because
$[m]_q(q-1)+1=q^m$. Since $d^{[m]_q}=-\uptau$ in $\PP_{1,m}$, we deduce that $F_m(X)=L_1(X)\cdot S(X)$ in $\PP_{1,m}[X]$ with
$$S(X)=\sum_{j=0}^{[m]_q-1}d^j\cdot X^{([m]_q-1-j)(q-1)}.$$
Finally, let $U=\F_q\cdot u\in\Gr_1(W)$ with $u\neq0$. Then $\ell_U(X)=\prod_{a\in\F_q}(X-au)=X^q-u^{q-1}X$, and hence,
$d_{0,1}(U)=u^{q-1}$. Therefore, the homomorphism $\ev_U$ in Proposition \ref{prop3.5} sends $d$ to $u^{q-1}$.
\hbo}\end{exam}

The next example shows a case with $r\geq2$, in which the Dickson--Schur polynomials appear.

\begin{exam}\label{exam3.17}{\rm
Let $q=2$, $m=3$ and $r=2$. Since the characteristic is $2$, all signs disappear, and $L_2(X)=X^4+d_{1,2}X^2+d_{0,2}X$. By
(\ref{eq3.7}), we have $\mathbf{t}_2=(d_{0,2},d_{1,2})^{\top}$, and Lemma \ref{lem3.6} gives
$$\Lambda_2=\begin{pmatrix}0&d_{0,2}\\1&d_{1,2}\end{pmatrix}\quad\text{and}\quad
\mathbf{t}_3=\Lambda_2\cdot\mathbf{t}_2^{[2]}=\begin{pmatrix}d_{0,2}d_{1,2}^2\\ d_{0,2}^2+d_{1,2}^3\end{pmatrix}.$$
Hence, $P_{2,3}=\D_2/(d_{0,2}d_{1,2}^2,\ d_{0,2}^2+d_{1,2}^3)$. On the other hand, the partitions in (\ref{eq1.8}) satisfy $1\geq
\uplambda_1\geq\uplambda_2\geq0$. By the first statement of Proposition \ref{prop3.12} with $(k_1,k_2)=(2,0)$, we have
$S_{(1,0)}=\det[\mathbf{t}_2,\mathbf{t}_0]=d_{1,2}$, and (\ref{eq3.10}) gives
$S_{(1,1)}=d_{0,2}\cdot S_{\emptyset}^2=d_{0,2}$. Therefore,
$$\nabla_2^3=\{1,\ d_{1,2},\ d_{1,2}^2,\ d_{0,2},\ d_{0,2}d_{1,2},\ d_{0,2}^2,\ d_{0,2}^2d_{1,2}\},$$
of degrees $0,2,4,3,5,6,8$, respectively. By Theorem \ref{thm3.13}, the images of these seven elements form a basis of $P_{2,3}$, and
$$\HS(P_{2,3},t)=1+t^2+t^3+t^4+t^5+t^6+t^8=\bin{3}{2}_{2,t},$$
in accordance with Proposition \ref{prop3.3}. In $P_{2,3}$, the relations give $d_{1,2}^3=d_{0,2}^2$ and $d_{0,2}^2d_{1,2}=d_{1,2}^4$,
and the socle of $P_{2,3}$ is spanned by $d_{0,2}^2d_{1,2}$, of degree $b_2=8$.
\hbo}\end{exam}

%%%%%%%%%%%%%%%%%%%%%%%%%%%Sections%%%%%%%%%%%%%%%%%%%%%%%%
\section{Proof of Theorem \ref{LRS}}\label{sec4}
\setcounter{equation}{0}
\renewcommand{\theequation}
{4.\arabic{equation}}
\setcounter{theorem}{0}
\renewcommand{\thetheorem}
{4.\arabic{theorem}}

\noindent Our goal in this section is to construct, for each $0\leq r\leq\min(n,m)$, the $A$-linear map
$\wt{s}_{r,m}:\PP_{r,m}\ra\Q_m(n)^G$ in Section \ref{sec1}, and to prove that the set $\E_m(n)$, which is obtained from these maps by reduction modulo $\uptau$, is a basis of $Q_m(n)^G$. This completes the proof of Theorem \ref{LRS}.
The following diagram displays the maps used in this section:
\[
\xymatrix@C=3em@R=3em{
&\Map(\Gr_r(W),K)  &\Map(W^n\aslash{G},K)&  \Map(W^n,K) \\
K&\PP_{r,m}\otimes_A K \ar[u]_{\cong}^{\text{Proposition }\ref{prop3.5}}  \ar[l]_{c_{\btop}}   &(\Q_m(n)\otimes_A K)^G    \ar[u]_{\cong}^{\text{Proposition }\ref{prop2.5}}  \ar@{^{(}->}[r]  &\Q_m(n)\otimes_A K \ar[u]_{\cong}^{\text{Lemma }\ref{lem2.3}}\\
A & \PP_{r,m}  \ar@{^{(}->}[u]   \ar[r]^{\wt{s}_{r,m}}   \ar[l]_{c_{\btop}} \ar[dr]^{s_{r,m}}   & \Q_m(n)^G   \ar@{^{(}->}[u]   \ar[d]^{\text{mod } \uptau} \ar@{^{(}->}[r]   &  \Q_m(n)  \ar@{^{(}->}[u]   \\
\F_q   & P_{r,m} \ar[l]_{c_{\btop}} \ar@{-->}[u]^{\text{Lifting}} \ar[r]   & Q_m(n)^G  \ar@{^{(}->}[r]  &  Q_m(n)\\
\nabla_r^m  \ar@{^{(}->}[r]  & \D_{r} \ar[u]^(0.45){j_{r,m}}   \ar@{-->}[ur]_(0.45){e_{r,m}}  &&
}
\]
The key step is to compute the values
$$\wt{s}_{r,m}(u)(v)\in K$$
for $u\in \PP_{r,m}$ and $v\in W^n$, where $\wt{s}_{r,m}(u)$ is regarded as a function on $W^n$ via the isomorphism in Lemma \ref{lem2.3}. We will see that these values depend only on the subspace $\ideal{v}$, and hence, $\wt{s}_{r,m}(u)\in\Q_m(n)^G$ by Lemma \ref{lem2.4}.

\subsection{$c_{\btop}, s_{r,m}$ and $e_{r,m}$} \label{subsec4.1}

We first consider the residue functions  $c_{\btop}$ and the induced bilinear maps $b_{\btop}$ on $P_{r,m}$, $\PP_{r,m}$, and $\PP_{r,m}\otimes_AK$.  By Propositions \ref{prop3.3} and \ref{prop3.4}, we may choose a homogeneous basis of $P_{r,m}$ containing a generator $z_{\btop}$ of $(P_{r,m})_{b_r}$, and lift this basis to an $A$-basis of $\PP_{r,m}$. Then for $z\in\PP_{r,m}$, $c_{\btop}(z)$ is the coefficient of $z_{\btop}$ in the expansion of $z$ in this basis. 

\begin{lem}\label{lem4.1}
The maps $b_{\btop}$ on $P_{r,m}$ and $\PP_{r,m}$ both are non-degenerate. 
\end{lem}

\begin{proof}
We first consider $P_{r,m}$. By Proposition \ref{prop3.3}, $P_{r,m}$ is a graded complete intersection of Krull dimension $0$. Thus $P_{r,m}$ is a Gorenstein ring, and its socle is the $1$-dimensional component $(P_{r,m})_{b_r}$. Let $0\neq u\in P_{r,m}$ and let $(P_{r,m})_+$ be the ideal of elements of positive degree. Since $(P_{r,m})_+^{b_r+1}=0$, there is a largest $j\geq0$ with $(P_{r,m})_+^j\cdot u\neq0$, and $(P_{r,m})_+^j\cdot u$ is annihilated by $(P_{r,m})_+$. This implies that $(P_{r,m})_+^j\cdot u$ is a nonzero subspace of the socle $(P_{r,m})_{b_r}$. Thus there exists $v\in P_{r,m}$ with $0\neq uv\in(P_{r,m})_{b_r}$, which means that $b_{\btop}(u,v)=c_{\btop}(uv)\neq0$. Hence, the linear map $P_{r,m}\ra \Hom_{\F_q}(P_{r,m},\F_q)$ defined by $u\mapsto b_{\btop}(u,-)$ is injective. Since both spaces have the same  dimension, this map is bijective. Therefore, the matrix $[b_{\btop}(\ol{z}_i,\ol{z}_j)]_{i,j}$ is invertible for every basis $\{\ol{z}_i\}$ of $P_{r,m}$.

Now we consider $\PP_{r,m}$. The entry $c_{\btop}(z_iz_j)$ of the matrix $M:=[b_{\btop}(z_i,z_j)]_{i,j}$ is zero or homogeneous of degree $\deg(z_i)+\deg(z_j)-b_r$. Thus every term in the expansion of $\det(M)$ is zero or homogeneous of degree $2\sum_i\deg(z_i)-\bin{m}{r}_q\cdot b_r$. Hence, $\det(M)\in A$ is homogeneous, that is, $\det(M)=c\cdot\uptau^k$ for some $c\in\F_q$ and $k\in\N$. The reduction of $M$ modulo $\uptau$ is the matrix of $b_{\btop}$ on $P_{r,m}$ with respect to the images $\ol{z}_i$ of the $z_i$, which is invertible. Hence, $\det(M)$ is not divisible by $\uptau$, which gives $k=0$ and $\det(M)=c\in\F_q^\times$. Therefore, $b_{\btop}$ on $\PP_{r,m}$ is non-degenerate as well.
\end{proof}

The maps $c_{\btop}$ and $b_{\btop}$ extend $K$-linearly to $\PP_{r,m}\otimes_AK$. Since an $A$-basis of $\PP_{r,m}$ is a $K$-basis of $\PP_{r,m}\otimes_AK$, Lemma \ref{lem4.1} implies that $b_{\btop}$ on $\PP_{r,m}\otimes_AK$ is also non-degenerate. Under the isomorphism in Proposition \ref{prop3.5}, we have the following description of $c_{\btop}$.

\begin{lem}\label{lem4.2}
There exist $a_U\in K^\times$ $(U\in\Gr_r(W))$ such that the residue function $c_{\btop}$ on $\PP_{r,m}\otimes_A K$ is
\[c_{\btop}=\sum _{U\in\Gr_r(W)} a_U\cdot \ev_U.\]
\end{lem}

\begin{proof}
For $U\in\Gr_r(W)$, let $\upchi_U\in\PP_{r,m}\otimes_AK$ correspond to the characteristic function of the point $U$ of
$\Gr_r(W)$ under Proposition \ref{prop3.5}. Since the $\upchi_U$ form a $K$-basis of $\PP_{r,m}\otimes_AK$ and $\ev_{U'}(\upchi_U)$ is $1$ for $U'=U$ and $0$ otherwise, it follows that the maps $\ev_U$ form the dual basis. Hence, $c_{\btop}=\sum_Ua_U\cdot\ev_U$ with $a_U:=c_{\btop}(\upchi_U)\in K$. To show that $a_U\neq0$, suppose that $a_U=0$ for some $U$. Then for every $z\in\PP_{r,m}\otimes_AK$, we have
$$b_{\btop}(\upchi_U,z)=c_{\btop}(\upchi_U\cdot z)=\sum_{U'}a_{U'}\cdot\upchi_U(U')\cdot z(U')=a_U\cdot z(U)=0,$$
which contradicts the non-degeneracy of $b_{\btop}$ on $\PP_{r,m}\otimes_AK$, because $\upchi_U\neq0$.
\end{proof}

Let $0\leq r\leq\min(n,m)$, and let $\PP_{r,m}[x_1,\dots,x_n]$ be the polynomial ring in $x_1,\dots,x_n$ with coefficients in
$\PP_{r,m}$. We write $c_{\btop}:\PP_{r,m}[x_1,\dots,x_n]\ra A[x_1,\dots,x_n]$ for the $A$-linear map that applies $c_{\btop}$ to each coefficient. This map is not a ring homomorphism, but it is $A[x_1,\dots,x_n]$-linear, that is, $c_{\btop}(h\cdot f)=h\cdot c_{\btop}(f)$ for $h\in A[x_1,\dots,x_n]$ and $f\in \PP_{r,m}[x_1,\dots,x_n]$.

For the polynomial $S(X)$ in (\ref{eq3.3}) and $u\in \PP_{r,m}$, we define
$\wt{s}_{r,m}(u)=\wt{s}_{r,m}^{~(n)}(u)\in\Q_m(n)$ to be the image of
$$c_{\btop}\left(u\cdot\prod_{j=1}^nS(x_j)\right)\in A[x_1,\dots,x_n].$$
This gives an $A$-linear map $\wt{s}_{r,m}:\PP_{r,m}\ra\Q_m(n)$. Since $S(X)$ is homogeneous of degree $q^m-q^r$ and $c_{\btop}$ is homogeneous of degree $-b_r=-r(q^m-q^r)$, the map $\wt{s}_{r,m}$ is homogeneous of degree $n(q^m-q^r)-b_r=(n-r)(q^m-q^r)$. For example, when $r=0$, we have $L_0(X)=X$, $S(X)=X^{q^m-1}+\uptau$ and $\wt{s}_{0,m}(u)=u\cdot\prod_{j=1}^n(x_j^{q^m-1}+\uptau)$.

To compute the values of $\wt{s}_{r,m}(u)$ on $W^n$, we fix $U\in\Gr_r(W)$. Recall from Section \ref{subsec3.2} that
$u(U)=\ev_U(u)$ for $u\in\PP_{r,m}\otimes_AK$ and that $J_{r,m}(f)(U)=f(U)$ for $f\in\D_r$. Applying $\ev_U$ to the coefficients of (\ref{eq3.3}), we obtain $F_m(X)=\ell_U(X)\cdot g(X)$ in $K[X]$, where $g(X)$ is obtained by applying $\ev_U$ to the coefficients of
$S(X)$. Since $K[X]$ is an integral domain, it follows that $g(X)=F_m(X)/\ell_U(X)$. By (\ref{eq3.1}), the coefficient of $X$ in
$\ell_U(X)$ is $(-1)^rd_{0,r}(U)$, which is nonzero because $d_{0,r}(U)=\Delta_r(u_1,\dots,u_r)^{q-1}$ for a basis $u_1,\dots,u_r$ of $U$. Let us define
\begin{equation}
\label{eq4.1}
c_U:=\frac{(-1)^r\uptau}{d_{0,r}(U)}\in K^\times.
\end{equation}

\begin{lem}\label{lem4.3}
Let $U\in\Gr_r(W)$ and $w\in W$. Then the value of $F_m(X)/\ell_U(X)$ at $w$ is $c_U$ if $w\in U$, and $0$ if $w\notin U$.
\end{lem}

\begin{proof}
Let $g(X)=F_m(X)/\ell_U(X)$. Differentiating both sides of $F_m(X)=\ell_U(X)\cdot g(X)$, we obtain
$\uptau=(-1)^rd_{0,r}(U)\cdot g(X)+\ell_U(X)\cdot g'(X)$. If $w\in U$, then $\ell_U(w)=0$, and hence, $g(w)=c_U$. If $w\in W\setminus U$, then $\ell_U(w)\neq 0$ but $F_m(w)=0$. Hence, $g(w)=0$.
\end{proof}

\begin{lem}\label{lem4.4}
Let $u\in\PP_{r,m}$ and $v\in W^n$. Then
\begin{equation}
\label{eq4.2}
\wt{s}_{r,m}(u)(v)=\sum_{U\in\Gr_r(W),\ U\supseteq\ideal{v}}a_U\cdot c_U^n\cdot u(U),
\end{equation}
where the elements $a_U\in K^\times$ are given in Lemma {\rm\ref{lem4.2}}.
\end{lem}

\begin{proof}
Write $u\cdot\prod_jS(x_j)=\sum_ec_e\cdot x^e$ with $c_e\in\PP_{r,m}$, where $x^e=x_1^{e_1}\cdots x_n^{e_n}$. Since
$\wt{s}_{r,m}(u)$ is the image of $\sum_e c_{\btop}(c_e)\cdot x^e$ and $c_{\btop}$ is $K$-linear on $\PP_{r,m}\otimes_AK$, we have
$$\wt{s}_{r,m}(u)(v)=\sum_e c_{\btop}(c_e)\cdot v^e=c_{\btop}\left(\sum_ec_e\otimes v^e\right)=\sum_{U\in\Gr_r(W)}a_U\cdot\ev_U\left(\sum_ec_e\otimes v^e\right)$$
by Lemma \ref{lem4.2}. Since $\ev_U$ is a homomorphism of $K$-algebras and it maps the coefficients of $S(X)$ to those of
$F_m(X)/\ell_U(X)$, we have
$$\ev_U\left(\sum_ec_e\otimes v^e\right)=u(U)\cdot\prod_{j=1}^n\frac{F_m(v_j)}{\ell_U(v_j)},$$
where the $j$-th factor means the value of $F_m(X)/\ell_U(X)$ at $v_j$. By Lemma \ref{lem4.3}, the product is $c_U^n$ if
$v_1,\dots,v_n\in U$, that is, if $\ideal{v}\subseteq U$, and $0$ otherwise. This proves (\ref{eq4.2}).
\end{proof}

Since the right side of (\ref{eq4.2}) depends only on the subspace $\ideal{v}$, Lemmas \ref{lem2.3} and \ref{lem2.4} imply that $\wt{s}_{r,m}(u)\in\Q_m(n)^G$. If the dimension of $\ideal{v}$ is greater than $r$, then no $U\in\Gr_r(W)$ contains $\ideal{v}$. Therefore, Lemma \ref{lem4.4} implies that $\wt{s}_{r,m}(u)(v)=0$ for all $v\in W^n$ of rank $>r$.

\begin{lem}\label{lem4.5}
For every $U\in\Gr_r(W)$, we have $\wt{s}_{r,m}^{~(r)}(1)=a_U\cdot c_U^r\in\F_q^\times$.
\end{lem}

\begin{proof}
The element $\wt{s}_{r,m}^{~(r)}(1)\in\Q_m(r)$ is homogeneous of degree $(r-r)(q^m-q^r)=0$. By Lemma \ref{lem2.2}, the component of degree $0$ of $\Q_m(r)$ is $\F_q$. Thus $\wt{s}_{r,m}^{~(r)}(1)=c$ for some $c\in\F_q$. Let $U\in\Gr_r(W)$, and let $v\in W^r$ be a basis of $U$. Since $U$ is the only element of $\Gr_r(W)$ containing $\ideal{v}$, it follows from (\ref{eq4.2}) that $c=\wt{s}_{r,m}^{~(r)}(1)(v)=a_U\cdot c_U^r\neq 0$.
\end{proof}

By Lemma \ref{lem4.5}, we may choose a top basis element  $z_{\btop}$ such that $\wt{s}_{r,m}^{~(r)}(1)=1$, that is,
$a_U=c_U^{-r}$ for every $U\in\Gr_r(W)$. If $\rank(v)=r$, then $U=\ideal{v}$ is the only element of $\Gr_r(W)$ containing $\ideal{v}$, and (\ref{eq4.2}) gives 
\begin{equation}
\label{eq4.3}
\wt{s}_{r,m}^{~(n)}(u)(v)=c_U^{\,n-r}\cdot u(U),\quad\text{when $\rank(v)=r$ and } U=\ideal{v},
\end{equation}
for every $n\geq r$.
This means that $\wt{s}_{r,m}(u)$ recovers $u$ on the vectors of rank $r$, up to the factor $c_U^{\,n-r}$, and vanishes on the
vectors of higher rank. However, $\wt{s}_{r,m}(u)$ need not vanish on the vectors of lower rank. For instance, the element $\wt{s}_{1,2}(d)$ in Example \ref{exam4.12} takes the value $\uptau$ at the vector $(0,0)$ of rank $0$.

We define $s_{r,m}=s_{r,m}^{(n)}:\PP_{r,m}\ra Q_m(n)$ as the composite of $\wt{s}_{r,m}$ and the reduction map from $\Q_m(n)$ to
$\Q_m(n)/\uptau\Q_m(n)=Q_m(n)$. Since the reduction map is $G$-equivariant and $\wt{s}_{r,m}(u)\in\Q_m(n)^G$, the image of $s_{r,m}$ lies in $Q_m(n)^G$. Moreover, $s_{r,m}$ vanishes on $\uptau\PP_{r,m}$, because $\wt{s}_{r,m}(\uptau\PP_{r,m})\subseteq\uptau\Q_m(n)$.
For $f\in\D_r$, we define
$$e_{r,m}(f):=s_{r,m}(J_{r,m}(f))\in Q_m(n)^G.$$
Since $s_{r,m}$ vanishes on $\uptau\PP_{r,m}$, the element $e_{r,m}(f)$ depends only on $j_{r,m}(f)$, and $e_{r,m}(f)=s_{r,m}(u)$ for
every lift $u\in\PP_{r,m}$ of $j_{r,m}(f)$. As in Section \ref{sec1}, let us write $\E_m^r(n)=\{e_{r,m}(f)\mid f\in\nabla_r^m\}$ and $\E_m(n)=\bigcup_{r=0}^{\min(n,m)}\E_m^r(n)$. For example, $e_{0,m}(1)=(x_1\cdots x_n)^{q^m-1}$.

\subsection{Special functions from $b_{\btop}$}

To prove that the elements of $\E_m(n)$ are linearly independent, we need linear functions on $Q_m(n)$ that detect $u$ from $s_{r,m}(u)$ and vanish on $s_{k,m}(\PP_{k,m})$ for all $k<r$. These functions have the form $b_{\btop}(\Gamma_r\cdot f,-)$ with $f\in\D_r$, where
\begin{equation}
\label{eq4.4}
\Gamma_r:=\Delta_r(x_1,\dots,x_r)^{q-1}\cdot\prod_{j=1}^{r}x_j^{\,q^r-1-(q-1)q^{j-1}}\cdot\prod_{j=r+1}^{n}x_j^{\,q^r-1}
\in\F_q[x_1,\dots,x_n].
\end{equation}

\begin{lem}\label{lem4.6}
Let $f\in\D_r$ and $u\in\PP_{r,m}$. Then $b_{\btop}(\Gamma_r\cdot f,\wt{s}_{r,m}(u))=c_{\btop}(J_{r,m}(f)\cdot u)$.
\end{lem}

\begin{proof}
If $r=0$, then $\Gamma_0=1$, $f\in\F_q$, and $\wt{s}_{0,m}(u)=u\cdot\prod_j(x_j^{q^m-1}+\uptau)$ has top coefficient $u$. Thus both sides equal $f\cdot u$. Now let $r\geq1$, and define the $\PP_{r,m}$-algebra
$$\R:=\PP_{r,m}[x_1,\dots,x_n]/(L_r(x_1),\dots,L_r(x_n)).$$
Since $L_r(X)$ is monic of degree $q^r$, the argument in the proofs of Lemmas \ref{lem2.1} and \ref{lem2.2} shows that $\R$ is a graded free $\PP_{r,m}$-module with basis the images of the monomials whose exponents are less than $q^r$. The monomial $\prod_jx_j^{q^r-1}$ is the unique basis element of top degree, and we write $c_{\btop}^{\R}:\PP_{r,m}[x_1,\dots,x_n]\ra\PP_{r,m}$ for the composite of the standard surjective map $\PP_{r,m}[x_1,\dots,x_n]\ra \R$ and  the residue function  from $\R$ to $\PP_{r,m}$ with respect to this basis.

First, we observe that for $h\in\PP_{r,m}[x_1,\dots,x_n]$, the coefficient of $\prod_jx_j^{q^m-1}$ in the remainder of $\prod_jS(x_j)\cdot h$ modulo $F_m(x_1),\dots,F_m(x_n)$ equals $c_{\btop}^{\R}(h)$. To see this, write $h=\sum_jL_r(x_j)\cdot h_j+h'$ with
$\deg_{x_j}(h')<q^r$ for all $j$. By (\ref{eq3.3}), each product $\prod_iS(x_i)\cdot L_r(x_j)\cdot h_j$ is divisible by
$F_m(x_j)=L_r(x_j)\cdot S(x_j)$, and hence, its remainder is $0$. On the other hand, $\prod_jS(x_j)\cdot h'$ has degree less than $q^m$ in each variable, which means that its remainder is itself. Since $S(X)$ is monic of degree $q^m-q^r$, the coefficient of $\prod_jx_j^{q^m-1}$ in $\prod_jS(x_j)\cdot h'$ is the coefficient of $\prod_jx_j^{q^r-1}$ in $h'$, which is $c_{\btop}^{\R}(h)$.

Next, for every $h\in A[x_1,\dots,x_n]$, we claim that $c_{\btop}(\wt{s}_{r,m}(u)\cdot h)=c_{\btop}(u\cdot c_{\btop}^{\R}(h))$, where $c_{\btop}$ on the left is the residue function of $\Q_m(n)$ and $c_{\btop}$ on the right is that of $\PP_{r,m}$. Indeed, since the coefficientwise map $c_{\btop}$ is $A[x_1,\dots,x_n]$-linear, $\wt{s}_{r,m}(u)\cdot h$ is the image of $c_{\btop}(u\prod_jS(x_j)\cdot h)$. Moreover, the remainder of each monomial modulo $F_m(x_1),\dots,F_m(x_n)$ has coefficients in $A$, and $c_{\btop}$ is $A$-linear. Thus taking remainders commutes with the coefficientwise map $c_{\btop}$. Hence, $c_{\btop}(\wt{s}_{r,m}(u)\cdot h)$ is the image under $c_{\btop}$ of the coefficient of $\prod_jx_j^{q^m-1}$ in the remainder of $u\prod_jS(x_j)\cdot h$, and we have just seen that this coefficient is $u\cdot c_{\btop}^{\R}(h)$.

We also \textit{claim} that $\Delta_r(x_1,\dots,x_r)\cdot f=\Delta_r(x_1,\dots,x_r)\cdot J_{r,m}(f)$ in $\R$. Let
$1\leq j\leq r$. In $\R$, we have
$$x_j^{q^r}+\sum_{i=0}^{r-1}(-1)^{r-i}J_{r,m}(d_{i,r})\cdot x_j^{q^i}=L_r(x_j)=0.$$
By (\ref{eq1.6}), we also have $x_j^{q^r}+\sum_{i=0}^{r-1}(-1)^{r-i}d_{i,r}\cdot x_j^{q^i}=0$ in $\F_q[x_1,\dots,x_r]$. Subtracting gives
$$\sum_{i=0}^{r-1}x_j^{q^i}\cdot(-1)^{r-i}\left(d_{i,r}-J_{r,m}(d_{i,r})\right)=0\quad\text{in }\R$$
where $1\leq j\leq r$. This is a system of $r$ linear equations for the vector with entries $(-1)^{r-i}(d_{i,r}-J_{r,m}(d_{i,r}))$, and its coefficient matrix $(x_j^{q^i})_{j,i}$ has determinant $\Delta_r(x_1,\dots,x_r)$ by (\ref{eq1.5}). Multiplying by the
adjugate matrix, we obtain $\Delta_r(x_1,\dots,x_r)\cdot(d_{i,r}-J_{r,m}(d_{i,r}))=0$ for all $i$. Since $f$ is a polynomial in
$d_{0,r},\dots,d_{r-1,r}$ by (\ref{eq1.2}), and $J_{r,m}(f)$ is the same polynomial in $J_{r,m}(d_{0,r}),\dots,J_{r,m}(d_{r-1,r})$,
the difference $f-J_{r,m}(f)$ lies in the ideal generated by the elements $d_{i,r}-J_{r,m}(d_{i,r})$. This proves the claim.

Finally, we show that $c_{\btop}^{\R}(\Gamma_r)=1$. To see this, let us order the monomials lexicographically with $x_r>x_{r-1}>\cdots>x_1$. The leading term of $\Delta_r(x_1,\dots,x_r)=\det(x_j^{q^{i-1}})$ is the diagonal term $\prod_{j\leq r}x_j^{q^{j-1}}$, with coefficient $1$. Since the leading term of a product is the product of the leading terms, the leading term of $\Delta_r(x_1,\dots,x_r)^{q-1}$ is $\prod_{j\leq r}x_j^{(q-1)q^{j-1}}$, and thus the leading monomial of $\Gamma_r$ is $\prod_{j\leq n}x_j^{q^r-1}$, with coefficient $1$.
Every other monomial of $\Gamma_r$ has the same total degree $n(q^r-1)$, and hence, at least one of its exponents, say that of $x_j$, is less than $q^r-1$. Reduction modulo $L_r(x_1),\dots,L_r(x_n)$ changes the exponent of a variable only when it is at least $q^r$.
Hence, the exponent of $x_j$ stays below $q^r-1$ in every term of the remainder, and such a monomial does not contribute to
$c_{\btop}^{\R}(\Gamma_r)$.

Since $\Delta_r(x_1,\dots,x_r)$ divides $\Gamma_r$ and $c_{\btop}^{\R}$ is $\PP_{r,m}$-linear, the second claim implies that
$$c_{\btop}^{\R}(\Gamma_r\cdot f)=c_{\btop}^{\R}(\Gamma_r\cdot J_{r,m}(f))=J_{r,m}(f)\cdot c_{\btop}^{\R}(\Gamma_r)=J_{r,m}(f).$$
Together with the first claim for $h=\Gamma_r\cdot f$, this gives $b_{\btop}(\Gamma_r\cdot f,\wt{s}_{r,m}(u))=c_{\btop}\left(u\cdot c_{\btop}^{\R}(\Gamma_r\cdot f)\right)=c_{\btop}(J_{r,m}(f)\cdot u)$.
\end{proof}

\begin{lem}\label{lem4.7}
Let $0\leq k<r\leq\min(n,m)$, $f\in\D_r$ and $u\in\PP_{k,m}$. Then $b_{\btop}(\Gamma_r\cdot f,\wt{s}_{k,m}(u))=0$.
\end{lem}

\begin{proof}
Let $v=(v_1,\dots,v_n)\in W^n$. If $\rank(v)>k$, then $\wt{s}_{k,m}(u)(v)=0$ by Lemma \ref{lem4.4}. If $\rank(v)\leq k<r$, then $v_1,\dots,v_r$ lie in a space of dimension less than $r$. Thus there exists $0\neq (a_1,\dots,a_r)\in\F_q^r$ with
$\sum_ja_jv_j=0$. Then $\sum_ja_jv_j^{q^i}=(\sum_ja_jv_j)^{q^i}=0$ for all $i$. Hence, the columns of the matrix $(v_j^{q^{i-1}})_{i,j}$ in (\ref{eq1.5}) are linearly dependent, which gives $\Delta_r(v_1,\dots,v_r)=0$ and $\Gamma_r(v)=0$. Thus $\Gamma_r\cdot f\cdot\wt{s}_{k,m}(u)$ vanishes on $W^n$, and Lemma \ref{lem2.3} implies that $\Gamma_r\cdot f\cdot \wt{s}_{k,m}(u)=0$ in $\Q_m(n)$. Therefore, $b_{\btop}(\Gamma_r\cdot f,\wt{s}_{k,m}(u))=0$.
\end{proof}

\subsection{Proof of Theorem \ref{LRS}} 

By Theorem \ref{thm3.13} and Proposition \ref{prop3.4}, $J_{r,m}(\nabla_r^m)$ is an $A$-basis of $\PP_{r,m}$. Thus Lemma \ref{lem4.1} implies that the matrix
$$M_r:=\left[c_{\btop}(J_{r,m}(f)\cdot J_{r,m}(f'))\right]_{f,f'\in\nabla_r^m}$$
is invertible over $A$, and its reduction $\ol{M}_r$ modulo $\uptau$ is invertible over $\F_q$.

\begin{thm}\label{thm4.8}
$\E_m(n)$ is an $\F_q$-basis of $Q_m(n)^G$.
\end{thm}

\begin{proof}
We consider the matrix $\left[b_{\btop}(\Gamma_r\cdot f,e_{k,m}(f'))\right]$ over $\F_q$, for which the rows are indexed by the pairs $(r,f)$ and the columns are indexed by the pairs $(k,f')$, with $0\leq r,k\leq\min(n,m)$, $f\in\nabla_r^m$ and $f'\in\nabla_k^m$. Since
$e_{k,m}(f')=s_{k,m}(J_{k,m}(f'))$, the reductions of Lemmas \ref{lem4.6} and \ref{lem4.7} show that, with rows and columns ordered by rank, this matrix has zero blocks for $k<r$ and diagonal blocks $\ol{M}_r$. Since this matrix is block triangular with invertible diagonal blocks, it is invertible. Hence, the elements $e_{k,m}(f')$ of $\E_m(n)$ are pairwise distinct and linearly independent over $\F_q$, and they lie in $Q_m(n)^G$. By Theorem \ref{thm3.13} and Proposition \ref{prop3.3}, their number is $\sum_r|\nabla_r^m|=\sum_r\bin{m}{r}_q$, which equals $\dim_{\F_q}(Q_m(n)^G)$ by Theorem \ref{thm2.14}. Therefore, $\E_m(n)$ is a basis of $Q_m(n)^G$.
\end{proof}

Since $J_{r,m}$ preserves degrees and $\wt{s}_{r,m}$ is homogeneous of degree $(n-r)(q^m-q^r)$, we obtain the following result.

\begin{coro}\label{coro4.9}
For $f\in\nabla_r^m$, the element $e_{r,m}(f)$ of $\E_m(n)$ is homogeneous of degree 
$$\deg(f)+(n-r)(q^m-q^r).$$
\end{coro}

Now we can prove the first main result of this article.

\begin{proof}[Proof of Theorem \ref{LRS}]
By Theorem \ref{thm4.8}, the elements $e_{r,m}(f)$ with $0\leq r\leq\min(n,m)$ and $f\in\nabla_r^m$ form a homogeneous basis of $Q_m(n)^G$, and their degrees are given in Corollary \ref{coro4.9}. Together with (\ref{eq3.11}), this implies that
\[\HS(Q_m(n)^G,t)=\sum_{r=0}^{\min(n,m)}t^{(n-r)(q^m-q^r)}\sum_{f\in\nabla_r^m}t^{\deg(f)}=\sum_{r=0}^{\min(n,m)}t^{(n-r)(q^m-q^r)}\bin{m}{r}_{q,t}.\qedhere\]
\end{proof}

The following property of $\Q_m(n)^G$ will be used in the next section. 

\begin{prop}\label{prop4.10}
Let $0\leq t\leq\min(n,m)+1$. If $z\in\Q_m(n)^G$ and $z(v)=0$ for all $v\in W^n$ of rank at least $t$, then
$z\in\sum_{i<t}\wt{s}_{i,m}(\PP_{i,m}).$
\end{prop}

\begin{proof}
Let $\mathcal{I}:=\{(r,f)\mid r<t,\ f\in \nabla_r^m\}$, and define the $A$-linear maps
$$\Phi:\Q_m(n)\ra A^{\mathcal{I}},\quad z\mapsto\left(b_{\btop}(\Gamma_r\cdot f,z)\right)_{(r,f)\in\mathcal{I}},\qquad
\upiota:A^{\mathcal{I}}\ra\Q_m(n),$$
where $\upiota$ sends the basis vector indexed by $(k,f')$ to $\wt{s}_{k,m}(J_{k,m}(f'))$. Since $J_{k,m}(\nabla_k^m)$ spans
$\PP_{k,m}$, the image of $\upiota$ is $\mathcal{S}:=\sum_{i<t}\wt{s}_{i,m}(\PP_{i,m})$. By Lemmas \ref{lem4.6} and \ref{lem4.7}, the
matrix of $\Phi\circ\upiota$, with rows and columns ordered by rank, has zero blocks for $k<r$ and diagonal blocks $M_r$. Since this matrix is block triangular with invertible diagonal blocks, $\Phi\circ\upiota$ is an isomorphism. Hence, $\upiota$ is injective, and thus
$\mathcal{S}$ is a free $A$-module of rank $\sum_{k<t}\bin{m}{k}_q$, and
$\uppi:=\upiota\circ(\Phi\circ\upiota)^{-1}\circ\Phi:\Q_m(n)\ra\mathcal{S}$ satisfies $\uppi(z)=z$ for $z\in\mathcal{S}$. Thus
$\mathcal{S}$ is a direct summand of $\Q_m(n)$, and $\Q_m(n)=\mathcal{S}\oplus\ker(\Phi)$.

Tensoring this decomposition with $K$ gives $\Q_m(n)\otimes_AK=(\mathcal{S}\otimes_AK)\oplus(\ker(\Phi)\otimes_AK)$. Hence,
$\mathcal{S}\otimes_AK$ is a subspace of $\Q_m(n)\otimes_AK$ of dimension $\sum_{k<t}\bin{m}{k}_q$. By Lemma \ref{lem4.4}, the elements of $\mathcal{S}\otimes_AK$
are $G$-invariant functions on $W^n$ that vanish at all vectors of rank at least $t$. Since a $G$-invariant function is constant on
$G$-orbits, the space of all such functions has a basis consisting of the characteristic functions of the $G$-orbits of rank less
than $t$. By Lemma \ref{lem2.4}, the $G$-orbits of rank $k$ correspond to the $\bin{m}{k}_q$ elements of $\Gr_k(W)$. Thus this space also has dimension $\sum_{k<t}\bin{m}{k}_q$, and since it contains $\mathcal{S}\otimes_AK$, the two spaces coincide.

Now let $z$ be an element as in the statement. By the previous paragraph, the images of $z$ and $\uppi(z)$ in $\Q_m(n)\otimes_AK$ lie in
$\mathcal{S}\otimes_AK$. Since $z-\uppi(z)\in\ker(\Phi)$, the image of $z-\uppi(z)$ in $\Q_m(n)\otimes_AK$ lies in
$(\mathcal{S}\otimes_AK)\cap(\ker(\Phi)\otimes_AK)=0$. Since $\Q_m(n)$ is a free $A$-module, the map $\Q_m(n)\ra\Q_m(n)\otimes_AK$ is injective. Hence, $z=\uppi(z)\in\mathcal{S}$.
\end{proof}

\subsection{Examples}\label{subsec4.4}

We first compute the component of rank 1 of $\E_m(n)$ in closed form, using the notation of Example \ref{exam3.16}.

\begin{exam}\label{exam4.11}{\rm
Let $r=1$ and $0\leq a<[m]_q$. We show that $e_{1,m}(d_{0,1}^{\,a})$ is the image in $Q_m(n)$ of the polynomial
\begin{equation}
\label{eq4.5}
\sum_{j_1+\cdots+j_n=[m]_q-1-a,\ j_i\geq0}\ \prod_{i=1}^nx_i^{([m]_q-1-j_i)(q-1)}\in\F_q[x_1,\dots,x_n].
\end{equation}
This polynomial is the sum of all monomials $\prod_ix_i^{(q-1)k_i}$ with $0\leq k_i\leq[m]_q-1$ and
$\sum_ik_i=(n-1)([m]_q-1)+a$, where $k_i=[m]_q-1-j_i$. Since every exponent is at most $([m]_q-1)(q-1)<q^m$, distinct monomials in
(\ref{eq4.5}) remain distinct in $Q_m(n)$.

In the construction of Section \ref{subsec4.1}, we choose the basis $\{1,d,\dots,d^{[m]_q-1}\}$ of $P_{1,m}$, whose lift is an $A$-basis of $\PP_{1,m}$,
with top element $z_{\btop}=d^{[m]_q-1}$ of degree $b_1$. Then $c_{\btop}(d^j)=0$ for $j<[m]_q-1$. By Example \ref{exam3.16}, the
coefficient of $x_1^0$ in $S(x_1)$ is $d^{[m]_q-1}$, and the other coefficients are $d^j$ with $j<[m]_q-1$. Hence,
$\wt{s}_{1,m}^{~(1)}(1)=c_{\btop}(S(x_1))=1$. Since $d^{[m]_q}=-\uptau$ in $\PP_{1,m}$, the element $e_{1,m}(d_{0,1}^{\,a})=s_{1,m}(d^a)$ is the image in $Q_m(n)$ of the
coefficient of $d^{[m]_q-1}$ in
$$d^a\cdot\prod_{i=1}^nS(x_i)=\sum_{j_1,\dots,j_n=0}^{[m]_q-1}d^{\,a+j_1+\cdots+j_n}\cdot\prod_{i=1}^nx_i^{([m]_q-1-j_i)(q-1)}$$
modulo $\uptau$, and this coefficient is the polynomial (\ref{eq4.5}).
\hbo}\end{exam}

The component of rank $m$ is also simple when $m\leq n$. In this case, $\nabla_m^m=\{1\}$. Since $L_m(X)$ divides $F_m(X)$ in
$\PP_{m,m}[X]$ by (\ref{eq3.3}) and both polynomials are monic of degree $q^m$, we have $L_m(X)=F_m(X)$ and $S(X)=1$. Thus the images
of the Dickson invariants in $\PP_{m,m}$ lie in $A$, and $\PP_{m,m}=A$ by Proposition \ref{prop3.4}. Moreover, $c_{\btop}$ on $\PP_{m,m}$ is the identity map, and $\wt{s}_{m,m}^{~(n)}(1)=c_{\btop}(1)=1$. In particular,
$e_{m,m}(1)=1$. This agrees with (\ref{eq4.3}): the only $m$-dimensional subspace of $W$ is $W$, and $\ell_W(X)=F_m(X)$ gives
$(-1)^md_{0,m}(W)=\uptau$ and $c_W=1$.

The next two examples compute all objects of Section \ref{sec4} for $n=m=2$. In characteristic $2$, all signs disappear, and the case $q=3$ shows the role of the signs.

\begin{exam}\label{exam4.12}{\rm
Let $q=2$ and $n=m=2$. Then $q^m=4$, $[m]_q=3$ and $b_1=2$.

\textsc{(1) Roots and lines.} We have $F_2(X)=X^4+\uptau X=X(X^3+\uptau)$. If $w\in K$ satisfies $w^3=\uptau$ and $\upzeta\in\F_4$
satisfies $\upzeta^2+\upzeta+1=0$, then $W=\{0,w,\upzeta w,\upzeta^2w\}$. The three lines of $W$ are $U=\{0,u\}$ with $u\in
W\setminus\{0\}$. For such a line, $\ell_U(X)=X^2+uX$. Thus $d_{0,1}(U)=u$, and $c_U=\uptau/u=u^2$, because $u^3=\uptau$.

\textsc{(2) The quotient $\PP_{1,2}$.} By Example \ref{exam3.16}, we have $\PP_{1,2}=A[d]/(d^3+\uptau)$, $P_{1,2}=\F_2[d]/(d^3)$ and
$S(X)=X^2+dX+d^2$. The homomorphism $\ev_U$ sends $d$ to $u$, and $F_2(X)/\ell_U(X)=X^2+uX+u^2$ takes the value $u^2=c_U$ at $0$ and
$u$, and the value $u^2(\upzeta^2+\upzeta+1)=0$ at $\upzeta u$, as Lemma \ref{lem4.3} predicts.

\textsc{(3) The residue function.} By Example \ref{exam4.11}, $c_{\btop}:\PP_{1,2}\ra A$ is the coefficient of $d^2$ with respect to the
basis $\{1,d,d^2\}$. On the generic fibre, $c_{\btop}=\sum_Ua_U\cdot\ev_U$ with $a_U=c_U^{-1}=u^{-2}$. Indeed, $\sum_Ua_U\cdot
u^2=3=1=c_{\btop}(d^2)$ and $\sum_Ua_U=\uptau^{-1}\sum_uu=0=c_{\btop}(1)$.

\textsc{(4) The basis $\E_2(2)$.} Expanding the product gives 
$$S(x_1)S(x_2)=x_1^2x_2^2+d(x_1^2x_2+x_1x_2^2)+d^2(x_1^2+x_1x_2+x_2^2)+d^3(x_1+x_2)+d^4,$$
and in $\PP_{1,2}$, we have $d^3=\uptau$, $d^4=\uptau d$ and $d^5=\uptau d^2$. Taking the coefficient of $d^2$ in $u\cdot
S(x_1)S(x_2)$ for $u=1,d,d^2$, we obtain 
$$\wt{s}_{1,2}(1)=x_1^2+x_1x_2+x_2^2,\quad \wt{s}_{1,2}(d)=x_1^2x_2+x_1x_2^2+\uptau,\quad
\wt{s}_{1,2}(d^2)=x_1^2x_2^2+\uptau(x_1+x_2).$$
For instance, $\wt{s}_{1,2}(d)(u,0)=\uptau=u^2\cdot u=c_U\cdot d_{0,1}(U)$, as (\ref{eq4.3}) predicts. The component  of rank 1 of
$\E_2(2)$ consists of $s_{1,2}(1)=x_1^2+x_1x_2+x_2^2$, $s_{1,2}(d)=x_1^2x_2+x_1x_2^2$ and $s_{1,2}(d^2)=x_1^2x_2^2$. Together with
$e_{0,2}(1)=(x_1x_2)^3$ and $e_{2,2}(1)=1$, these elements form the basis $\E_2(2)$ of $Q_2(2)^{\GL_2(\F_2)}$.

\textsc{(5) Special functions.} For $r=1$, we have $\Gamma_1=x_1x_2$ and $d_{0,1}=x_1$. Thus $b_{\btop}(\Gamma_1\cdot f,z)$ is the coefficient
of $x_1^3x_2^3$ in $x_1x_2\cdot f\cdot z\in Q_2(2)$, and
\begin{eqnarray*}
&b_{\btop}(\Gamma_1,s_{1,2}(d^2))=1=c_{\btop}(d^2),\qquad b_{\btop}(\Gamma_1\cdot d_{0,1},s_{1,2}(d))=1=c_{\btop}(d^2),&\\
&b_{\btop}(\Gamma_1,s_{1,2}(1))=0=c_{\btop}(1).&
\end{eqnarray*}
Moreover, $b_{\btop}(\Gamma_1\cdot f,e_{0,2}(1))=0$ for $f\in\D_1$. For $r=2$, we have $\Gamma_2=\Delta_2(x_1,x_2)\cdot x_1^2x_2=x_1^3x_2^3+x_1^4x_2^2$, which is congruent to $x_1^3x_2^3$
modulo $(x_1^4,x_2^4)$. Hence, $b_{\btop}(\Gamma_2,-)$ vanishes in positive degrees and takes the value $1$ at $1$.
\hbo}\end{exam}

\begin{exam}\label{exam4.13}{\rm
Let $q=3$ and $n=m=2$. Then $q^m=9$, $[m]_q=4$ and $b_1=9-3=6$.

\textsc{(1) Roots and lines.} We have $F_2(X)=X^9+\uptau X=X(X^8+\uptau)$. Thus $W=\{0\}\cup\{u\in K\mid u^8=-\uptau\}$, a
$2$-dimensional $\F_3$-space with $9$ elements, and the $4$ lines of $W$ are $U=\{0,u,-u\}$. For such a line,
$\ell_U(X)=X(X-u)(X+u)=X^3-u^2X$, and hence, $d_{0,1}(U)=u^2$. Since $-\uptau=u^8$, we have
$$c_U=\frac{-\uptau}{d_{0,1}(U)}=\frac{u^8}{u^2}=u^6.$$

\textsc{(2) The quotient $\PP_{1,2}$.} By Example \ref{exam3.16}, we have $\PP_{1,2}=A[d]/(d^4+\uptau)$, $P_{1,2}=\F_3[d]/(d^4)$ and $S(X)=X^6+dX^4+d^2X^2+d^3.$
The homomorphism $\ev_U$ corresponding to $U=\{0,\pm u\}$ sends $d$ to $u^2$, because $(u^2)^4=u^8=-\uptau$. For this line,
$$\frac{F_2(X)}{\ell_U(X)}=\frac{X^8+\uptau}{X^2-u^2}=\frac{X^8-u^8}{X^2-u^2}=X^6+u^2X^4+u^4X^2+u^6.$$
The value of this polynomial at $\pm u$ is $4u^6=u^6=c_U$, and the value at $0$ is $u^6=c_U$. For $w\in W\setminus U$, we have
$w^8=u^8$ and $w^2\neq u^2$, and hence the value at $w$ is $0$.

\textsc{(3) The residue function.} By Example \ref{exam4.11}, $c_{\btop}:\PP_{1,2}\ra A$ is the coefficient of $d^3$ with respect to the
basis $\{1,d,d^2,d^3\}$. On the generic fibre, $c_{\btop}=\sum_Ua_U\cdot\ev_U$ with $a_U=c_U^{-1}=u^{-6}$. For instance,
$c_{\btop}(d^3)=\sum_Uu^{-6}u^6=4=1$.

\textsc{(4) The basis $\E_2(2)$.} Expanding $d^a\cdot S(x_1)S(x_2)$, reducing with $d^4=-\uptau$, and taking the coefficient of $d^3$, we
obtain
\begin{eqnarray*}
\wt{s}_{1,2}(1)&=&x_1^6+x_1^4x_2^2+x_1^2x_2^4+x_2^6,\\
\wt{s}_{1,2}(d)&=&x_1^6x_2^2+x_1^4x_2^4+x_1^2x_2^6-\uptau,\\
\wt{s}_{1,2}(d^2)&=&x_1^6x_2^4+x_1^4x_2^6-\uptau(x_1^2+x_2^2),\\
\wt{s}_{1,2}(d^3)&=&x_1^6x_2^6-\uptau(x_1^4+x_1^2x_2^2+x_2^4).
\end{eqnarray*}
For instance, $\wt{s}_{1,2}(d^2)(u,0)=-\uptau u^2$ and $c_U\cdot d_{0,1}(U)^2=u^6u^4=u^8u^2=-\uptau u^2$, as (\ref{eq4.3})
predicts. The reductions $s_{1,2}(d^a)$ $(0\leq a\leq3)$, together with $e_{0,2}(1)=(x_1x_2)^8$ and $e_{2,2}(1)=1$, form the basis
$\E_2(2)$ of $Q_2(2)^{\GL_2(\F_3)}$, with Hilbert series $$1+t^6+t^8+t^{10}+t^{12}+t^{16}.$$
 The element
$s_{1,2}(d^2)=x_1^4x_2^4(x_1^2+x_2^2)$ does not lie in the image of $\D_2$ in $Q_2(2)$. Indeed, $\D_2=\F_3[d_{0,2},d_{1,2}]$ has generators of degrees $8$ and $6$, and since $10$ is not of the form $6i+8j$ with $i,j\in\N$, the algebra $\D_2$ has no nonzero element of degree $10$.
Therefore, the natural map from $\D_2$ to $Q_2(2)^{\GL_2(\F_3)}$ is not surjective.

\textsc{(5) Special functions.} Since $\Gamma_1=x_1^2x_2^2$ and $d_{0,1}=x_1^2$, the linear function $b_{\btop}(\Gamma_1\cdot
d_{0,1}^{\,k},-)$ on $Q_2(2)$ sends $z$ to the coefficient of $x_1^8x_2^8$ in $x_1^{2+2k}x_2^2\cdot z$. For instance,
\begin{eqnarray*}
&b_{\btop}(\Gamma_1,s_{1,2}(d^3))=1=c_{\btop}(d^3),\qquad b_{\btop}(\Gamma_1\cdot d_{0,1},s_{1,2}(d^2))=1=c_{\btop}(d^3),&\\
&b_{\btop}(\Gamma_1,s_{1,2}(1))=0=c_{\btop}(1).&
\end{eqnarray*}
For $r=2$, we have
$$\Gamma_2=\Delta_2(x_1,x_2)^2\cdot x_1^6x_2^2=x_1^8x_2^8+x_1^{10}x_2^6+x_1^{12}x_2^4\equiv x_1^8x_2^8\pmod{(x_1^9,x_2^9)}.$$
As in Example \ref{exam4.12}, $b_{\btop}(\Gamma_2,-)$ vanishes in positive degrees and takes the value $1$ at $1$.
\hbo}\end{exam}

%%%%%%%%%%%%%%%%%%%%%%%%%%%Sections%%%%%%%%%%%%%%%%%%%%%%%%
\section{Proof of Theorem \ref{HHN}}\label{sec5}
\setcounter{equation}{0}
\renewcommand{\theequation}
{5.\arabic{equation}}
\setcounter{theorem}{0}
\renewcommand{\thetheorem}
{5.\arabic{theorem}}

\noindent The main goal of this section is to prove Theorem \ref{HHN} by comparing the set $\B_m(n)$ with the basis $\E_m(n)$ of
Theorem \ref{thm4.8}. To do this, we replace $x_j^{q^m}$ with $F_m(x_j)=x_j^{q^m}+\uptau\cdot x_j$ in the definition (\ref{eq1.9}) of
the $\updelta$-operator. We show that the resulting elements are polynomials over $A$ whose images in $\Q_m(n)$ are $G$-invariant, and that their values at the
vectors of rank at least $r$ agree with those of the elements $\wt{s}_{r,m}(J_{r,m}(f))$ in Section \ref{sec4}. Then Proposition
\ref{prop4.10} gives the comparison.

\subsection{Subset formula and polynomiality}\label{subsec5.1}

The following fact about Moore determinants is well known; see for example, \cite[Section 8]{FS16} or \cite{Wil83}.
We include a short proof for the reader's convenience.

\begin{lem}\label{lem5.1}
$\Delta_{r+1}(x,X)=\Delta_r(x)\cdot L_r(X)$, where $(x,X)=(x_1,\dots,x_r,X)$.
\end{lem}

\begin{proof}
Expanding $\Delta_{r+1}(x,X)$ along the last column, we find that $\Delta_{r+1}(x,X)$ is a linear combination of
$X,X^q,\dots,X^{q^r}$ in which the coefficient of $X^{q^r}$ is $\Delta_r(x)$. For $a=(a_1,\dots,a_r)\in\F_q^r$, the substitution
$X=-\sum_ia_ix_i$ makes the last column a linear combination of the other columns, because $(\sum_ia_ix_i)^{q^k}=\sum_ia_ix_i^{q^k}$.
Hence, the $q^r$ distinct elements $-\sum_ia_ix_i$ are roots of $\Delta_{r+1}(x,X)$. Since $\Delta_{r+1}(x,X)$ has degree $q^r$ in $X$ with leading coefficient $\Delta_r(x)$, we conclude that $\Delta_{r+1}(x,X)=\Delta_r(x)\cdot
L_r(X)$.
\end{proof}

For a vector $y=(y_1,\dots,y_r)$ of elements in a commutative ring containing $\F_q$, we write $L_r(y;X)$ for the polynomial obtained
from $L_r(X)$ in (\ref{eq1.6}) by replacing $x_i$ with $y_i$ for $1\leq i\leq r$, that is,
$$L_r(y;X)=\prod_{(a_1,\dots,a_r)\in\F_q^r}\left(X+\sum_{i=1}^r a_iy_i\right)=X^{q^r}+\sum_{i=0}^{r-1}(-1)^{r-i}d_{i,r}(y)\cdot X^{q^i}.$$
Thus $L_r(x;X)=L_r(X)$, and $L_r(u;X)=\ell_U(X)$ if $u$ is a basis of $U\in\Gr_r(W)$ by (\ref{eq3.1}). Moreover, $L_r(y;X)$ is
$\F_q$-linear in $X$, and $L_r(y;y_i)=0$ for $1\leq i\leq r$. Applying Lemma \ref{lem5.1} repeatedly, we obtain
\begin{equation}
\label{eq5.1}
\Delta_r(x_1,\dots,x_r)=\prod_{j=1}^r L_{j-1}(x_1,\dots,x_{j-1};x_j)=\prod_{j=1}^r\ \prod_{a\in\F_q^{j-1}}\left(x_j+\sum_{i<j}a_ix_i\right).
\end{equation}
Hence, $\Delta_r(x_1,\dots,x_r)$ is the product of the nonzero linear forms in $x_1,\dots,x_r$ with coefficients in $\F_q$
whose last nonzero coefficient is $1$, one from each class of proportional forms.  These $L_{j-1}(x_1,\dots,x_{j-1};x_j)$ are
also called \textit{Mui invariants} in $x_1,\dots,x_j$; see, for example, \cite[Section 3.4]{CW11}.
Moreover, it is well known that
\begin{equation}
\label{eq5.2}
\Delta_r(x\cdot g)=\det(g)\cdot\Delta_r(x)\quad\text{and}\quad L_r(x\cdot g;X)=L_r(x;X)\quad\text{for all }g\in\GL_r(\F_q).
\end{equation}

Let $R$ be either $\F_q$ or $A$, and write $R(x_1,\dots,x_c)$ for the field of fractions of $R[x_1,\dots,x_c]$. For
$\upvarphi(X)\in R[X]$ and $c\geq r$, we define the map $\updelta^{\upvarphi}_{r+1}:R(x_1,\dots,x_c)\ra R(x_1,\dots,x_{c+1})$ by
\begin{equation}
\label{eq5.3}
 \updelta^{\upvarphi}_{r+1}(h):=\frac{1}{\Delta_{r+1}(x_1,\dots,x_{r+1})}\det
 \begin{pmatrix}
 x_1&\cdots&x_{r+1}\\
 \vdots&&\vdots\\
 x_1^{q^{r-1}}&\cdots&x_{r+1}^{q^{r-1}}\\
 \upvarphi(x_1)h(\wh{x}_1)&\cdots&\upvarphi(x_{r+1})h(\wh{x}_{r+1})
 \end{pmatrix}.
\end{equation}
Thus $\updelta_{r+1;m}=\updelta^{\upvarphi}_{r+1}$ for $\upvarphi(X)=X^{q^m}$ in (\ref{eq1.9}), and we call $\updelta^{F_m}_{r+1}$ the
\textit{deformed $\updelta$-operator}. For $\upvarphi(X)=X^{q^m}$ and $R=\F_q$, Ha, Hai and Nghia proved the subset formula in Proposition \ref{prop5.3} below and the polynomiality of $\updelta^c_{r+1;m}(f)$ in
\cite[Propositions 2.1 and 3.2]{HHN24}. We need both results for $\upvarphi(X)=F_m(X)$ and $R=A$.

\begin{lem}\label{lem5.2}
Let $\upvarphi(X)\in R[X]$ and $h\in R(x_1,\dots,x_c)$ with $c\geq r$. Then
$$\updelta^{\upvarphi}_{r+1}(h)=\sum_{j=1}^{r+1}\frac{\upvarphi(x_j)\cdot h(\wh{x}_j)}{L_r(x_{[r+1]\setminus\{j\}};x_j)}.$$
\end{lem}

\begin{proof}
Expanding the determinant in (\ref{eq5.3}) along the last row, we obtain
$$ \updelta^{\upvarphi}_{r+1}(h)=\frac{1}{\Delta_{r+1}(x_1,\dots,x_{r+1})}\sum_{j=1}^{r+1}(-1)^{r+1+j}\upvarphi(x_j)\cdot h(\wh{x}_j)\cdot\Delta_r(x_{[r+1]\setminus\{j\}}).$$
Moving column $j$ of $\Delta_{r+1}(x_1,\dots,x_{r+1})$ to the last position and applying Lemma \ref{lem5.1}, we find that
$\Delta_{r+1}(x_1,\dots,x_{r+1})=(-1)^{r+1-j}\Delta_r(x_{[r+1]\setminus\{j\}})\cdot L_r(x_{[r+1]\setminus\{j\}};x_j)$ for each $j$.
After division, the factor $\Delta_r(x_{[r+1]\setminus\{j\}})$ cancels, and the signs cancel because $(-1)^{r+1+j}=(-1)^{r+1-j}$.
\end{proof}

For $I\subseteq[r+c]$, we write $\ol{I}=[r+c]\setminus I$, $\upvarphi(x_I):=\prod_{i\in I}\upvarphi(x_i)$ and
$L_r(x_{\ol{I}};x_I):=\prod_{i\in I}L_r(x_{\ol{I}};x_i)$.

\begin{prop}\label{prop5.3}
Let $\upvarphi(X)\in R[X]$, $f\in\D_r$ and $c\geq0$. Then
$$(\updelta^{\upvarphi}_{r+1})^{c}(f)=\sum_{I\subseteq[r+c],\ |I|=c}\frac{f(x_{\ol{I}})\cdot\upvarphi(x_I)}{L_r(x_{\ol{I}};x_I)}.$$
\end{prop}

\begin{proof}
For $\upvarphi(X)=X^{q^m}$ and $R=\F_q$, this formula is \cite[Proposition 2.1]{HHN24}. Since the argument there does not depend on the form of $\upvarphi$, we follow it and use induction on $c$. For $c=0$, both sides equal $f$. Let
$h=(\updelta^{\upvarphi}_{r+1})^c(f)$. By the induction hypothesis, $h$ is given by the subset formula. Since $f$ is symmetric and
$L_r(x_{\ol{I}};x_i)$ depends only on the set $\ol{I}$, the function $h$ is symmetric, and $h(\wh{x}_j)$ is the same subset sum over
the $c$-subsets $I$ of $[r+c+1]\setminus\{j\}$, with complements taken in $[r+c+1]\setminus\{j\}$. We substitute this expression into
Lemma \ref{lem5.2}. The pairs $(j,I)$ with $j\in[r+1]$ and $I\subseteq[r+c+1]\setminus\{j\}$ correspond bijectively, via $I'=I\cup\{j\}$,
to the pairs $(I',j)$ with $|I'|=c+1$ and $j\in I'\cap[r+1]$, and the complement of $I$ in $[r+c+1]\setminus\{j\}$ is
$\ol{I'}=[r+c+1]\setminus I'$. Since $L_r(x_{\ol{I'}};x_{I'})=L_r(x_{\ol{I'}};x_j)\cdot L_r(x_{\ol{I'}};x_{I})$, it suffices to prove that
\begin{equation}
\label{eq5.4}
\sum_{j\in I'\cap[r+1]}\frac{L_r(x_{\ol{I'}};x_j)}{L_r(x_{[r+1]\setminus\{j\}};x_j)}=1
\end{equation}
for every $I'$. If $j\in[r+1]\setminus I'$, then $j\in\ol{I'}$ and $L_r(x_{\ol{I'}};x_j)=0$. Thus we may take the sum over all
$j\in[r+1]$. As in the proof of Lemma \ref{lem5.2}, we have
$$\frac{1}{L_r(x_{[r+1]\setminus\{j\}};x_j)}=(-1)^{r+1-j}\frac{\Delta_r(x_{[r+1]\setminus\{j\}})}{\Delta_{r+1}(x_1,\dots,x_{r+1})}.$$ Since $|\ol{I'}|=r$, we
have $L_r(x_{\ol{I'}};X)=\sum_{i=0}^{r}k_i\cdot X^{q^i}$ with $k_r=1$, and the coefficients $k_i$ do not depend on $j$. For $0\leq i\leq
r$, the sum $\sum_{j=1}^{r+1}(-1)^{r+1+j}x_j^{q^i}\Delta_r(x_{[r+1]\setminus\{j\}})$ is the expansion along the last row of the
determinant with rows $x^{q^0},\dots,x^{q^{r-1}},x^{q^i}$, which equals $\Delta_{r+1}(x_1,\dots,x_{r+1})$ for $i=r$ and $0$ for
$i<r$. Therefore, the left side of (\ref{eq5.4}) equals $k_r=1$, as desired.
\end{proof}

To prove that the subset sums in Proposition \ref{prop5.3} are polynomials, we use the following terminology. Recall that $R[x_1,\dots,x_{r+c}]$ is a unique
factorization domain with group of units $\F_q^\times$. For a prime element $\upomega$ of $R[x_1,\dots,x_{r+c}]$, we say that a
rational function $\eta$ has \textit{no pole along} $\upomega$ if $\eta=a/b$ with polynomials $a,b$ and $\upomega\nmid b$. A rational function
with no pole along any prime element is a polynomial. If $\eta$ has no pole along $\upomega$, then the reduction of $\eta$ modulo $\upomega$
is a well-defined element of the field of fractions of the domain $R[x_1,\dots,x_{r+c}]/(\upomega)$, and $\eta/\upomega$ has no pole
along $\upomega$ if and only if this reduction is zero.

\begin{prop}\label{prop5.4}
Suppose that $f\in\D_r$ and $c\geq0$. Let $h\in R[z_1,\dots,z_c]$ be symmetric and $\F_q$-linear in each variable $z_i$. Then
$$\eta:=\sum_{I\subseteq[r+c],\ |I|=c}\frac{f(x_{\ol{I}})\cdot h(x_I)}{L_r(x_{\ol{I}};x_I)}\in R[x_1,\dots,x_{r+c}].$$
\end{prop}

\begin{proof}
A nonzero linear form $\sum_i\upalpha_ix_i$ with $\upalpha_i\in\F_q$ is a prime element of
$R[x_1,\dots,x_{r+c}]$, and two such forms are associate if and only if they are proportional. The denominator of the term indexed by
$I$ is the product of the forms $x_i+\sum_{k\in\ol{I}}b_kx_k$ with $i\in I$ and $b=(b_k)\in\F_q^{\ol{I}}$, and these forms are pairwise
non-proportional. Thus it suffices to show that $\eta$ has no pole along each such form $\upomega$.

Since $h$ is $\F_q$-linear in $z_1$, we have $h(0,z_2,\dots,z_c)=0$, and hence, $z_1$ divides $h$. By
symmetry, each $z_j$ divides $h$. A form proportional to $x_i$ occurs in the denominator of a term only as the factor with $b=0$ of
$L_r(x_{\ol{I}};x_i)$ with $i\in I$, and this factor occurs once. The factor $x_i$ of $h(x_I)$ cancels this factor. Hence, $\eta$ has no
pole along $x_i$ for every $i$.

Moreover, the sum $\eta$ is symmetric in $x_1,\dots,x_{r+c}$, because $f$ and $h$ are symmetric and $L_r(x_{\ol{I}};x_i)$
depends only on the set $\ol{I}$. Hence, $\eta$ has no pole along $\upomega$ if and only if $\eta$ has no pole along $\upsigma(\upomega)$ for
any permutation $\upsigma$ of the variables. Therefore, we may assume that
$$\upomega=x_{a+1}+\upalpha_1x_1+\cdots+\upalpha_ax_a\quad\text{with } a\geq1\text{ and }\upalpha_k\in\F_q^\times,$$
and we set $\upalpha_{a+1}:=1$. Moreover, a form $x_i+\sum_{k\in\ol{I}}b_kx_k$ is proportional to $\upomega$ if and only if
$i\in[a+1]$ and $[a+1]\setminus\{i\}\subseteq\ol{I}$. Hence, these terms are indexed by the pairs $(E,i)$ with
$E\subseteq[r+c]\setminus[a+1]$, $|E|=r-a$ and $i\in[a+1]$, where
$$\ol{I}_i=([a+1]\setminus\{i\})\cup E,\qquad I_i=\{i\}\cup E',\qquad E'=[r+c]\setminus([a+1]\cup E).$$
If $a>r$, there are no such terms. Fix $E$, and let $\Sigma_E$ be the sum of the corresponding $a+1$ terms. It suffices to show that
$\Sigma_E$ has no pole along $\upomega$.

Let us list $\ol{I}_i$ in increasing order, and write $y=x_{\ol{I}_{a+1}}=(x_1,\dots,x_a,x_E)$ and
$\uppi_i=\prod_{j\in E'}L_r(x_{\ol{I}_i};x_j)$. Let $\theta=\Delta_{r+1}(x_1,\dots,x_{a+1},x_E)$. Moving $x_i$ from the last position to
position $i$ requires $r+1-i$ transpositions. Thus Lemma \ref{lem5.1} gives
$$L_r(x_{\ol{I}_i};x_i)=\frac{\Delta_{r+1}(x_{\ol{I}_i},x_i)}{\Delta_r(x_{\ol{I}_i})}=\frac{(-1)^{r+1-i}\cdot\theta}{\Delta_r(x_{\ol{I}_i})}.$$
It follows from (\ref{eq5.1}) that $\theta$ is the product of the nonzero linear forms in $x_1,\dots,x_{a+1},x_E$ whose last nonzero coefficient
is $1$, one from each class of proportional forms. In particular, $\theta=\upomega\cdot\theta'$ with $\upomega\nmid\theta'$. Since each
factor of $\uppi_i$ involves some $x_j$ with $j\in E'$, no factor of $\uppi_i$ is proportional to $\upomega$. Using the symmetry of $h$, we
obtain
$$\Sigma_E=\frac{1}{\upomega\cdot\theta'}\sum_{i=1}^{a+1}\frac{(-1)^{r+1-i}\cdot f(x_{\ol{I}_i})\cdot\Delta_r(x_{\ol{I}_i})\cdot
h(x_i,x_{E'})}{\uppi_i}.$$
Hence, it suffices to show that the reduction of the last sum modulo $\upomega$ is zero.

Modulo $\upomega$, we have $x_{a+1}=-\sum_{k\leq a}\upalpha_kx_k$, and the remaining variables
are algebraically independent. For $i\leq a$, the vector $x_{\ol{I}_i}=(x_1,\dots,\wh{x_i},\dots,x_a,x_{a+1},x_E)$ is congruent to
$y\cdot g_i$ for a matrix $g_i\in\GL_r(\F_q)$ with $\det(g_i)=-\upalpha_i(-1)^{a-i}$, and for $i=a+1$, we have $g_{a+1}=1$. By the
$\GL_r(\F_q)$-invariance of $f$ and (\ref{eq5.2}), we obtain
$$f(x_{\ol{I}_i})\equiv f(y),\qquad\Delta_r(x_{\ol{I}_i})\equiv\det(g_i)\cdot\Delta_r(y),\qquad\uppi_i\equiv\uppi_{a+1}.$$
Moreover, $(-1)^{r+1-i}\det(g_i)=(-1)^{r+a}\upalpha_i$, which also holds for $i=a+1$. Therefore, the sum is congruent to
$$(-1)^{r+a}\frac{f(y)\cdot\Delta_r(y)}{\uppi_{a+1}}\sum_{i=1}^{a+1}\upalpha_i\cdot h(x_i,x_{E'})
=(-1)^{r+a}\frac{f(y)\cdot\Delta_r(y)}{\uppi_{a+1}}\cdot h(\upomega,x_{E'})\equiv0,$$
by the $\F_q$-linearity of $h$ in its first variable and $h(0,x_{E'})=0$.
\end{proof}

\begin{coro}\label{coro5.5}
Let $f\in\D_r$ and $c\geq0$. Then $\updelta^{c}_{r+1;m}(f)$ is the reduction modulo $\uptau$ of the polynomial
$(\updelta^{F_m}_{r+1})^c(f)\in A[x_1,\dots,x_{r+c}]$, which is homogeneous of degree $\deg(f)+c(q^m-q^r)$.
\end{coro}

\begin{proof}
Since $X^{q^m}$ and $F_m(X)$ are $\F_q$-linear, the polynomial $h(z_1,\dots,z_c)=\prod_i\upvarphi(z_i)$ satisfies the hypotheses of
Proposition \ref{prop5.4} for $\upvarphi\in\{X^{q^m},F_m(X)\}$. Together with Proposition \ref{prop5.3}, this proves that
$\updelta^{c}_{r+1;m}(f)\in\F_q[x_1,\dots,x_{r+c}]$ and $(\updelta^{F_m}_{r+1})^c(f)\in A[x_1,\dots,x_{r+c}]$. Each term of the subset formula is homogeneous of degree $\deg(f)+c(q^m-q^r)$, because $X^{q^m}$ and $F_m(X)$ are homogeneous of degree $q^m$ and each $L_r(x_{\ol{I}};x_i)$ is homogeneous of degree $q^r$.
Let $\uppi\in\F_q[x_1,\dots,x_{r+c}]$ be the product of the linear forms occurring in the denominators of the subset formula. Since
$F_m(x_I)-x_I^{q^m}\in\uptau A[x_1,\dots,x_{r+c}]$ and each denominator divides $\uppi$, the polynomial
$\uppi\cdot\left((\updelta^{F_m}_{r+1})^c(f)-\updelta^{c}_{r+1;m}(f)\right)$ is divisible by $\uptau$. Since $\uptau$ is a prime element of
$A[x_1,\dots,x_{r+c}]$ that does not divide $\uppi$, we deduce that $\uptau$ divides
$(\updelta^{F_m}_{r+1})^c(f)-\updelta^{c}_{r+1;m}(f)$. Therefore, $(\updelta^{F_m}_{r+1})^c(f)\equiv \updelta^{c}_{r+1;m}(f)$ modulo $\uptau$.
\end{proof}

\subsection{Invariance and values on \texorpdfstring{$W^n$}{W\^{}n}}\label{subsec5.2}

Throughout the rest of this section, we fix $0\leq r\leq\min(n,m)$ and $f\in\D_r$, and we write
$\wt{\updelta}_f:=(\updelta^{F_m}_{r+1})^{n-r}(f)$. By Proposition \ref{prop5.3} and Corollary \ref{coro5.5}, we have
\begin{equation}
\label{eq5.5}
\wt{\updelta}_f=\sum_{I\subseteq[n],\ |I|=n-r}\frac{f(x_{\ol{I}})\cdot F_m(x_I)}{L_r(x_{\ol{I}};x_I)}\in A[x_1,\dots,x_n]
\quad\text{and}\quad\wt{\updelta}_f\equiv\updelta_{r+1;m}^{n-r}(f)\pmod{\uptau}.
\end{equation}

\begin{prop}\label{prop5.6}
The image of $\wt{\updelta}_f$ in $\Q_m(n)$ is $G$-invariant.
\end{prop}

\begin{proof}
Since $F_m(X)$ is $\F_q$-linear, the ideal $\mathfrak{a}:=(F_m(x_1),\dots,F_m(x_n))$ of $A[x_1,\dots,x_n]$ is $G$-stable.
Thus the set of $g\in G$ with $g\cdot\wt{\updelta}_f-\wt{\updelta}_f\in\mathfrak{a}$ is a subgroup of $G$. 
We now choose generators of $G$. If $n=1$, then $G$ consists of scalar matrices. Let $n\geq2$, and let
$\upsigma\in G$ be the transvection defined by $\upsigma(x_2)=x_2+x_1$ and $\upsigma(x_j)=x_j$ for $j\neq2$. Since every elementary
matrix is conjugate to $\upsigma$ by the product of a permutation matrix and a diagonal matrix, $G$ is generated by the permutation matrices, the diagonal matrices and $\upsigma$.

By Proposition \ref{prop5.3}, $\wt{\updelta}_f$ is symmetric, and thus $\wt{\updelta}_f$
is fixed by all permutation matrices. For the diagonal matrices, it suffices to consider the substitution $x_j\mapsto\upalpha x_j$ with $\upalpha\in\F_q^\times$, and we fix a term of
(\ref{eq5.5}). If $j\in\ol{I}$, then $f(x_{\ol{I}})$ and all factors $L_r(x_{\ol{I}};x_i)$ are unchanged by the invariance of $f$ and
(\ref{eq5.2}). If $j\in I$, then $F_m(\upalpha x_j)=\upalpha F_m(x_j)$ and $L_r(x_{\ol{I}};\upalpha x_j)=\upalpha
L_r(x_{\ol{I}};x_j)$, because both polynomials are $\F_q$-linear. Hence, each term is unchanged, and $\wt{\updelta}_f$ is also fixed by the diagonal matrices.

Therefore, it suffices to show that the image of $\wt{\updelta}_f$ in $\Q_m(n)$ is fixed by the transvection $\upsigma$. We prove that $F_m(x_1)$ divides $\upsigma\cdot\wt{\updelta}_f-\wt{\updelta}_f$ in $A[x_1,\dots,x_n]$. Let
$\upvarrho$ be the remainder of $\upsigma\cdot\wt{\updelta}_f-\wt{\updelta}_f$ divided by the monic polynomial $F_m(x_1)$ in
$A[x_2,\dots,x_n][x_1]$. Then the degree of $\upvarrho$ in $x_1$ is less than $q^m$. For $w\in W$, we have
$\upvarrho(w,x_2,\dots,x_n)=(\upsigma\cdot\wt{\updelta}_f-\wt{\updelta}_f)(w,x_2,\dots,x_n)$, because $F_m(w)=0$. Since $|W|=q^m$, it follows
that $\upvarrho=0$ provided that $(\upsigma\cdot\wt{\updelta}_f-\wt{\updelta}_f)(w,x_2,\dots,x_n)=0$ for all $w\in W$. Since
$(\upsigma\cdot\wt{\updelta}_f)(w,x_2,\dots,x_n)=\wt{\updelta}_f(w,x_2+w,x_3,\dots,x_n)$, it suffices to show that
$$\wt{\updelta}_f(w,x_2+w,x_3,\dots,x_n)=\wt{\updelta}_f(w,x_2,\dots,x_n)\quad\text{in }K[x_2,\dots,x_n]\text{ for every }w\in W.$$
If $w=0$, then the two sides coincide, and thus we may assume that $w\neq0$. We can substitute $x_1=w$ in each term of (\ref{eq5.5}), because every denominator remains nonzero: each factor $x_i+\sum_kb_kx_k$ with $i\neq1$ still contains $x_i$ with
coefficient $1$, and each factor $w+\sum_kb_kx_k$ of $L_r(x_{\ol{I}};w)$ is either $w\neq0$ or nonconstant. Moreover, the terms with
$1\in I$ contain the factor $F_m(w)=0$. Therefore,
$$\wt{\updelta}_f(w,x_2,\dots,x_n)=\sum_{I\subseteq\{2,\dots,n\},\ |I|=n-r}
\frac{f(w,x_{\ol{I}\setminus\{1\}})\cdot F_m(x_I)}{L_r(w,x_{\ol{I}\setminus\{1\}};x_I)}.$$
Each term on the right is unchanged by $x_2\mapsto x_2+w$. 

 If $2\notin I$, then $x_2$ is an entry of the vector $(w,x_{\ol{I}\setminus\{1\}})$, and replacing $x_2$ by $x_2+w$ multiplies
  this vector by an elementary matrix in $\GL_r(\F_q)$. Hence, the $\GL_r(\F_q)$-invariance of $f$ and (\ref{eq5.2}) imply that the factor $f$ and all factors $L_r(w,x_{\ol{I}\setminus\{1\}};x_i)$ are unchanged. If $2\in I$, then $F_m(x_2+w)=F_m(x_2)+F_m(w)=F_m(x_2)$. Moreover, $L_r(y;X)$ is $\F_q$-linear in $X$ and vanishes at
  each entry of $y$. Hence, for $y=(w,x_{\ol{I}\setminus\{1\}})$, we have $L_r(y;x_2+w)=L_r(y;x_2)+L_r(y;w)=L_r(y;x_2).$ The other factors do not involve $x_2$. This completes the proof. 
\end{proof}

\begin{prop}\label{prop5.7}
For $v\in W^n$, we have
$$\wt{\updelta}_f(v)=
\begin{cases}
0,&\text{ if }  \rank(v)>r,\\
c_U^{\,n-r}\cdot f(U),&\text{ if } \rank(v)=r \text{ and } U=\ideal{v},
\end{cases}
$$
where $c_U$ is given in {\rm(\ref{eq4.1})}.
\end{prop}

\begin{proof}
Let $t$ denote the rank of $v$. By Proposition \ref{prop5.6} and Lemma \ref{lem2.4}, we may assume that $v=(y_1,\dots,y_t,0,\dots,0)$ with
$y_1,\dots,y_t$ linearly independent. If $n=r$, then $\wt{\updelta}_f=f$ and $t\leq r$, and the assertion is $f(y)=f(U)$. Let $n>r$,
and set $h=(\updelta^{F_m}_{r+1})^{n-r-1}(f)$, a polynomial in $n-1$ variables. By Lemma \ref{lem5.2}, we have
\begin{equation}
\label{eq5.6}
\wt{\updelta}_f=\sum_{j=1}^{r+1}\frac{F_m(x_j)\cdot h(\wh{x}_j)}{L_r(x_{[r+1]\setminus\{j\}};x_j)},
\end{equation}
an identity of rational functions, which may be evaluated at any point where all denominators are nonzero.
We distinguish two cases.

\textsc{Case 1: } $t>r$. Since $y_1,\dots,y_{r+1}$ are linearly independent, all denominators in (\ref{eq5.6}) are nonzero at $v$.
Since every numerator contains a factor $F_m(y_j)=0$, we deduce that $\wt{\updelta}_f(v)=0$.

\textsc{Case 2: } $t=r$. Let $y=(y_1,\dots,y_r)$ and $U=\ideal{v}$. Let $X$ be an indeterminate, and evaluate (\ref{eq5.6}) at
$(y,X,0,\dots,0)$ in $K(X)$. For $j\leq r$, the numerator contains $F_m(y_j)=0$, and the denominator is nonzero because each of its
factors is either a nonzero element of $K$ or involves $X$. For $j=r+1$, the term equals $F_m(X)\cdot h(y,0,\dots,0)/\ell_U(X)$,
since $L_r(y;X)=\ell_U(X)$. Hence, $\wt{\updelta}_f(y,X,0,\dots,0)=h(y,0,\dots,0)\cdot F_m(X)/\ell_U(X)$ in $K[X]$, and we may set
$X=0$. Since $0\in U$, Lemma \ref{lem4.3} gives $\wt{\updelta}_f(y,0,\dots,0)=c_U\cdot h(y,0,\dots,0)$. Applying the same argument to $h$ and using induction on $n-r$, we
obtain $\wt{\updelta}_f(y,0,\dots,0)=c_U^{\,n-r}\cdot f(y)=c_U^{\,n-r}\cdot f(U)$.
\end{proof}

\begin{thm}\label{thm5.8}
For $0\leq r\leq\min(n,m)$ and $f\in\D_r$, we have
$$\updelta_{r+1;m}^{n-r}(f)\equiv e_{r,m}(f)\quad\text{modulo the span of }\bigcup_{i<r}\E_m^i(n).$$
\end{thm}

\begin{proof}
By Proposition \ref{prop5.6} and Section \ref{subsec4.1}, both $\wt{\updelta}_f$ and $\wt{s}_{r,m}(J_{r,m}(f))$ lie in
$\Q_m(n)^G$. By Proposition \ref{prop5.7}, Lemma \ref{lem4.4} and (\ref{eq4.3}), both elements vanish at all vectors of rank greater
than $r$, and at a vector $v$ of rank $r$ with $\ideal{v}=U$, both elements take the value $c_U^{\,n-r}\cdot f(U)$. Hence, the difference of
the two elements vanishes at all vectors of rank at least $r$, and Proposition \ref{prop4.10} with $t=r$ gives
$$\wt{\updelta}_f-\wt{s}_{r,m}(J_{r,m}(f))\in\sum_{i<r}\wt{s}_{i,m}(\PP_{i,m}).$$
Reducing modulo $\uptau$ and using (\ref{eq5.5}), we find that $\updelta_{r+1;m}^{n-r}(f)-e_{r,m}(f)$ lies in
$\sum_{i<r}s_{i,m}(\PP_{i,m})$. Since $J_{i,m}(\nabla_i^m)$ spans $\PP_{i,m}$ and $s_{i,m}$ vanishes on $\uptau\PP_{i,m}$, the space
$s_{i,m}(\PP_{i,m})$ is the span of $\E_m^i(n)$.
\end{proof}

We are ready to prove the second main result of this article.

\begin{proof}[Proof of Theorem \ref{HHN}]
By Corollary \ref{coro5.5}, every element $\updelta_{r+1;m}^{n-r}(f)$ of $\B_m(n)$ is a homogeneous polynomial of degree
$\deg(f)+(n-r)(q^m-q^r)$. By Theorem \ref{thm5.8}, the image of $\updelta_{r+1;m}^{n-r}(f)$ in $Q_m(n)$ equals $e_{r,m}(f)+z$ with $z$ in the
span of $\bigcup_{i<r}\E_m^i(n)$, and in particular, this image is $G$-invariant. Hence, the transition matrix from $\E_m(n)$ to the image
of $\B_m(n)$, with both families ordered by $r$, is block unitriangular. Therefore, this transition matrix is invertible, and the image of $\B_m(n)$ is a basis of $Q_m(n)^G$, because $\E_m(n)$
is a basis of $Q_m(n)^G$ by Theorem \ref{thm4.8}.
\end{proof}

\subsection{Examples}\label{subsec5.3}

We first compute the component of rank $1$ of $\B_m(n)$ in closed form, using the notation of Example \ref{exam3.16}.

\begin{prop}\label{prop5.9}
Let $0\leq a<[m]_q$. Then $\updelta^{\,n-1}_{2;m}(d_{0,1}^{\,a})$ equals the polynomial {\rm(\ref{eq4.5})}.
\end{prop}

\begin{proof}
By Proposition \ref{prop5.3} with $r=1$, $c=n-1$ and $\upvarphi(X)=X^{q^m}$, the subsets $I$ are the complements of the singletons
$\{k\}$, and $L_1(x_k;X)=X^q-x_k^{q-1}X$. Set $y_i:=x_i^{q-1}$. Since $q^m-1=[m]_q(q-1)$, we have
$x_i^{q^m}/L_1(x_k;x_i)=y_i^{[m]_q}/(y_i-y_k)$, and hence
$$\updelta^{\,n-1}_{2;m}(d_{0,1}^{\,a})=\sum_{k=1}^ny_k^{\,a}\prod_{i\neq k}\frac{y_i^{[m]_q}}{y_i-y_k}.$$
Let $T$ be an indeterminate. The partial fraction decomposition of $\prod_{i=1}^ny_i/(y_i-T)$ with respect to $T$ is
$$\prod_{i=1}^n\frac{1}{1-T/y_i}=\sum_{k=1}^n\frac{1}{1-T/y_k}\prod_{i\neq k}\frac{y_i}{y_i-y_k},$$
because the difference of the two sides has no poles and tends to $0$ as $T$ approaches $\infty$: multiplying either side by $y_k-T$ and
setting $T=y_k$ gives $y_k\prod_{i\neq k}y_i/(y_i-y_k)$. Expanding both sides as power series in $T$ and comparing the coefficients
of $T^{[m]_q-1-a}$, we obtain
$$\sum_{j_1+\cdots+j_n=[m]_q-1-a}\ \prod_{i=1}^ny_i^{-j_i}=\sum_{k=1}^ny_k^{-([m]_q-1-a)}\prod_{i\neq k}\frac{y_i}{y_i-y_k}.$$
Multiplication by $\prod_iy_i^{[m]_q-1}$ gives
$$\sum_{j_1+\cdots+j_n=[m]_q-1-a}\ \prod_{i=1}^ny_i^{[m]_q-1-j_i}=\sum_{k=1}^ny_k^{\,a}\prod_{i\neq k}\frac{y_i^{[m]_q}}{y_i-y_k},$$
which is the assertion, because $y_i^{[m]_q-1-j_i}=x_i^{([m]_q-1-j_i)(q-1)}$.
\end{proof}

Since $\nabla_1^m=\{d_{0,1}^{\,a}\mid 0\leq a<[m]_q\}$ by Example \ref{exam3.16}, Example \ref{exam4.11} and Proposition
\ref{prop5.9} show that the components of rank $1$ of $\B_m(n)$ and $\E_m(n)$ coincide. Thus, in rank $1$, Theorem \ref{thm5.8} holds
with no correction term. The same is true in rank $m$ when $m\leq n$. Indeed, $\nabla_m^m=\{1\}$, and for $h=1$ and $a=m+1$, the last
row of the matrix in (\ref{eq1.9}) is $(x_1^{q^m},\dots,x_{m+1}^{q^m})$. Hence, the determinant in (\ref{eq1.9}) equals
$\Delta_{m+1}(x_1,\dots,x_{m+1})$, and $\updelta_{m+1;m}(1)=1$ for every $c\geq m$, which implies that
$\updelta^{\,n-m}_{m+1;m}(1)=1=e_{m,m}(1)$ by the discussion after Example \ref{exam4.11}.

\begin{exam}\label{exam5.10}{\rm
We continue Examples \ref{exam4.12} and \ref{exam4.13}, and compute the deformed elements $\updelta^{F_2}_2(1)$ and
$\updelta^{F_2}_2(d_{0,1})$ for $n=m=2$. By Example \ref{exam3.16}, we have $J_{1,2}(1)=1$ and $J_{1,2}(d_{0,1})=d$.

\textsc{Case: $q=2$.} Here $L_1(x_2;x_1)=x_1(x_1+x_2)$ and $L_1(x_1;x_2)=x_2(x_1+x_2)$. By Lemma \ref{lem5.2},
$$\updelta^{F_2}_2(1)=\frac{F_2(x_1)}{x_1(x_1+x_2)}+\frac{F_2(x_2)}{x_2(x_1+x_2)}=\frac{x_1^3+x_2^3}{x_1+x_2}=x_1^2+x_1x_2+x_2^2,$$
$$\updelta^{F_2}_2(d_{0,1})=\frac{x_2F_2(x_1)}{x_1(x_1+x_2)}+\frac{x_1F_2(x_2)}{x_2(x_1+x_2)}
=\frac{x_1x_2(x_1^2+x_2^2)+\uptau(x_1+x_2)}{x_1+x_2}=x_1x_2(x_1+x_2)+\uptau.$$
A comparison with Example \ref{exam4.12} shows that $\updelta^{F_2}_2(1)=\wt{s}_{1,2}(1)$ and $\updelta^{F_2}_2(d_{0,1})=\wt{s}_{1,2}(d)$,
including the terms involving $\uptau$. This agrees with the proof of Theorem \ref{thm5.8}. In this case,
$\sum_{i<1}\wt{s}_{i,2}(\PP_{i,2})=A\cdot\wt{s}_{0,2}(1)$ has no nonzero elements of degree less than $6$, and hence no correction term
occurs in degrees $2$ and $3$.

\textsc{Case: $q=3$.} Here $L_1(x_2;x_1)=x_1(x_1^2-x_2^2)$ and $L_1(x_1;x_2)=-x_2(x_1^2-x_2^2)$. By Lemma \ref{lem5.2},
$$\updelta^{F_2}_2(1)=\frac{(x_1^8+\uptau)-(x_2^8+\uptau)}{x_1^2-x_2^2}=x_1^6+x_1^4x_2^2+x_1^2x_2^4+x_2^6,$$
$$\updelta^{F_2}_2(d_{0,1})=\frac{x_2^2(x_1^8+\uptau)-x_1^2(x_2^8+\uptau)}{x_1^2-x_2^2}
=x_1^2x_2^2(x_1^4+x_1^2x_2^2+x_2^4)-\uptau.$$
Example \ref{exam4.13} shows that $\updelta^{F_2}_2(1)=\wt{s}_{1,2}(1)$ and $\updelta^{F_2}_2(d_{0,1})=\wt{s}_{1,2}(d)$,
including the terms involving $\uptau$. As in the case $q=2$, no correction term occurs, because $A\cdot\wt{s}_{0,2}(1)$ has no nonzero
elements of degree less than $16$.
\hbo}\end{exam}

We close this section with two complete examples of the set $\B_m(n)$.

\begin{exam}\label{exam5.11}{\rm
Let $q=2$. In both cases below, the elements are listed by rank, and their degrees give the Hilbert series in Theorem \ref{LRS}.

\textsc{Case: $n=3$ and $m=2$.} Here $[m]_q=3$ and $m<n$. By Proposition \ref{prop5.9} and the discussion after Proposition
\ref{prop5.9}, the set $\B_2(3)$ consists of
$$1,\quad\sum_{j_1+j_2+j_3=2}x_1^{2-j_1}x_2^{2-j_2}x_3^{2-j_3},\quad x_1x_2x_3(x_1x_2+x_2x_3+x_3x_1),\quad x_1^2x_2^2x_3^2,\quad
(x_1x_2x_3)^3.$$
The first element is the component of rank $2$, the next three elements form the component of rank $1$ $(a=0,1,2)$, and the last element is
the component of rank $0$. Hence, $\HS(Q_2(3)^{\GL_3(\F_2)},t)=1+t^4+t^5+t^6+t^9$.

\textsc{Case: $n=2$ and $m=3$.} Here $[m]_q=7$. The component of rank $2$ of $\B_3(2)$ consists of the images of the 7 elements of
$\nabla_2^3$ in Example \ref{exam3.17}, because $\updelta^{\,0}_{3;3}$ is the identity map. By Proposition \ref{prop5.9}, the component of
rank $1$ of $\B_3(2)$ consists of
$$\updelta_{2;3}\left(d_{0,1}^{\,a}\right)=\sum_{j_1+j_2=6-a}x_1^{6-j_1}x_2^{6-j_2}\quad(0\leq a\leq6),$$
of degree $a+6$, and the component of rank $0$ is $\{(x_1x_2)^7\}$. Hence, the Hilbert series of $Q_3(2)^{\GL_2(\F_2)}$ is
$$t^{14}+t^6(1+t+\cdots+t^6)+(1+t^2+t^3+t^4+t^5+t^6+t^8),$$
and $\dim_{\F_2}(Q_3(2)^{\GL_2(\F_2)})=1+7+7=15$.
\hbo}\end{exam}

\vspace{3mm}
\noindent \textbf{Acknowledgements}. 
The computer algebra system Magma \cite{BCP97} was very helpful for our computations on examples. This research began in July 2024 during the first author's three-week visit to Changchun Normal University. The first and third authors would like to thank Professor Bing Sun for her invitation and support in making this collaboration possible. The authors also thank Professors Eddy Campbell, David L. Wehlau, and Runxuan Zhang for their helpful discussions and encouragement. This work was partially supported by the Beijing Natural Science Foundation (Grant No. 1262017) and the National Natural Science Foundation of China (Grant No. 12561003).

%The authors would like to thank the anonymous referees and the editor for their careful reading, constructive comments, and suggestions. 

%%%%%%%%%%%%%%%%%%%%%%%%%%References%%%%%%%%%%%%%%%%%%%%%%%%

\raggedright

\begin{bibdiv}
  \begin{biblist}

\bib{BCP97}{article}{
   author={Bosma, Wieb},
   author={Cannon, John},
   author={Playoust, Catherine},
   title={The Magma algebra system. I. The user language},
   journal={J. Symbolic Comput.},
   volume={24},
   date={1997},
   number={3-4},
   pages={235--265},
} 

\bib{CW11}{book}{
   author={Campbell, H. E. A.},
   author={Wehlau, David L.},
   title={Modular invariant theory},
   series={Encyclopaedia of Mathematical Sciences},
   volume={139},
   publisher={Springer-Verlag, Berlin},
   date={2011},
}

\bib{CPR26}{article}{
   author={Chen, Yin},
   author={Pan, Shengyong},
    author={Ren, Shan},
   title={Modular invariants of polynomials modulo Frobenius powers},
   journal={arXiv:2612.32811},
   date={2026},
}


\bib{DK15}{book}{
   author={Derksen, Harm},
   author={Kemper, Gregor},
   title={Computational invariant theory},
   series={Encyclopaedia of Mathematical Sciences},
   volume={130},
   edition={Second enlarged edition},
   publisher={Springer, Heidelberg},
   date={2015},
}

\bib{Dic11}{article}{
   author={Dickson, Leonard E.},
   title={A fundamental system of invariants of the general modular linear
   group with a solution of the form problem},
   journal={Trans. Amer. Math. Soc.},
   volume={12},
   date={1911},
   number={1},
   pages={75--98},
}


\bib{DS20}{article}{
   author={Drescher, Chelsea},
   author={Shepler, Anne V.},
   title={Invariants of polynomials mod Frobenius powers},
   journal={J. Algebra},
   volume={556},
   date={2020},
   pages={908--935},
}

\bib{FS16}{article}{
   author={Fleischmann, Peter},
   author={Shank, R. James},
   title={The invariant theory of finite groups},
   conference={
      title={Algebra, logic and combinatorics},
   },
   book={
      series={LTCC Adv. Math. Ser.},
      volume={3},
      publisher={World Sci. Publ., Hackensack, NJ},
   },
   isbn={978-1-78634-030-6},
   date={2016},
   pages={105--138},
}


\bib{Goy18}{article}{
   author={Goyal, Pallav},
   title={Invariant theory of finite general linear groups modulo Frobenius
   powers},
   journal={Comm. Algebra},
   volume={46},
   date={2018},
   number={10},
   pages={4511--4529},
}

\bib{HH26}{article}{
   author={Ha, Le Minh},
   author={Hai, Nguyen Dang Ho},
   title={A proof of the Lewis-Reiner-Stanton conjectures},
   journal={arXiv:2612.45713},
   date={2026},
}

\bib{HHN24}{article}{
   author={Ha, Le Minh},
   author={Hai, Nguyen Dang Ho},
   author={Nghia, Nguyen Van},
   title={A proof of the Lewis-Reiner-Stanton conjecture for the Borel
   subgroup},
   journal={Trans. Amer. Math. Soc.},
   volume={377},
   date={2024},
   number={11},
   pages={8221--8243},
}

\bib{HHN25}{article}{
   author={Ha, Le Minh},
   author={Hai, Nguyen Dang Ho},
   author={Nghia, Nguyen Van},
   title={On modular invariants of the truncated polynomial rings in low
   ranks},
   journal={J. Algebra},
   volume={683},
   date={2025},
   pages={319--354},
}

\bib{HS26}{article}{
   author={Hanson, Dillon},
   author={Shepler, Anne V.},
   title={Discriminant-duality reflection groups},
   journal={arXiv:2612.27698},
   date={2026},
}

\bib{LRS17}{article}{
   author={Lewis, Joel B.},
   author={Reiner, Victor},
   author={Stanton, Dennis W.},
   title={Invariants of $\GL_n(\F_q)$ in polynomials modulo
   Frobenius powers},
   journal={Proc. Roy. Soc. Edinburgh Sect. A},
   volume={147},
   date={2017},
   number={4},
   pages={831--873},
}

\bib{Phu25}{article}{
   author={Phuc, Dang Vo},
   title={On modular invariants of the truncated polynomial ring in rank four},
   journal={arXiv: 2510.11464},
  % volume={228},
   date={2025},
  % number={4},
  % pages={Paper No. 107537, 21},
}


\bib{Pev24}{article}{
   author={Pevzner, Alexandra},
   title={Symmetric group fixed quotients of polynomial rings},
   journal={J. Pure Appl. Algebra},
   volume={228},
   date={2024},
   number={4},
   pages={Paper No. 107537, 21},
}



\bib{Wil83}{article}{
   author={Wilkerson, Clarence},
   title={A primer on the Dickson invariants},
   book={
      series={Contemp. Math.},
      volume={19},
      publisher={Amer. Math. Soc., Providence, RI},
   },
   date={1983},
   pages={421--434},
}





  \end{biblist}
\end{bibdiv}
\end{document}